\documentclass[11pt]{amsart}
\usepackage{amsmath,amssymb,amsthm}
\usepackage[margin=1.05in]{geometry}
\usepackage{booktabs}
\usepackage{tikz}
\usepackage{xcolor}
\usepackage[colorlinks=true,linkcolor=blue!50!black,citecolor=green!40!black,urlcolor=blue!50!black]{hyperref}

\newtheorem{theorem}{Theorem}[section]
\newtheorem{proposition}[theorem]{Proposition}
\newtheorem{lemma}[theorem]{Lemma}
\newtheorem{corollary}[theorem]{Corollary}
\newtheorem{conjecture}[theorem]{Conjecture}
\theoremstyle{definition}
\newtheorem{definition}[theorem]{Definition}
\theoremstyle{remark}
\newtheorem{remark}[theorem]{Remark}
\newtheorem{exa}{Example}[section]

\newcommand{\N}{\mathbb{N}}
\newcommand{\Z}{\mathbb{Z}}
\newcommand{\Q}{\mathbb{Q}}
\newcommand{\F}{\mathbb{F}}
\newcommand{\sgn}{\operatorname{sgn}}

\newcommand{\tr}{\operatorname{tr}}
\newcommand{\std}{\mathrm{std}}
\newcommand{\pos}{\operatorname{pos}}
\newcommand{\eps}{\varepsilon}
\newcommand{\Fl}{\mathrm{Fl}}
\newcommand{\IC}{\mathrm{IC}}
\DeclareMathOperator{\ch}{ch}
\newcommand{\K}[1]{K_{#1}}

\title[Haiman's conjecture for hook shapes]{A proof of Haiman's conjecture\\ for hook shapes}
\author{Keith McNulty}
\email{keith.mcnulty@gmail.com}
\date{7 December 2026}

\begin{document}

\begin{abstract}
Haiman conjectured that every monomial character $\phi^\lambda_q$ of the Hecke algebra of $S_n$ takes a value in $\N[q]$, symmetric and unimodal, at each rescaled Kazhdan--Lusztig basis element $q^{\ell(w)/2}C'_w$. We prove this for every hook $\lambda=(a,1^{n-a})$, every $w$ and every $n$. As consequences, using the general parabolic form of a positivity theorem of Grojnowski and Haiman \cite[Cor.~3.9]{GH}, we obtain a semiring of traces with values in $\N[q]$, a coefficientwise chain of normalised hook characters, and inequalities of Murnaghan--Nakayama type between irreducible characters, all at every $q^{\ell(w)/2}C'_w$.

The first proof is a graded form of the proof at $q=1$ in \cite{McN1}. Its three ingredients are: a positivity theorem of Grojnowski and Haiman, proved by Braden's theorem on hyperbolic localization, which says that the matrix of left multiplication by $q^{\ell(w)/2}C'_w$ on the Hecke algebra, as a free module over the Hecke algebra of $S_{n-1}$, has entries that are $\N[q]$-combinations of Kazhdan--Lusztig basis elements; a family of linear functionals, defined by matrix coefficients on induced sign modules, which specialise at $q=1$ to the per-vertex functions of Stembridge's formula for hook characters; and an identity showing that these functionals sum to the hook monomial character. Each functional separately is in $\N[q]$ on the Kazhdan--Lusztig basis.

This proof gives positivity but, for general hooks, not unimodality. For unimodality we give a second, independent proof. By a theorem of Lusztig the values of the irreducible characters at the Kazhdan--Lusztig basis elements are graded multiplicities in the intersection cohomology of varieties of flags $F$ in a prescribed relative position with $XF$, for a regular semisimple matrix $X$. We push these varieties forward to partial flags, one step at a time, and show that for hooks only summands supported on torus-fixed flags matter, with multiplicities that are trivial characters. The result is a formula for the hook values as a sum of products of two polynomials, each symmetric and unimodal by the relative hard Lefschetz theorem. The centres of the two factors vary from term to term, but every product has the same centre $\ell(w)/2$. In particular, for the chromatic quasisymmetric function of a natural unit interval order, the coefficients of the elementary symmetric functions of hook shape are unimodal, a case of a conjecture of Shareshian and Wachs.

Finally we relate the two proofs: the functionals of the first proof at the two end vertices are sign multiplicities in the direct images of the second, and so are themselves symmetric and unimodal. For the shape $(n)$ we also prove the unimodality within the Hecke algebra, by a reduction of the rank that completes the coefficients of a parabolic expansion, positive by the positivity theorem, to symmetric unimodal strings. For the permutations whose Schubert variety is smooth we give a combinatorial formula for the functionals at every vertex: they count the acyclic orientations of a unit interval graph with a given unique sink, with a binomial weight in the number of sources.
\end{abstract}

\maketitle

\section{Introduction}\label{sec:intro}

Let $H_n$ be the Iwahori--Hecke algebra of the symmetric group $S_n$, with standard basis $T_w$ and quadratic relation $T_s^2=(q-1)T_s+q$, and let $C'_w=q^{-\ell(w)/2}\sum_{x\le w}P_{x,w}(q)\,T_x$ be the Kazhdan--Lusztig basis \cite{KL79}. We write
\[
  \K w=q^{\ell(w)/2}C'_w=\sum_{x\le w}P_{x,w}(q)\,T_x .
\]
The irreducible characters $\chi^\lambda_q$ of $H_n$ are indexed by the partitions of $n$, and the \emph{monomial characters} are the virtual characters $\phi^\lambda_q=\sum_\mu K^{-1}_{\lambda\mu}\chi^\mu_q$, where $K^{-1}$ is the inverse Kostka matrix; under the Frobenius characteristic, $\phi^\lambda_q$ corresponds to the monomial symmetric function $m_\lambda$ (Section~\ref{sec:prelim}).

\begin{conjecture}[Haiman {\cite[Conj.~2.1]{Hai}}]\label{conj:haiman}
For every $\lambda\vdash n$ and every $w\in S_n$, $\phi^\lambda_q(\K w)$ is a polynomial in $q$ with non-negative integer coefficients, and these coefficients are symmetric and unimodal about $q^{\ell(w)/2}$.
\end{conjecture}

Haiman notes that the symmetry holds for every virtual character, because $C'_w$ is invariant under the bar involution of $H_n$ \cite[remark after Conj.~2.1]{Hai}. At $q=1$ the conjecture says that the monomial immanants of Stembridge \cite{Ste92} are non-negative integer combinations of the Kazhdan--Lusztig immanants of Rhoades and Skandera \cite{RS06}, which implies Stembridge's conjecture that monomial immanants are non-negative on totally non-negative matrices. Haiman verified Conjecture~\ref{conj:haiman} by computer for $n\le7$ \cite{Hai}, and it has been verified for $n\le10$ \cite{McN2}; no argument in this paper uses these computations. For hooks $\lambda=(a,1^{n-a})$, Dong, Wu and Gao \cite{DWG} proved that the monomial immanants are non-negative on totally non-negative matrices, and the statement at $q=1$ was proved in \cite{McN1}, where the graded statement was left open \cite[Section~10, Problem~3]{McN1}. For the permutations $w$ that avoid the patterns $3412$ and $4231$, the positivity for hooks at generic $q$ follows from results of Clearman, Hyatt, Shelton and Skandera \cite{CHSS} and of Hwang \cite{Hwa}; see the discussion after Corollary~\ref{cor:chromatic}. This paper proves the graded statement for every $w$.

\begin{theorem}\label{thm:main}
For all $n\ge1$, $1\le a\le n$ and $w\in S_n$,
\[
  \phi^{(a,1^{n-a})}_q\bigl(q^{\ell(w)/2}C'_w\bigr)\in\N[q],
\]
and its coefficients are symmetric and unimodal about $q^{\ell(w)/2}$. That is, Conjecture~\ref{conj:haiman} holds for hooks.
\end{theorem}

Two cases are easier. For $a=1$ the character $\phi^{(1^n)}_q$ is the sign character, and its value at $\K w$ is $1$ for $w=e$ and $0$ otherwise \eqref{eq:epsK}. For $a=2$ the value is $1+q$ at the simple reflections, $q$ at the elements $s_ks_{k\pm1}$ of length two, and $0$ otherwise; this follows directly from Lemma~\ref{lem:N1} (Remark~\ref{rem:unimodal}). So the substance of Theorem~\ref{thm:main} is the positivity for $a\ge2$ and the unimodality for $a\ge3$; Remark~\ref{rem:unimodal} recalls what was known before.

We give two proofs, and the paper has three parts. The first proof (Part~\ref{part:first}) is algebraic apart from one geometric input, gives positivity, and refines it to the vertices $i\in[n]$ (Theorem~\ref{thm:pervertex}); it does not give unimodality (Remark~\ref{rem:unimodal}), except for the shape $(n)$ (Corollary~\ref{cor:onerowalg}). The second (Part~\ref{part:second}) is geometric and gives positivity, symmetry and unimodality together (Theorem~\ref{thm:hookintro}). Part~\ref{part:third} relates the two, and gives a combinatorial formula for the functionals of the first proof at the permutations with a smooth Schubert variety (Theorem~\ref{thm:orientintro}). Each proof gives information the other does not: the first controls the individual vertices but not unimodality, the second gives unimodality but only for the whole character. Comparing them yields results that neither gives alone: the symmetry and unimodality of the functionals at the end vertices (Corollary~\ref{cor:endunimodal}), the unimodality for the shape $(n)$ within the Hecke algebra (Corollary~\ref{cor:onerowalg}), and, for the smooth permutations, the explicit combinatorial formula just mentioned. It also locates what remains open: the unimodality at the interior vertices, and a proof of unimodality within the Hecke algebra for the other hooks (Section~\ref{ssec:open}). Two results of Part~\ref{part:second} may be of interest apart from Haiman's conjecture: a statement about the direct images of parabolic Lusztig varieties, that the multiplicities at the torus-fixed partial flags are multiples of the trivial character (Proposition~\ref{prop:trivialsteps}), and the unimodality of the coefficients of $e_{(a,1^b)}$ in the chromatic quasisymmetric functions of natural unit interval orders (Corollary~\ref{cor:chromatic}), a case of a conjecture of Shareshian and Wachs \cite{SW16} in which the positivity was known \cite{Hwa}. With the closure of traces with values in $\N[q]$ under induction products (Corollary~\ref{cor:indprod}, a consequence of the theorem of Grojnowski and Haiman recalled below), Theorem~\ref{thm:main} gives graded forms of three corollaries of \cite{McN1}: a semiring of traces with values in $\N[q]$, a coefficientwise chain of normalised hook characters, and inequalities of Murnaghan--Nakayama type (Corollaries~\ref{cor:semiring}--\ref{cor:MN}).

\subsection*{The method}
The proof in \cite{McN1} has three steps. Stembridge's formula \cite[Prop.~1.1]{Ste92} writes the hook character $\phi^{(a,1^{n-a})}$ as a sum over the vertices $i\in[n]$ of the functions
\[
  f^{(a)}_i(\sigma)=(-1)^{a-1}\sgn(\sigma)\,[\text{the cycle of $\sigma$ through $i$ has length}\ge a].
\]
A result of Billey and Braden \cite{BB03}, resting on Braden's theorem on hyperbolic localization \cite{Bra03}, expresses the values $P_{\sigma,w}(1)$ on the coset $\{\sigma:\sigma(v)=c\}$ as non-negative combinations of Kazhdan--Lusztig polynomials of $S_{n-1}$ at $q=1$. An induction on $a$, in which the per-vertex functions are composed with certain rotations, then reduces positivity to a cancellation among at most four Temperley--Lieb immanants. Each step has a graded form.

\smallskip
\emph{(1) Graded Billey--Braden.} Let $\delta_v=s_{v-1}\cdots s_1$, so that $\delta_v(1)=v$, and let $H'\subset H_n$ be the subalgebra generated by $T_{s_2},\dots,T_{s_{n-1}}$, a copy of $H_{n-1}$. Then $H_n=\bigoplus_{c=1}^nT_{\delta_c}H'$ is a free right $H'$-module, and for $h\in H_n$ we define $\iota(h)_{c,v}\in H'$ by
\begin{equation}\label{eq:iota}
  h\,T_{\delta_v}=\sum_{c=1}^nT_{\delta_c}\,\iota(h)_{c,v}\qquad(v\in[n]).
\end{equation}

\begin{theorem}[Grojnowski--Haiman {\cite[Cor.~3.9]{GH}}]\label{thm:gbbintro}
For every $u\in S_n$ and all $v,c\in[n]$, the element $\iota(\K u)_{c,v}$ of $H'\cong H_{n-1}$ is a combination of the elements $\K{u'}$, $u'\in S_{n-1}$, with coefficients in $\N[q]$.
\end{theorem}

At $q=1$ this is the case of \cite[eq.~(2)]{BB03} used in \cite{McN1}. The coefficients are the graded multiplicities of the hyperbolic localization of the intersection complex of the Schubert variety $X_u$ at a fixed component of a rank-one torus (Theorem~\ref{thm:gbb}). The same holds for every maximal parabolic subalgebra $H_k\otimes H_{n-k}$ (Theorem~\ref{thm:levi}).

Theorems~\ref{thm:gbbintro} and~\ref{thm:levi} are not new. They are cases of a theorem of Grojnowski and Haiman \cite[Cor.~3.9]{GH}, the left-handed mirror of \cite[Thm.~3.2]{GH}: for the Weyl group $W$ of a symmetrizable Kac--Moody algebra, a parabolic subgroup $W_J$ and the minimal representatives $x$ of the cosets $xW_J$, left multiplication by a Kazhdan--Lusztig basis element has matrix coefficients in $\N[q^{\pm1}]$ in the basis of the elements $T_xC_v$, $v\in W_J$, where $C_v$ is the Kazhdan--Lusztig basis element of the Hecke algebra of $W_J$. Their $C_w$ is our $\K w$, and the columns with $v=e$ and $x$ arbitrary, for $W=S_n$ and $W_J=S_k\times S_{n-k}$, are Theorem~\ref{thm:levi}: the identity is in the parabolic factor only, and $x$ runs over all minimal coset representatives. Their proof is by the same method, purity under hyperbolic localization. Xie and Zhou \cite{XZ} have proved, for all Coxeter groups and by Soergel bimodules, the positivity of the expansion of $C_w$ itself in such a basis; they do not treat the full matrix of left multiplication. Since \cite{GH} is an unpublished preprint, and since we need the explicit form \eqref{eq:gbb} of the multiplicities and the normalisations over a finite field, we give a proof for $S_n$ in Section~\ref{sec:gbb}. A consequence is that the traces of the Hecke algebras that take values in $\N[q]$ on the elements $\K u$ are closed under induction products (Corollary~\ref{cor:indprod}). Theorem~\ref{thm:main} uses Theorem~\ref{thm:levi} only for $k=1$, where Section~\ref{sec:gbb} gives a complete proof. The other uses are for $k>1$: Corollaries~\ref{cor:indprod} and~\ref{cor:semiring}--\ref{cor:MN}, Proposition~\ref{prop:partialtraces}(4) and Proposition~\ref{prop:vertexpartial}(2) use it for every $k$, and Theorem~\ref{thm:rankreduction} and Corollary~\ref{cor:onerowalg} use the column $d=e$ for $k=n-1$, which is also \cite[Cor.~1.2]{XZ}. For $k>1$ the theorem is \cite[Cor.~3.9]{GH}, and Section~\ref{sec:gbb} also gives a geometric proof of it (second proof of Theorem~\ref{thm:levi}); each of these uses rests on either proof. Lemma~\ref{lem:smoothblocks}, and through it Section~\ref{ssec:smooth}, uses the geometric proof itself, for every $k$.

\smallskip
\emph{(2) Per-vertex functionals.} For $0\le k\le n$ let $N_k=H_n\otimes_{H(S_{n-k})}\eps$ be the sign character of the parabolic subalgebra of the last $n-k$ positions, induced to $H_n$. It has a basis indexed by the injective sequences of length $k$ in $[n]$. We define $A$-linear functionals $\Phi^{(a)}_i\colon H_n\to A=\Z[q^{1/2},q^{-1/2}]$, with values in $\Z[q]$ on the $\Z[q]$-span of the $T_w$, as signed sums of matrix coefficients of $h$ on $N_{a-1}$ (Definition~\ref{def:Phi}).

\begin{theorem}\label{thm:pervertex}
Let $1\le a\le n$ and $i\in[n]$.
\begin{enumerate}
\item At $q=1$, $\Phi^{(a)}_i$ specialises to the per-vertex function $f^{(a)}_i$ on $S_n$.
\item $\Phi^{(a)}_i(\K u)\in\N[q]$ for every $u\in S_n$.
\item $\sum_{i=1}^n\Phi^{(a)}_i=\kappa_a\,\phi^{(a,1^{n-a})}_q$, where $\kappa_a=1$ for $a\ge2$ and $\kappa_1=n$.
\end{enumerate}
\end{theorem}

The positivity part of Theorem~\ref{thm:main} follows from (2) and (3). Part (2) is proved by the induction of \cite{McN1}, with Theorem~\ref{thm:gbbintro} in place of the Billey--Braden identity. The cancellation of the bottom terms now needs the paired multiplicities to carry the same power of $q$; this follows from the fact that $T_s+1$ acts with rank one on the $n$-dimensional module $N_1$ (Lemma~\ref{lem:N1}).

\smallskip
\emph{(3) The graded Stembridge identity.} Part (3) is new at generic $q$, where it is not a count of cycles: the individual $\Phi^{(a)}_i$ are not trace functions, and they are not obtained from $f^{(a)}_i$ by evaluating on the $T$ basis (Remark~\ref{rem:notnaive}). We prove it by showing that $\sum_i\Phi^{(a)}_i(h)=\pm\tr_{N_{a-1}}(hR_{a-1})$ for an explicit operator $R_{a-1}$, that these traces telescope to twisted traces $\theta_k(h)=\tr_{N_k}(hC_k)$ of cyclic rotations $C_k$ of the sequences, and that $\theta_k$ is the trace function with Frobenius characteristic $(-1)^{k-1}p_ke_{n-k}$ (Proposition~\ref{prop:theta}). The last step is an induction on $k$ that uses Newton's identity $ne_n=\sum_{k=1}^n(-1)^{k-1}p_ke_{n-k}$.

\subsection*{Unimodality}
The second proof starts from a theorem of Lusztig \cite{Lus86}: for a regular semisimple matrix $X$, the intersection cohomology of the variety $Y_w(X)$ of the flags $F$ with $\pos(F,XF)\le w$ carries an action of $S_n$, and the multiplicity of $\chi^\lambda$ in degree $2k$ is the coefficient of $q^k$ in $\chi^\lambda_q(\K w)$. For $R\ge0$ let $\Pi_R$ be the map from $Y_w(X)$ to the variety of partial flags $F_1\subset\dots\subset F_R$. The direct image of the intersection complex under $\Pi_R$ is a sum of intersection complexes of the closures of explicit strata, which are indexed by a set $A$ of eigenlines and an element $c$ of a set $\mathcal G_{R,m}$ of permutations of $m=\#A$ letters (Definition~\ref{def:greedy}), with multiplicities that are graded characters $M_c(w)$ of the symmetric group of the other $n-m$ eigenlines (Theorem~\ref{thm:decomposition}). Among the strata are the torus-fixed partial flags, and passing from $R=k+1$ to $R=k$ each stratum closure contributes to the fixed flags with a graded multiplicity.

\begin{theorem}\label{thm:hookintro}
Let $a\ge2$ and $n=a+b$. The multiplicity of the fixed flags in the direct image of the stratum closure of $c\in\mathcal G_{k+1,a+k}$ is $\beta_c(q)$ times the trivial character of $S_a$, and for every $w\in S_n$
\[
  \phi^{(a,1^b)}_q\bigl(q^{\ell(w)/2}C'_w\bigr)=\sum_{k=0}^{b}\ \sum_{c\in\mathcal G_{k+1,a+k}}\beta_c(q)\,\varsigma_c(w)(q),
\]
where $\varsigma_c(w)$ is the graded multiplicity of the sign character of $S_{b-k}$ in $M_c(w)$. The polynomials $\beta_c$ and $\varsigma_c(w)$ are in $\N[q]$, symmetric and unimodal, with centres $\ell(c)/2$ and $(\ell(w)-\ell(c))/2$.
\end{theorem}

This is Proposition~\ref{prop:trivialsteps} and Theorem~\ref{thm:hookformula}. For example, for $n=4$, $a=3$ and $w=3412$, with $\ell(w)=4$, the two proofs write the same value as
\[
  \phi^{(3,1)}_q(\K{3412})=(q+q^2)+(q^2+q^3)=q^2+q\,(1+q+q^2),
\]
the first as the sum of the values of the functionals $\Phi^{(3)}_2$ and $\Phi^{(3)}_3$, with centres $3/2$ and $5/2$, the second as a sum of two terms that are symmetric and unimodal about the same centre $2$ (Examples~\ref{exa:n4} and~\ref{exa:hookn4}). Symmetry and unimodality of the two factors are the relative hard Lefschetz theorem for $\Pi_{k+1}$ and for the map that forgets $F_{k+1}$. The point is that the first factor is the multiplicity of a trivial character. We prove this by exhibiting, for every $c\in\mathcal G_{R,m}$, a permutation $w_c\in S_m$ without increasing subsequence of length $R+1$ such that $\Pi_R(Y_{w_c}(X))$ is the closure of the stratum of $c$ (Proposition~\ref{prop:generators}), and applying Haiman's theorem that the irreducible characters occurring at $C'_w$ have at most as many rows as the longest increasing subsequence of $w$ \cite[Prop.~4.1]{Hai}. The structure of the direct images rests on results of He \cite{He} on elements of minimal length in orbits of partial conjugation. The decomposition itself is, in another form, a case of theorems of Abreu and Nigro \cite{AN23} (the dictionary is in Remark~\ref{rem:othershapes}), and of Lusztig's theory of parabolic character sheaves \cite{Lus04} restricted to regular semisimple elements. Abreu and Nigro also propose to compute the characters by iterating the steps between consecutive $R$ \cite[Cor.~1.7 and the discussion before Conj.~1.8]{AN23}, and our argument carries out part of that programme. What is new is the permutations $w_c$ with few rows that generate the supports, the theorem that the multiplicities at the fixed flags are multiples of the trivial character (Proposition~\ref{prop:trivialsteps}), which is a statement about parabolic Lusztig varieties independent of its use here, and the extraction of the hook coefficients from the recursion; the relative hard Lefschetz theorem then gives their unimodality.

\subsection*{The two proofs compared, and smooth permutations}
The two proofs meet at the end vertices: $\Phi^{(a)}_1(\K w)$ is the graded multiplicity of the sign character in the multiplicity $M_{c_a}(w)$ of the cycle $c_a=23\cdots a1$, and $\Phi^{(a)}_n$ is obtained from $\Phi^{(a)}_1$ by the symmetry $w\mapsto w_0ww_0$ and a shift (Theorem~\ref{thm:endvertex}). So these two values are symmetric and unimodal. For the shape $(n)$ the functionals at all the vertices are proportional, $\Phi^{(n)}_v=q^{v-1}\Phi^{(n)}_1$ (Proposition~\ref{prop:onerow}), and the unimodality has a proof within the Hecke algebra (Corollary~\ref{cor:onerowalg}).

For the permutations whose Schubert variety is smooth, that is, those that avoid $3412$ and $4231$, the values at every vertex have a combinatorial formula. For $w\in S_n$ let $G_w$ be the graph on $[n]$ whose edges are the pairs $\{j,k\}$, $j<k$, such that the transposition of $j$ and $k$ is below $w$ in the Bruhat order; it is the incomparability graph of a natural unit interval order. An \emph{ascent} of an orientation is an edge directed from its smaller to its larger vertex, and a \emph{source} is a vertex with no incoming edge.

\begin{theorem}\label{thm:orientintro}
Let $w\in S_n$ have a smooth Schubert variety, and let $G_w$ be connected, $n\ge2$. For $1\le a\le n$ and $i\in[n]$,
\[
  \Phi^{(a)}_i\bigl(q^{\ell(w)/2}C'_w\bigr)=\sum_{O}\binom{s(O)-1}{n-a}\,q^{\operatorname{asc}(O)},
\]
the sum over the acyclic orientations $O$ of $G_w$ whose only sink is $i$, with $s(O)$ sources and $\operatorname{asc}(O)$ ascents. In particular the values of all the functionals at $w$ depend only on the graph $G_w$.
\end{theorem}

This is Theorem~\ref{thm:orientations}(3), which also treats the graphs that are not connected. The sum over $i$ is a formula for the coefficient of $e_{(a,1^{n-a})}$ in the chromatic quasisymmetric function of $G_w$; a different combinatorial description of that coefficient is due to Hwang \cite[Thm.~4.34]{Hwa} (Remark~\ref{rem:smooth}). The division among the vertices, and the fact that for smooth $w$ the multiplicities $M_{c_a}(w)$ also depend only on $G_w$ (Corollary~\ref{cor:smooth}), are the content of the theorem. The proof has two elementary ingredients beside the theorem of Grojnowski and Haiman: an identity that expresses the functionals of all the hooks at one vertex through diagonal entries of the matrices of Theorem~\ref{thm:levi} (Proposition~\ref{prop:vertextelescope}), and the fact that for smooth $w$ each of these entries is a single term (Lemma~\ref{lem:smoothblocks}). The formula does not hold for a singular $w$ with $G_w$ connected (Remark~\ref{rem:smooth}).

\subsection*{Organisation}
Section~\ref{sec:prelim} fixes conventions. The paper then has three parts.

\emph{Part~\ref{part:first}: positivity.} Section~\ref{sec:gbb} proves Theorem~\ref{thm:gbbintro} and its form for the maximal parabolic subalgebras, and records the case of the smooth permutations (Lemma~\ref{lem:smoothblocks}). Section~\ref{sec:pervertex} defines the functionals and proves parts (1) and (2) of Theorem~\ref{thm:pervertex}. Section~\ref{sec:stembridge} proves part (3), and the identity at one vertex (Proposition~\ref{prop:vertextelescope}). Section~\ref{sec:proofs} assembles the first proof, gives examples for $n=3,4$, and derives graded forms of the semiring, hook chain and Murnaghan--Nakayama corollaries of \cite{McN1} (Corollaries~\ref{cor:semiring}--\ref{cor:MN}).

\emph{Part~\ref{part:second}: unimodality.} This part contains the second proof; it can be read independently of Part~\ref{part:first}. Section~\ref{sec:unimodal} sets up the Lusztig varieties, the strata of the varieties of partial flags and the reduction to base elements. Section~\ref{sec:decomp} proves the decomposition of the direct images, constructs the generators with few rows, and proves the hook formula (Theorem~\ref{thm:hookformula}) and the unimodality.

\emph{Part~\ref{part:third}: the two proofs compared.} Section~\ref{sec:observations} compares the two proofs and shows that the functionals at the end vertices are the sign multiplicities of the pieces of Abreu and Nigro (Theorem~\ref{thm:endvertex}), so that they are symmetric and unimodal. The comparison rests on Proposition~\ref{prop:piecesbase}, which describes these pieces as relative traces on the Hecke algebra with explicit values on a set of base elements, and so determines them without geometry (Remark~\ref{rem:piecesalgebra}). Section~\ref{ssec:onerow} shows that for the shape $(n)$ the two decompositions coincide (Proposition~\ref{prop:onerow}), and proves the unimodality for this shape within the Hecke algebra, by a reduction of the rank (Theorem~\ref{thm:rankreduction}, Corollary~\ref{cor:onerowalg}). Section~\ref{ssec:endalgebra} proves the symmetry at the end vertices within the Hecke algebra and expresses the pieces through the matrix entries of the first proof (Propositions~\ref{prop:endsymmetry} and~\ref{prop:partialtraces}). Section~\ref{ssec:smooth} proves the orientation formula for the smooth permutations (Theorem~\ref{thm:orientations}). Section~\ref{ssec:open} lists open problems.

Every number in the paper is asserted by one of three accompanying scripts, available at \url{https://github.com/keithmcnulty/graded-hook-positivity} and archived as \cite{McNcode}. The first, \texttt{hooks\_graded\_examples.py}, also checks the statements of Part~\ref{part:first} for small $n$ (Remark~\ref{rem:computations} gives the exact ranges). The second, \texttt{hook\_formula\_check.py}, computes the factors of Examples~\ref{exa:hookn3} and~\ref{exa:hookn4} (Remark~\ref{rem:hookcomputations} says what it assumes and what it tests). The third, \texttt{hooks\_graded\_smooth.py}, checks Lemma~\ref{lem:smoothblocks}, Proposition~\ref{prop:vertextelescope} and the statements of Section~\ref{ssec:smooth} (ranges in Remark~\ref{rem:computations}). Each script labels its checks with the numbers of the statements they concern.

\section{Preliminaries}\label{sec:prelim}

\subsection{Permutations and the Hecke algebra}
Permutations are maps from positions to values, written in one-line notation, with $(uv)(x)=u(v(x))$. The simple transposition $s_i$ exchanges $i$ and $i+1$, so $ws_i$ exchanges the values of $w$ in positions $i$ and $i+1$. The length $\ell(w)$ is the number of inversions.

Let $A=\Z[q^{1/2},q^{-1/2}]$. The Hecke algebra $H_n$ is the $A$-algebra with basis $\{T_w:w\in S_n\}$ and relations $T_wT_s=T_{ws}$ if $\ell(ws)>\ell(w)$, and $T_s^2=(q-1)T_s+q$. The sign character $\eps\colon H_n\to A$ is $\eps(T_w)=(-1)^{\ell(w)}$. The elements $\K w=\sum_{x\le w}P_{x,w}(q)T_x$ form a basis of the $\Z[q]$-lattice spanned by the $T_x$, unitriangular with respect to the Bruhat order. For a simple reflection, $\K s=1+T_s$. If $s$ is a left descent of $u$ then $T_s\K u=q\,\K u$ \cite[Section~2]{KL79}; applying $\eps$ gives $-\eps(\K u)=q\,\eps(\K u)$, so
\begin{equation}\label{eq:epsK}
  \eps(\K u)=\delta_{u,e}.
\end{equation}
If $u=s_{i_1}\cdots s_{i_r}$ with distinct $i_1,\dots,i_r$, then
\begin{equation}\label{eq:distinct}
  \K u=\K{s_{i_1}}\cdots\K{s_{i_r}} ,
\end{equation}
because the product expands as the sum of $T_x$ over the $2^r$ subwords, which are the elements of the Bruhat interval $[e,u]$, each once, and $q^{-r/2}$ times this sum is bar-invariant; its coefficients $P_{x,u}=1$ satisfy the degree condition $\deg P_{x,u}\le(\ell(u)-\ell(x)-1)/2$ for $x<u$, so it is $C'_u$.

For $0\le k\le n$ let $S_{(k)}\subseteq S_n$ be the subgroup of permutations fixing the positions $1,\dots,k$, generated by $s_{k+1},\dots,s_{n-1}$, and let $H_{(k)}\subseteq H_n$ be its Hecke algebra. We write $H'=H_{(1)}$. It is identified with $H_{n-1}$ by $T_{1\oplus y}\leftrightarrow T_y$, where $(1\oplus y)(1)=1$ and $(1\oplus y)(i+1)=y(i)+1$.

\subsection{Trace functions}
A \emph{trace} on $H_n$ is an $A$-linear map $\tau\colon H_n\to\Q(q^{1/2})$ with $\tau(hh')=\tau(h'h)$. Over $\Q(q^{1/2})$ the algebra $H_n$ is split semisimple, with irreducible characters $\chi^\lambda_q$, $\lambda\vdash n$, specialising at $q=1$ to the irreducible characters $\chi^\lambda$ of $S_n$, and the traces are the $\Q(q^{1/2})$-linear combinations of the $\chi^\lambda_q$ \cite[Sections~8.1 and~9.1]{GP}. The \emph{characteristic} of $\tau=\sum_\lambda a_\lambda\chi^\lambda_q$ is $\ch\tau=\sum_\lambda a_\lambda s_\lambda$. So $\ch\eps=e_n$, and $\phi^\lambda_q$ is the trace with $\ch\phi^\lambda_q=m_\lambda$.

Let $P=H_k\otimes H_{n-k}\subseteq H_n$ be the parabolic subalgebra of $S_k\times S_{n-k}$, and let $D$ be the set of minimal length representatives of the left cosets of $S_k\times S_{n-k}$. Then $H_n=\bigoplus_{d\in D}T_dP$. For $h\in H_n$ define $h_{d'd}\in P$ by $hT_d=\sum_{d'\in D}T_{d'}h_{d'd}$. The elements of $D$ are the permutations $d_I$, for the subsets $I\subseteq[n]$ with $k$ elements, that are increasing on $[k]$ and on $[k+1,n]$ and map $[k]$ onto $I$; we also write $h_{I',I}=h_{d_{I'}d_I}$.

\begin{lemma}\label{lem:induced}
Let $M$ be a $P$-module, free of finite rank over $A$, let $C$ be an $A$-linear endomorphism of $M$, not necessarily $P$-linear, and put $\tau(a)=\tr_M(aC)$ for $a\in P$. Let $\widehat C$ be the endomorphism $T_d\otimes m\mapsto T_d\otimes Cm$ $(d\in D)$ of $H_n\otimes_PM$. Then
\[
  \tr_{H_n\otimes_PM}(h\widehat C)=\sum_{d\in D}\tau(h_{dd})\qquad(h\in H_n).
\]
Moreover, for traces $\tau_1$ of $H_k$ and $\tau_2$ of $H_{n-k}$, the map $h\mapsto\sum_{d\in D}(\tau_1\otimes\tau_2)(h_{dd})$, where $(\tau_1\otimes\tau_2)(a_1\otimes a_2)=\tau_1(a_1)\tau_2(a_2)$, is a trace of $H_n$ with characteristic $\ch\tau_1\cdot\ch\tau_2$. In particular this holds for the right side above whenever $\tau=\tau_1\otimes\tau_2$ on $P$.
\end{lemma}

\begin{proof}
$h\widehat C(T_d\otimes m)=hT_d\otimes Cm=\sum_{d'}T_{d'}\otimes h_{d'd}Cm$, and the diagonal blocks give the first statement. For the second, no module over $A$ is needed. The map is linear in $\tau_1$ and in $\tau_2$ over $\Q(q^{1/2})$, so we may take $\tau_1,\tau_2$ to be irreducible characters. Put $\mathbb K=\Q(q^{1/2})$; then $H_n\otimes_A\mathbb K=\bigoplus_{d\in D}T_d(P\otimes_A\mathbb K)$, with the same $h_{d'd}$, and $\tau_1,\tau_2$ are afforded by finite-dimensional modules $M_1,M_2$ over $H_k\otimes_A\mathbb K$ and $H_{n-k}\otimes_A\mathbb K$. The proof of the first statement uses only that $M$ is free of finite rank over the ring of scalars, so it applies over $\mathbb K$ with $M=M_1\otimes_{\mathbb K}M_2$ and $C=1$, and shows that $h\mapsto\sum_d(\tau_1\otimes\tau_2)(h_{dd})$ is the character of the induced module. The multiplicities of the irreducible characters in an induced character of $H_n$ are those at $q=1$ \cite[Section~9.1]{GP}, which are the Littlewood--Richardson coefficients, the structure constants of the product of Schur functions.
\end{proof}

\subsection{A lemma on Frobenius traces}
The positivity in Theorem~\ref{thm:gbb} comes from the following standard argument, which we isolate.

\begin{lemma}\label{lem:rigid}
Let $Q>1$ and $t_0\in\Z$, and for each $i\in\Z$ let $M^i$ be a finite-dimensional $\overline{\Q}_\ell$-vector space, zero for almost all $i$, with an automorphism $F$ all of whose eigenvalues are algebraic numbers with every complex absolute value equal to $Q^{(i-t_0)/2}$. Suppose that $m=\sum_ka_kq^k\in\Z[q]$ satisfies
\[
  \sum_i(-1)^{i+t_0}\tr\bigl(F^r,M^i\bigr)=m(Q^r)\qquad\text{for every }r\ge1 .
\]
Then every eigenvalue of $F$ is a power of $Q$, the eigenvalue $Q^k$ occurs only on $M^{t_0+2k}$, and $a_k$ is its algebraic multiplicity there. In particular $m\in\N[q]$.
\end{lemma}

\begin{proof}
Both sides are integer combinations of functions $r\mapsto\alpha^r$, and these are linearly independent for distinct $\alpha\ne0$. So for each $\alpha$, the sum over $i$ of $(-1)^{i+t_0}$ times the algebraic multiplicity of $\alpha$ on $M^i$ equals $a_k$ if $\alpha=Q^k$ and $0$ if $\alpha$ is not a power of $Q$. By the condition on absolute values, a given $\alpha$ occurs for at most one $i$, so there is no cancellation between degrees: an $\alpha$ that is not a power of $Q$ does not occur, and $Q^k$ occurs only for $i=t_0+2k$, where the sign is $+1$. No semisimplicity of $F$ is used.
\end{proof}

\subsection{Symmetry}
The bar involution of $H_n$ is the ring involution with $\overline{q^{1/2}}=q^{-1/2}$ and $\overline{T_w}=T_{w^{-1}}^{-1}$. It fixes $C'_w$, and $\tau(\overline h)=\overline{\tau(h)}$ for every $\tau$ that is a $\Z$-combination of the $\chi^\lambda_q$. Hence $q^{-\ell(w)/2}\tau(\K w)$ is bar-invariant, that is, the coefficients of $\tau(\K w)$ are symmetric about $q^{\ell(w)/2}$ \cite[remark after Conj.~2.1]{Hai}.

\subsection{Cells}\label{ssec:cells}
For $w\in S_n$ let $\mathrm{sh}(w)$ be the shape of the tableaux associated with $w$ by the Robinson--Schensted correspondence, $\mathrm{sh}(w)'$ its conjugate, and $\mathrm{lis}(w)$ the length of a longest increasing subsequence of the word of $w$. By Schensted's theorem, $\mathrm{lis}(w)$ is the length of the first row of $\mathrm{sh}(w)$, that is, the number of parts of $\mathrm{sh}(w)'$.

\begin{lemma}[Haiman]\label{lem:cells}
Let $w\in S_n$ and $\mu\vdash n$ with $\mu\not\trianglerighteq\mathrm{sh}(w)'$. Then $\K w$ acts by zero on the irreducible $H_n$-module over $\Q(q^{1/2})$ with character $\chi^\mu_q$; in particular $\chi^\mu_q(\K w)=0$. Hence $\chi^\mu_q(\K w)\ne0$ implies $\ell(\mu)\le\mathrm{lis}(w)$; and if $\K w$ acts by a non-zero map on a finite-dimensional $H_n$-module over $\Q(q^{1/2})$, then the module has an irreducible constituent with character $\chi^\mu_q$ and $\ell(\mu)\le\mathrm{lis}(w)$.
\end{lemma}

\begin{proof}
This is \cite[Prop.~4.1(3)]{Hai} and its proof; $\K w$ is a scalar multiple of $C'_w$. The two-sided Kazhdan--Lusztig cells of $S_n$ are given by the Robinson--Schensted correspondence, $C'_w$ lies in the cell indexed by $\mathrm{sh}(w)'$, the two-sided ideal $H_nC'_wH_n$ is spanned by the $C'_x$ in the cells indexed by partitions $\mu\trianglerighteq\mathrm{sh}(w)'$, and so $C'_w$ acts by zero on the cell module indexed by $\mu$ unless $\mu\trianglerighteq\mathrm{sh}(w)'$ \cite[proof of Prop.~4.1(3)]{Hai} (see also Geck \cite[Thms.~5.1,~5.6]{Gec06} for the order of the cells). Over $\Q(q^{1/2})$ the cell module indexed by $\mu$ is the irreducible module with character $\chi^\mu_q$ \cite{KL79}; in Haiman's labelling the cell of the longest element affords the character $T_x\mapsto q^{\ell(x)}$, which is $\chi^{(n)}_q$. For the last statements, a module over the split semisimple algebra $H_n\otimes\Q(q^{1/2})$ is a direct sum of irreducible modules, so $\K w$ acts by a non-zero map on one of them; and $\mu\trianglerighteq\mathrm{sh}(w)'$ implies $\ell(\mu)\le\ell(\mathrm{sh}(w)')=\mathrm{lis}(w)$.
\end{proof}

Trinh extends Lemma~\ref{lem:cells}, in the form of the vanishing of the coefficients of the monomial characters, to all Weyl groups \cite[Prop.~1.10]{Tri}.

\part{Positivity: the vertex functionals}\label{part:first}

\section{Graded Billey--Braden}\label{sec:gbb}

Every $y\in S_n$ factors uniquely as $y=\delta_c(1\oplus y')$ with $c=y(1)$ and $y'\in S_{n-1}$, and $\ell(y)=(c-1)+\ell(y')$. So $T_y=T_{\delta_c}T_{1\oplus y'}$ and $H_n=\bigoplus_cT_{\delta_c}H'$, which justifies \eqref{eq:iota}. In terms of the $T$ basis, the coefficient of $T_{y'}$ in $\iota(h)_{c,v}$ is the coefficient of $T_{\delta_c(1\oplus y')}$ in $hT_{\delta_v}$. For a permutation $p\in S_n$ with $p(v)=c$ let $p'\in S_{n-1}$ be the pattern of $p$ with position $v$ and value $c$ deleted. Since $(p\delta_v)(1)=p(v)$ and $p\delta_v$ takes the other values of $p$ in their original order,
\begin{equation}\label{eq:pdelta}
  p\,\delta_v=\delta_c\,(1\oplus p')\qquad(p(v)=c).
\end{equation}
At $q=1$, therefore, $\iota(\pi)_{c,v}=[\pi(v)=c]\,\pi'$ for $\pi\in S_n$.

\begin{theorem}[Grojnowski--Haiman {\cite[Cor.~3.9]{GH}}, rank one]\label{thm:gbb}
Let $u\in S_n$ and $v,c\in[n]$. There are polynomials $m^{(v,c)}_{u',u}(q)\in\N[q]$, $u'\in S_{n-1}$, such that
\[
  \iota(\K u)_{c,v}=\sum_{u'\in S_{n-1}}m^{(v,c)}_{u',u}(q)\,\K{u'} .
\]
Equivalently, for every $p\in S_n$ with $p(v)=c$,
\begin{equation}\label{eq:gbb}
  \sum_{x\in S_n}N^{p\delta_v}_{x,\delta_v}(q)\,P_{x,u}(q)=\sum_{u'\in S_{n-1}}m^{(v,c)}_{u',u}(q)\,P_{p',u'}(q),
\end{equation}
where $N^y_{x,w}$ are the structure constants, $T_xT_w=\sum_yN^y_{x,w}T_y$.
\end{theorem}

At $q=1$, $N^{p\delta_v}_{x,\delta_v}(1)=\delta_{x,p}$, and \eqref{eq:gbb} becomes $P_{p,u}(1)=\sum_{u'}m^{(v,c)}_{u',u}(1)P_{p',u'}(1)$, the identity of Billey and Braden used in \cite[eq.~(3)]{McN1}.

Theorem~\ref{thm:gbb} is the case $k=1$ of Theorem~\ref{thm:levi} below, which follows from \cite[Cor.~3.9]{GH} in a few lines (first proof of Theorem~\ref{thm:levi}). That argument is all that the first proof of Theorem~\ref{thm:main}, the proof of positivity, needs from this section. The geometric proof that we give now proves more: it identifies the coefficients of $m^{(v,c)}_{u',u}$ as dimensions of multiplicity spaces \eqref{eq:dims}.

\begin{proof}[Geometric proof]
The two statements are equivalent by \eqref{eq:pdelta}: the left side of \eqref{eq:gbb} is the coefficient of $T_{p\delta_v}$ in $\K uT_{\delta_v}$, that is, the coefficient of $T_{p'}$ in $\iota(\K u)_{c,v}$, and the right side is the coefficient of $T_{p'}$ in $\sum_{u'}m^{(v,c)}_{u',u}\K{u'}$. We prove \eqref{eq:gbb} as an identity of polynomials by proving it when $q$ is replaced by any power $Q$ of a fixed prime power.

\emph{Flags.} Let $G=GL_n$ over $\overline{\F}_Q$ with its $\F_Q$-structure, $B$ the upper triangular Borel subgroup and $\Fl=G/B$. A point $gB$ is the flag whose $i$-th space is spanned by the first $i$ columns of $g$. For $y\in S_n$ let $E_y$ be the coordinate flag with columns $e_{y(1)},\dots,e_{y(n)}$, and $E=E_e$. Two flags $gB,g'B$ are in relative position $w$, written $\pos(gB,g'B)=w$, if $g^{-1}g'\in BwB$. The Schubert cell of $x$ is $\{z:\pos(E,z)=x\}$, and $X_u$ is the closure of the cell of $u$. The Hecke algebra specialised at $q=Q$ is the convolution algebra of $G(\F_Q)$-invariant functions on $\Fl(\F_Q)\times\Fl(\F_Q)$, with $T_w$ the indicator function of relative position $w$, so
\begin{equation}\label{eq:structure}
  N^y_{x,w}(Q)=\#\{z\in\Fl(\F_Q):\pos(E,z)=x,\ \pos(z,E_y)=w\}.
\end{equation}
Let $\IC_u$ be the intersection complex of $X_u$ with coefficients in $\overline{\Q}_\ell$, normalised to be the constant sheaf on the open cell. With this normalisation $\IC_u$ is pure of weight $0$ (the perverse sheaf is $\IC_u[\ell(u)]$, pure of weight $\ell(u)$), and the alternating trace of the Frobenius $F$ of $\F_Q$ on its stalk complex at an $\F_Q$-point of the cell of $x$ is $P_{x,u}(Q)$ \cite{KL80}.

\emph{The torus.} Let $\vartheta\colon\mathbb G_m\to G$ scale $e_c$ and fix the other basis vectors. A flag is fixed by $\vartheta$ if and only if each of its spaces is the sum of its intersections with $\langle e_c\rangle$ and with $V'=\langle e_j:j\ne c\rangle$. Let $F_{v,c}$ be the set of fixed flags whose $v$-th space is the first to contain $e_c$. Removing $e_c$ identifies $F_{v,c}$ with the flag variety $\Fl(V')$ of $V'$, and $F_{v,c}$ is a connected component of the fixed locus. The coordinate flags in $F_{v,c}$ are the $E_p$ with $p(v)=c$, and $E_p$ corresponds to the coordinate flag of $p'$ in $\Fl(V')$. The centraliser $L=GL(V')\times GL_1$ of $\vartheta$ acts on $F_{v,c}$, and the orbits of $B\cap L$ on $F_{v,c}$ are the Schubert cells of $\Fl(V')$, indexed by $p'\in S_{n-1}$.

\emph{The attracting cell.} For $p$ with $p(v)=c$, let $A_p$ be the set of flags with columns $e_{p(i)}+a_ie_c$ for $i<v$ and $e_{p(i)}$ for $i\ge v$, with arbitrary $a_1,\dots,a_{v-1}$. For $z\in A_p$, $\vartheta(t)z\to E_p$ as $t\to0$. Conversely, every flag with limit $E_p$ lies in $A_p$. Indeed, the flags with columns $e_{p(i)}+\sum_{j>i}a_{ji}e_{p(j)}$ form an open neighbourhood of $E_p$ that is stable under $\vartheta$, with affine coordinates $a_{ji}$ on which $\vartheta(t)$ acts by $t$ if $j=v$, by $t^{-1}$ if $i=v$, and trivially otherwise. A flag with limit $E_p$ lies in this neighbourhood, and its coordinates of weight $\le0$ vanish. So the attracting set $\{z:\lim_{t\to0}\vartheta(t)z=E_p\}$ is the affine space $A_p$ of dimension $v-1$, as in the decomposition of Bia\l ynicki-Birula \cite{BB73}. In matrix terms $A_p=p\,VB/B$ with $V=\{1+\sum_{i<v}a_iE_{v,i}\}$, because $pE_{v,i}p^{-1}=E_{c,p(i)}$. The root subgroups in $V$ are the $E_{v,i}$ with $i<v$, that is, the $E_{\delta_v(1),\delta_v(j)}$ with $2\le j\le v$. These are exactly the root subgroups of $\delta_vB\delta_v^{-1}$ below the diagonal, so $VB=\delta_vB\delta_v^{-1}B$ and
\begin{equation}\label{eq:Ap}
  A_p=p\,\delta_vB\delta_v^{-1}B/B=\{z\in\Fl:\pos(z,E_{p\delta_v})=\delta_v\}.
\end{equation}
By \eqref{eq:structure} and \eqref{eq:Ap}, the number of $\F_Q$-points of $A_p$ in the Schubert cell of $x$ is $N^{p\delta_v}_{x,\delta_v}(Q)$.

\emph{Hyperbolic localization.} Let $X^+$ be the attracting set of $F_{v,c}$, with inclusion $g^+\colon X^+\to\Fl$ and limit map $\pi^+\colon X^+\to F_{v,c}$, and let $\mathcal Q=(\pi^+)_!(g^+)^*\IC_u$, the hyperbolic localization of $\IC_u$ \cite[Section~3, eq.~(1)]{Bra03}. The group $B\cap L$ commutes with the cocharacter defining $F_{v,c}$, so it preserves $X^+$ and $\pi^+$ is $(B\cap L)$-equivariant; since $\IC_u$ is $B$-equivariant, $\mathcal Q$ is $(B\cap L)$-equivariant, and so are the simple constituents of its perverse cohomology sheaves, which are therefore intersection complexes of $(B\cap L)$-orbit closures. Below only the additivity of traces of Frobenius in the Grothendieck group is used, not a splitting of $\mathcal Q$ over $\F_Q$. The stalk of $\mathcal Q$ at $E_p$ is $R\Gamma_c(A_p,\IC_u|_{A_p})$, so by the Grothendieck trace formula and the last paragraph
\begin{equation}\label{eq:stalk}
  \sum_i(-1)^i\tr\bigl(F,\mathcal H^i(\mathcal Q)_{E_p}\bigr)=\sum_{x}N^{p\delta_v}_{x,\delta_v}(Q)\,P_{x,u}(Q),
\end{equation}
the left side of \eqref{eq:gbb}. The complex $\IC_u$ is $B$-equivariant, hence weakly equivariant for $\vartheta$, so by Braden's theorem \cite[Thm.~8]{Bra03}, which applies to weakly equivariant mixed complexes on a normal variety with an action of $\mathbb G_m$, $\mathcal Q$ is pure of weight $0$. It is equivariant for the connected group $B\cap L$. Hence each perverse cohomology sheaf ${}^p\mathcal H^i(\mathcal Q)$ is pure of weight $i$ \cite[5.4.1,~5.4.4]{BBD}, and it is geometrically semisimple \cite[5.3.8]{BBD}: over $\overline{\F}_Q$ it is a direct sum of intersection complexes of closures of $(B\cap L)$-orbits. The coefficients are constant, because the orbits are affine spaces and the stabilisers in the connected solvable group $B\cap L$ are connected. So, over $\overline{\F}_Q$,
\[
  {}^p\mathcal H^i(\mathcal Q)\cong\bigoplus_{u'\in S_{n-1}}\IC'_{u'}[\ell(u')]\otimes M^i_{u'},
\]
where $\IC'_{u'}$ is the intersection complex of the Schubert variety of $u'$ in $F_{v,c}\cong\Fl(V')$ and
\[
  M^i_{u'}=\operatorname{Hom}\bigl(\IC'_{u'}[\ell(u')],{}^p\mathcal H^i(\mathcal Q)\bigr),
\]
the space of \emph{all} homomorphisms between the base changes of these perverse sheaves to $\overline{\F}_Q$ (not only those commuting with Frobenius), is finite-dimensional. The isomorphism is the evaluation map, so it is canonical. Both $\IC'_{u'}[\ell(u')]$ and ${}^p\mathcal H^i(\mathcal Q)$ are defined over $\F_Q$; their Weil structures give an automorphism $F$ of $M^i_{u'}$ by conjugation, and the evaluation map is compatible with the Frobenius actions on its two sides. We always take $\IC'_{u'}$ with its standard structure over $\F_Q$ (constant sheaf with trivial Frobenius on the open cell), so any twist is carried by $M^i_{u'}$. Since $\IC'_{u'}[\ell(u')]$ is pure of weight $\ell(u')$, $M^i_{u'}$ is pure of weight $i-\ell(u')$. The action of $F$ on $M^i_{u'}$ need not be semisimple; only traces are used. The perverse degree contributes the sign $(-1)^i$ and the shift by $\ell(u')$ the sign $(-1)^{\ell(u')}$. Taking traces of $F^r$ at $E_p$, and using \eqref{eq:stalk} over $\F_{Q^r}$,
\begin{equation}\label{eq:traces}
  \sum_{x}N^{p\delta_v}_{x,\delta_v}(Q^r)\,P_{x,u}(Q^r)=\sum_{u'}\mu_{u'}(r)\,P_{p',u'}(Q^r),\qquad
  \mu_{u'}(r)=\sum_i(-1)^{i+\ell(u')}\tr\bigl(F^r,M^i_{u'}\bigr),
\end{equation}
for every $r\ge1$ and every $p$ with $p(v)=c$.

\emph{The multiplicities are polynomials in $\N[q]$.} The matrix $(P_{p',u'})$ is unitriangular with entries in $\Z[q]$, and the left side of \eqref{eq:traces} is a polynomial in $Q^r$ with integer coefficients. Solving \eqref{eq:traces} for the $\mu_{u'}(r)$ shows that there are $m_{u'}\in\Z[q]$, independent of $r$, with $\mu_{u'}(r)=m_{u'}(Q^r)$ for all $r$. By Lemma~\ref{lem:rigid} with $t_0=\ell(u')$, $m_{u'}\in\N[q]$; more precisely $F$ acts on $M^{\ell(u')+2k}_{u'}$ with the single eigenvalue $Q^k$, $M^i_{u'}=0$ when $i-\ell(u')$ is odd or negative, and
\begin{equation}\label{eq:dims}
  m_{u'}(q)=\sum_{k\ge0}\dim M^{\ell(u')+2k}_{u'}\;q^k .
\end{equation}
Put $m^{(v,c)}_{u',u}=m_{u'}$. Then \eqref{eq:traces} is \eqref{eq:gbb} at $q=Q^r$ for all $r$, so \eqref{eq:gbb} holds identically.
\end{proof}

The geometric proof uses nothing special to rank one, and the general case of a maximal parabolic subgroup is needed elsewhere, so we record it. Let $1\le k\le n-1$, and let $P=H_k\otimes H_{n-k}$, $D$ and $h_{d'd}$ be as in Section~\ref{sec:prelim}. For $u''\in S_k$ and $u'\in S_{n-k}$ let $u''\times u'\in S_k\times S_{n-k}\subseteq S_n$, so that $\K{u''\times u'}=\K{u''}\otimes\K{u'}$ in $P$.

\begin{theorem}[Grojnowski--Haiman {\cite[Cor.~3.9]{GH}}]\label{thm:levi}
For every $u\in S_n$ and all $d,d'\in D$ there are polynomials $m^{(d,d')}_{u'',u',u}(q)\in\N[q]$ with
\[
  (\K u)_{d'd}=\sum_{u''\in S_k,\ u'\in S_{n-k}}m^{(d,d')}_{u'',u',u}(q)\,\K{u''\times u'} .
\]
\end{theorem}

For $k=1$, $d=\delta_v$ and $d'=\delta_c$ this is Theorem~\ref{thm:gbb}.

\begin{proof}[First proof, from {\cite{GH}}]
We recall the conventions of \cite[3.1, 3.8]{GH}. The Hecke algebra has the basis $T_w$ with $(T_s-q)(T_s+1)=0$, which is our quadratic relation, and $C_w=T_w+\sum_{v<w}P_{v,w}(q)T_v$, which is $q^{\ell(w)/2}C'_w$ in the notation of \cite{KL79} \cite[footnote~1]{GH}, that is, our $\K w$. For a subset $J$ of the simple reflections, $W^J$ is the set of the $x\in W$ that are minimal in their left coset $xW_J$, and $T\!C_w=T_xC_v$ when $w=xv$ with $x\in W^J$ and $v\in W_J$. In this notation \cite[Cor.~3.9]{GH} reads: ``The coefficients $d^w_{vu}(q)$ in the expansion $C_w\,T\!C_u=\sum_vd^w_{vu}(q)\,T\!C_v$ are polynomials in $q^{\pm1}$ with non-negative coefficients.'' It is obtained there from \cite[Thm.~3.2]{GH}, on right multiplication in the basis $C_vT_x$, by the anti-automorphism $T_w\mapsto T_{w^{-1}}$. Apply it to $W=S_n$, $W_J=S_k\times S_{n-k}$, whose minimal left coset representatives are the elements of $D$, and to $u=d$, so that $T\!C_u=T_d$: in our notation it says that $\K uT_d$ is a combination of the elements $T_{d'}\K{u''\times u'}$, $d'\in D$, with coefficients in $\N[q^{\pm1}]$. By the definition of $h_{d'd}$, the coefficient of $T_{d'}\K{u''\times u'}$ is the coefficient of $\K{u''\times u'}$ in $(\K u)_{d'd}$. On the other hand $\K uT_d$ is a $\Z[q]$-combination of the $T_y$, the elements $T_{d'}T_{y''\times y'}$ are the $T_y$, $y\in S_n$, and the matrix expressing the $\K{u''\times u'}$ in the $T_{y''\times y'}$ is unitriangular with entries in $\Z[q]$. So the coefficients lie in $\Z[q]\cap\N[q^{\pm1}]=\N[q]$.
\end{proof}

\begin{proof}[Second proof, geometric]
The geometric proof of Theorem~\ref{thm:gbb} applies with the following changes, which we give in full. Later sections use the first proof, except Lemma~\ref{lem:smoothblocks}, whose proof uses this one and its notation (the attracting sets, the components $F_{I,J}$ and the torus weights); the interpretation \eqref{eq:dims} of the coefficients is used only for $k=1$. As there, this proof also gives the coefficients of the $m^{(d,d')}_{u'',u',u}$ as dimensions of multiplicity spaces. An element $d\in D$ is increasing on $[k]$ and on $[n]\setminus[k]$, and it is determined by the set $d([k])$. Fix $d,d'$ and put $I=d([k])$, $J=d'([k])$. Here $I$ is a set of positions and $J$ a set of values: $J$ indexes the basis vectors that the torus scales, and $I$ the steps of a flag at which they enter. The permutations $p$ with $p(I)=J$ are the $p=d'(p''\times p')d^{-1}$ with $p''\in S_k$, $p'\in S_{n-k}$, and $\ell(pd)=\ell(d')+\ell(p'')+\ell(p')$; so the coefficient of $T_{p''\times p'}$ in $(\K u)_{d'd}$ is the coefficient of $T_{pd}$ in $\K uT_d$, which is $\sum_xN^{pd}_{x,d}P_{x,u}$. Let $\vartheta$ scale the $e_c$ with $c\in J$ and fix the other basis vectors, and let $V_J=\langle e_c:c\in J\rangle$, $V'=\langle e_j:j\notin J\rangle$. The fixed flags are those whose spaces are sums of their intersections with $V_J$ and $V'$; those for which the dimension of the intersection with $V_J$ jumps exactly at the steps $i\in I$ form a component $F_{I,J}\cong\Fl(V_J)\times\Fl(V')$, whose coordinate flags are the $E_p$ with $p(I)=J$. The centraliser of $\vartheta$ is $L=GL(V_J)\times GL(V')$, and the orbits of $B\cap L$ on $F_{I,J}$ are the products of Schubert cells, indexed by $(p'',p')$. On the coordinates $a_{ji}$, $j>i$, of the neighbourhood of $E_p$ used before, $\vartheta(t)$ acts by $t$ if $j\in I$ and $i\notin I$, by $t^{-1}$ if $i\in I$ and $j\notin I$, and trivially otherwise. So the attracting set $A_p$ of $E_p$ consists of the flags with columns $e_{p(i)}+\sum a_{i,i'}e_{p(i')}$ for $i\notin I$, the sum over the $i'\in I$ with $i'>i$, and $e_{p(i)}$ for $i\in I$. The pairs $(i,i')$ are the pairs $(d(b),d(a))$ with $a\le k<b$ and $d(a)>d(b)$, that is, the inversions of $d$, so $A_p=p\,VB/B$ where $V$ is the product of the root subgroups $E_{d(a),d(b)}$ over the inversions $(a,b)$ of $d$. These are the root subgroups of $dBd^{-1}$ below the diagonal, so $VB=dBd^{-1}B$ and $A_p=\{z:\pos(z,E_{pd})=d\}$, an affine space of dimension $\ell(d)$ meeting the Schubert cell of $x$ in $N^{pd}_{x,d}(Q)$ points over $\F_Q$, by \eqref{eq:structure}. Let $\mathcal Q$ be the hyperbolic localization of $\IC_u$ to $F_{I,J}$, defined as before. Its stalk at $E_p$ is $R\Gamma_c(A_p,\IC_u|_{A_p})$, so the alternating trace of Frobenius on it is $\sum_xN^{pd}_{x,d}(Q)P_{x,u}(Q)$, as in \eqref{eq:stalk}. Braden's theorem \cite[Thm.~8]{Bra03} applies as before, so $\mathcal Q$ is pure of weight $0$. It is equivariant for $B\cap L=(B\cap GL(V_J))\times(B\cap GL(V'))$, a connected solvable group whose orbits on $F_{I,J}$ are affine spaces with connected stabilisers. So, as before, each ${}^p\mathcal H^i(\mathcal Q)$ is pure of weight $i$ and geometrically semisimple \cite[5.3.8, 5.4.1, 5.4.4]{BBD}, the simple perverse sheaves that can occur in ${}^p\mathcal H^i(\mathcal Q)$ are the $\IC''_{u''}\boxtimes\IC'_{u'}$ shifted by $\ell(u'')+\ell(u')$, with stalk traces $P_{p'',u''}(Q)P_{p',u'}(Q)$, and the matrix $(P_{p'',u''}P_{p',u'})$ is unitriangular. The multiplicity spaces are the spaces of homomorphisms over $\overline{\F}_Q$ from $\IC''_{u''}\boxtimes\IC'_{u'}[\ell(u'')+\ell(u')]$, which is pure of weight $\ell(u'')+\ell(u')$, to ${}^p\mathcal H^i(\mathcal Q)$, with Frobenius acting by conjugation as before; they are pure of weight $i-\ell(u'')-\ell(u')$. Taking traces of $F^r$ at $E_p$ gives, for every $r\ge1$ and all $p''$, $p'$, the analogue of \eqref{eq:traces}:
\[
  \sum_xN^{pd}_{x,d}(Q^r)\,P_{x,u}(Q^r)=\sum_{u'',u'}\mu_{u'',u'}(r)\,P_{p'',u''}(Q^r)\,P_{p',u'}(Q^r),
\]
where $\mu_{u'',u'}(r)$ is the alternating trace of $F^r$ on the multiplicity spaces of $\IC''_{u''}\boxtimes\IC'_{u'}$, with the sign $(-1)^{i+\ell(u'')+\ell(u')}$ in perverse degree $i$. The left side is a polynomial in $Q^r$ with integer coefficients and the matrix on the right is unitriangular with entries in $\Z[q]$, so $\mu_{u'',u'}(r)=m_{u'',u'}(Q^r)$ for polynomials $m_{u'',u'}\in\Z[q]$ independent of $r$. Lemma~\ref{lem:rigid} with $t_0=\ell(u'')+\ell(u')$ gives $m_{u'',u'}\in\N[q]$, with coefficients the dimensions of the multiplicity spaces as in \eqref{eq:dims}. Put $m^{(d,d')}_{u'',u',u}=m_{u'',u'}$. The displayed identity then holds at $q=Q^r$ for all $r$, hence identically, and by the first paragraph it says that the coefficient of $T_{p''\times p'}$ is the same on the two sides of the statement, for all $p''$, $p'$.
\end{proof}

\begin{corollary}[induction products]\label{cor:indprod}
Let $\tau''$ and $\tau'$ be traces of $H_k$ and $H_{n-k}$, and let $\tau$ be the trace of $H_n$ with $\ch\tau=\ch\tau''\cdot\ch\tau'$. Then for every $u\in S_n$
\[
  \tau(\K u)=\sum_{d\in D}\ \sum_{u''\in S_k,\ u'\in S_{n-k}}m^{(d,d)}_{u'',u',u}(q)\,\tau''(\K{u''})\,\tau'(\K{u'}) .
\]
In particular, if $\tau''$ and $\tau'$ take values in $\N[q]$ on the elements $\K{u''}$ and $\K{u'}$, then $\tau$ takes values in $\N[q]$ on the elements $\K u$.
\end{corollary}

\begin{proof}
By Lemma~\ref{lem:induced}, $\tau(h)=\sum_{d\in D}(\tau''\otimes\tau')(h_{dd})$. Apply Theorem~\ref{thm:levi} to $h=\K u$.
\end{proof}

\begin{remark}\label{rem:restriction}
Let $\mathrm{Ch}_u=\sum_{\lambda\vdash n}\chi^\lambda_q(\K u)\,s_\lambda$. For $\tau''=\eps$ only $u''=e$ contributes, since $\eps(\K{u''})=\delta_{u'',e}$, and Corollary~\ref{cor:indprod} for $\tau'=\chi^\mu_q$, $\mu\vdash n-k$, reads
\[
  e_k^\perp\,\mathrm{Ch}_u=\sum_{u'\in S_{n-k}}\Bigl(\sum_{d\in D}m^{(d,d)}_{e,u',u}(q)\Bigr)\mathrm{Ch}_{u'},
\]
where $e_k^\perp$ is the adjoint of multiplication by $e_k$. For the trivial character $\mathbf 1_q$ of $H_k$, with $\mathbf 1_q(T_x)=q^{\ell(x)}$, the same argument gives
\[
  h_k^\perp\,\mathrm{Ch}_u=\sum_{u'\in S_{n-k}}\Bigl(\sum_{d\in D}\sum_{u''\in S_k}m^{(d,d)}_{u'',u',u}(q)\,\mathbf 1_q(\K{u''})\Bigr)\mathrm{Ch}_{u'},
  \qquad\mathbf 1_q(\K{u''})=\sum_{x\le u''}P_{x,u''}(q)\,q^{\ell(x)}\in\N[q].
\]
For example, for $n=3$, $k=2$ and $u=213$ the three diagonal blocks are $\K{21}\otimes1$, $1$ and $q$, and the coefficient of $\mathrm{Ch}_{1}$ is $(1+q)+1+q=2+2q$. So restriction of the graded character of $\K u$ to a maximal Young subgroup is positive in this sense. Only the diagonal entries $d'=d$ enter here; Section~\ref{sec:pervertex} uses the off-diagonal entries of the case $k=1$.

Trinh \cite[Prop.~1.9]{Tri} proves, for every Weyl group $W$, that if $z$ lies in a parabolic subgroup $W'$, then his coefficients for $(W,z)$ are non-negative integer sums of those for $(W',z)$, so that positivity and unimodality pass from $W'$ to $W$; for $S_n$ this refines \cite[Prop.~4.1(2)]{Hai}. Corollary~\ref{cor:indprod} is of a different kind: there $u\in S_n$ is arbitrary, and the trace is an induction product.
\end{remark}

\begin{exa}\label{exa:gbb}
For $n=3$ the entries $\iota(\K u)_{c,v}$, with rows indexed by $c$ and columns by $v$, are
\[
\iota(\K{321})=\begin{pmatrix}\K{21}&q\K{21}&q^2\K{21}\\ \K{21}&q\K{21}&q^2\K{21}\\ \K{21}&q\K{21}&q^2\K{21}\end{pmatrix},
\qquad
\iota(\K{231})=\begin{pmatrix}\K{21}&q\K{12}&q^2\K{12}\\ \K{21}&q\K{12}&q^2\K{12}\\ 0&\K{21}&q\K{21}\end{pmatrix}.
\]
For $n=2$, $\iota(\K{21})=\bigl(\begin{smallmatrix}1&q\\1&q\end{smallmatrix}\bigr)$; the entry $q$ in the column $v=2$ is the trace of Frobenius on $H^2_c$ of the attracting cell $\mathbb A^1$. The power of $q$ depends on the column $v$: the multiplicities are not symmetric about a common centre. For $n\le6$ every multiplicity $m^{(v,c)}_{u',u}$ has been computed, and all are in $\N[q]$.
\end{exa}

\subsection*{Smooth permutations}
For the permutations whose Schubert variety is smooth, the diagonal entries of Theorem~\ref{thm:levi} are single terms. This is used in Section~\ref{ssec:smooth}, and nowhere else.

For $j<k$ let $t_{jk}$ be the transposition of $j$ and $k$. For $w\in S_n$ let $G_w$ be the graph on $[n]$ whose edges are the pairs $\{j,k\}$, $j<k$, with $t_{jk}\le w$ in the Bruhat order. If $j\le j'<k'\le k$ then $t_{j'k'}\le t_{jk}$; so with $m_j=\max\bigl(\{j\}\cup\{k:t_{jk}\le w\}\bigr)$ the edges of $G_w$ are the pairs $\{j,k\}$ with $j<k\le m_j$, and $m_1\le\dots\le m_n=n$. Thus $G_w$ is the incomparability graph of a natural unit interval order, as in Corollary~\ref{cor:chromatic}; it is connected if and only if $m_j>j$ for all $j<n$, that is, if and only if every $k\ge2$ has a neighbour $j<k$. In the coordinates $a_{kj}$, $j<k$, of the neighbourhood of $E$ formed by the flags of the unitriangular lower matrices, the tangent space of $X_w$ at $E$ is the span of the coordinate directions $a_{kj}$ with $t_{jk}\le w$: by \cite[Proposition~2 and equations (4)--(7)]{LS84} the Jacobian matrix at $E$ of the equations of $X_w$ has at most one non-zero entry in each row, and its non-zero columns are those of the $a_{kj}$ with $t_{jk}\not\le w$; the argument is valid in every characteristic, as noted there. So the dimension of this tangent space is the number of edges of $G_w$ \cite[Theorem~1]{LS84}, see also \cite[Section~5.3]{BL00}. Hence $G_w$ has at least $\ell(w)$ edges, and exactly $\ell(w)$ if and only if $X_w$ is smooth at $E$, that is, smooth: the singular locus is closed and stable under $B$, so it contains $E$ if it is not empty. We call $w$ \emph{smooth} if $X_w$ is; these are the $w$ that avoid the patterns $3412$ and $4231$ \cite[Section~8.1]{BL00}, the permutations of Section~\ref{sec:intro} for which the positivity for hooks was known. Inversion preserves the Bruhat order and the transpositions, so $G_{w^{-1}}=G_w$. Every such graph occurs for a smooth $w$: for a Hessenberg function $m$, that is, $j\le m_j\le m_{j+1}$ and $m_n=n$, the variety of the flags $F$ with $F_j\subseteq E_{m_j}$ for all $j$ is closed, irreducible and stable under $B$, and it is smooth, being an iterated bundle of projective spaces; so it is $X_w$ for the greatest $w$ with $w(j)\le m_j$ for all $j$, the codominant permutation of $m$, and $t_{jk}\le w$ if and only if $k\le m_j$. So $G_w$ is the graph of $m$, the graph $G$ of Corollary~\ref{cor:chromatic}.

\begin{lemma}[diagonal entries for smooth permutations]\label{lem:smoothblocks}
Let $w\in S_n$ be smooth, let $I\subseteq[n]$ have $r$ elements, and $I^c=[n]\setminus I$. There are smooth permutations $u_I\in S_r$ and $u_{I^c}\in S_{n-r}$, whose graphs are the subgraphs of $G_w$ induced on $I$ and on $I^c$, relabelled by the order-preserving bijections to $[r]$ and $[n-r]$, such that
\[
  (\K w)_{I,I}=q^{\gamma(I)}\,\K{u_I}\otimes\K{u_{I^c}},\qquad\gamma(I)=\#\bigl\{\{j,k\}\in E(G_w):\ j<k,\ j\notin I,\ k\in I\bigr\}.
\]
\end{lemma}

\begin{proof}
We use the second proof of Theorem~\ref{thm:levi} and its notation, with $k=r$, $d=d'=d_I$ and $J=I$, and write $(\K w)_{I,I}$ for $(\K w)_{dd}$. The permutations $p$ with $p(I)=I$ are the $p=d(p''\times p')d^{-1}$, and at $q=Q$ the coefficient of $T_{p''\times p'}$ in $(\K w)_{I,I}$ is $\sum_xN^{pd}_{x,d}(Q)P_{x,w}(Q)$, where $N^{pd}_{x,d}(Q)$ is the number of $\F_Q$-points of the attracting set $A_p$ of $E_p$ in the Schubert cell of $x$. Since $X_w$ is smooth, $P_{x,w}=1$ for all $x\le w$ \cite{KL80}. So this coefficient is the number of $\F_Q$-points of $A_p\cap X_w$.

Let $Z=X_w\cap F_{I,I}$. The components $F_{I',J'}$ are open and closed in the fixed locus of $\vartheta$ on the flag variety, so $Z$ is open and closed in the fixed locus of $\vartheta$ on the smooth variety $X_w$, and it is smooth \cite[Section~4]{BB73}. It is closed and stable under the connected group $B\cap L$, so each of its irreducible components is stable, and contains a fixed point of $B\cap L$; the only fixed point of $B\cap L$ on $F_{I,I}\cong\Fl(V_I)\times\Fl(V')$ is the flag $E$ itself. The irreducible components of a smooth variety are disjoint, so $Z$ is irreducible. An irreducible closed $(B\cap L)$-stable subset is the closure of one orbit, so $Z=X_{u''}\times X_{u'}$ for some $u''\in S_r$ and $u'\in S_{n-r}$, and both factors are smooth because $Z$ is. Put $u_I=u''$ and $u_{I^c}=u'$. For $j<k$ in $I$ the transposition $t_{jk}$ preserves $I$ and is $d(t''\times e)d^{-1}$, where $t''$ exchanges the ranks of $j$ and $k$ in $I$; so $t''\le u''$ if and only if $E_{t_{jk}}\in Z$, that is, $t_{jk}\le w$. This identifies the graph of $u''$, and in the same way that of $u'$.

The set $A_p\cap X_w$ is the attracting set of $E_p$ in $X_w$; it is empty unless $E_p\in Z$, that is, $p''\le u''$ and $p'\le u'$. Let $E_p\in Z$. By \cite[Section~4]{BB73}, over $\overline{\F}_Q$ the attracting sets in $X_w$ of the points of the connected smooth variety $Z$ are affine spaces of one dimension $\gamma$, the number of weights $1$ of $\vartheta$ on the tangent space of $X_w$ at any point of $Z$. On the other hand $A_p$ is an affine space on which $\vartheta(t)$ acts by the scalar $t$, so the closed $\vartheta$-stable subset $A_p\cap X_w$ is a cone with vertex $E_p$; a cone lies in its tangent space at the vertex, which here lies in the part of weight $1$ of the tangent space of $X_w$, of dimension $\gamma$. So $A_p\cap X_w$ is a closed subset of dimension $\gamma$ of a linear subspace of $A_p$ of dimension $\gamma$, hence equal to it, and it is defined over $\F_Q$. It has $Q^\gamma$ points over $\F_Q$. We compute $\gamma$ at $E$: the tangent space of $X_w$ at $E$ is spanned by the coordinate directions $a_{kj}$, $j<k$, of the neighbourhood of $E$ with $t_{jk}\le w$, and $\vartheta(t)$ acts on $a_{kj}$ by $t$ exactly if $k\in I$ and $j\notin I$. So $\gamma=\gamma(I)$.

Hence at $q=Q$ the coefficient of $T_{p''\times p'}$ in $(\K w)_{I,I}$ is $Q^{\gamma(I)}$ if $p''\le u''$ and $p'\le u'$, and $0$ otherwise. This holds with $Q$ replaced by any power of $Q$, so it is an identity of polynomials; and $\K{u''}\otimes\K{u'}$ is the sum of these $T_{p''\times p'}$, because $u''$ and $u'$ are smooth.
\end{proof}

For a codominant $w$ the lemma has a direct proof: a flag with columns $e_{p(i)}+\sum_{i'}a_{i,i'}e_{p(i')}$ as in the description of $A_p$ lies in $X_w$ if and only if the column $i$ lies in $E_{m_i}$ for every $i$, so $A_p\cap X_w$ is the coordinate subspace of the $a_{i,i'}$ with $p(i')\le m_i$, and for $i\notin I$ the number of $i'>i$ in $I$ with $p(i')\le m_i$ is $\#(I\cap[1,m_i])-\#(I\cap[1,i])$, because $p$ maps $I\cap[1,i]$ into $I\cap[1,m_i]$.

\section{Per-vertex functionals}\label{sec:pervertex}

In this section $m\ge1$ and all objects are for $H_m$; the induction will change $m$.

\subsection{The modules \texorpdfstring{$N_k$}{N\_k}}
For $0\le k\le m$ let $N_k=H_m\otimes_{H_{(k)}}\eps$. The minimal length representatives of the left cosets of $S_{(k)}$ are the permutations $d$ that increase on the positions $k+1,\dots,m$; such a $d$ is determined by the injective sequence $x=(d(1),\dots,d(k))$, and we write $d=d_x$. So $N_k$ has the $A$-basis $b_x=T_{d_x}\otimes1$, indexed by the injective sequences $x$ of length $k$ in $[m]$. We also use the signed basis
\[
  b'_x=(-1)^{\ell(d_x)}\,b_x,
\]
and write $\langle b'_x,n\rangle$ for the coefficient of $b'_x$ in $n\in N_k$. Thus $N_0=\eps$, and $N_1$ has the basis $b_1,\dots,b_m$ with $b_c=T_{\delta_c}\otimes1$.

By transitivity of induction, $N_k=H_m\otimes_{H'}N'_{k-1}$ for $k\ge1$, where $N'_{k-1}=H'\otimes_{H_{(k)}}\eps$ is the module $N_{k-1}$ of $H'\cong H_{m-1}$. For $x\in[m]$ let $\std_x\colon[m]\setminus\{x\}\to[m-1]$ be the order-preserving bijection. Since $d_{(x_1,\dots,x_k)}=\delta_{x_1}\bigl(1\oplus d_{\std_{x_1}(x_2,\dots,x_k)}\bigr)$ with lengths adding,
\[
  b'_{(x_1,\dots,x_k)}=(-1)^{x_1-1}\,T_{\delta_{x_1}}\otimes b'_{\std_{x_1}(x_2,\dots,x_k)} .
\]
With \eqref{eq:iota} this gives, for $h\in H_m$ and sequences $(c,y)$ and $(v,x)$ of length $k$,
\begin{equation}\label{eq:matrixcoeff}
  \bigl\langle b'_{(c,y)},\,h\,b'_{(v,x)}\bigr\rangle_{N_k}=(-1)^{c+v}\,\bigl\langle b'_{\std_c(y)},\,\iota(h)_{c,v}\,b'_{\std_v(x)}\bigr\rangle_{N'_{k-1}} .
\end{equation}

\subsection{Definition and recursion}

\begin{definition}\label{def:Phi}
Let $2\le b\le m$, $v\in[m]$ and $\rho\in S_m$, and put $l=\rho^{-1}(v)$, the \emph{anchor}. For $h\in H_m$,
\[
  \Phi^{(b)}_{v,\rho}(h)=\sgn(\rho)\,(-1)^{b-1}\sum_{c}\bigl\langle b'_{(c_1,\dots,c_{b-1})},\;h\,b'_{(v,\rho(c_1),\dots,\rho(c_{b-2}))}\bigr\rangle_{N_{b-1}},
\]
the sum over the injective sequences $c=(c_1,\dots,c_{b-1})$ in $[m]\setminus\{l\}$. For $b=1$ we put $\Phi^{(1)}_{v,\rho}=\sgn(\rho)\,\eps$. We write $\Phi^{(b)}_v=\Phi^{(b)}_{v,e}$.
\end{definition}

The sequence $(v,\rho(c_1),\dots,\rho(c_{b-2}))$ is injective because the $c_i$ are distinct and different from $l$. The value for $b=1$ is a convention: it is what the display would give with $N_0=\eps$, basis vector $b'_{()}$, and the single term $c=()$. For $b=2$, $\Phi^{(2)}_{v,\rho}(h)=-\sgn(\rho)\sum_{c\ne l}\langle b'_c,hb'_v\rangle_{N_1}$. The functionals take values in $\Z[q]$ on the $T$ basis.

For $c\ne l$ put $t=\rho(c)\ne v$, and define, as in \cite[proof of Lemma~4.5]{McN1},
\begin{equation}\label{eq:closure}
  v'=\std_v(t),\qquad \rho'=\std_v\circ\psi\circ\rho\circ\std_c^{-1}\in S_{m-1},
\end{equation}
where $\psi\colon[m]\setminus\{t\}\to[m]\setminus\{v\}$ sends $v$ to $t$ and fixes the other elements.

\begin{lemma}[recursion]\label{lem:recursion}
For $2\le b\le m$, $\Phi^{(b)}_{v,\rho}(h)=\sum_{c\ne l}\Phi^{(b-1)}_{v',\rho'}\bigl(\iota(h)_{c,v}\bigr)$, with $(v',\rho')$ given by \eqref{eq:closure} for each $c$.
\end{lemma}

\begin{proof}
Fix $c_1\ne l$ and write $c$, $t$, $v'$, $\rho'$ for it as above. For a sequence $(c_1,c_2,\dots,c_{b-1})$ as in Definition~\ref{def:Phi} put $c'_i=\std_c(c_{i+1})$, $1\le i\le b-2$. This is a bijection onto the injective sequences of length $b-2$ in $[m-1]\setminus\{\std_c(l)\}$. For $i\ge2$ we have $\rho(c_i)\ne v$ and $\rho(c_i)\ne t$, so $\psi$ fixes $\rho(c_i)$ and $\rho'(c'_{i-1})=\std_v(\rho(c_i))$. Hence
\[
  \std_v\bigl(\rho(c_1),\rho(c_2),\dots,\rho(c_{b-2})\bigr)=\bigl(v',\rho'(c'_1),\dots,\rho'(c'_{b-3})\bigr)\qquad(b\ge3).
\]
For $b=2$ both sequences are empty: the module on the right of \eqref{eq:matrixcoeff} is $N'_0=\eps$, and $\Phi^{(1)}_{v',\rho'}=\sgn(\rho')\,\eps$.
Also $\rho'(\std_c(l))=\std_v(\psi(v))=v'$, so $\std_c(l)$ is the anchor of $(v',\rho')$. By \eqref{eq:matrixcoeff} the terms of $\Phi^{(b)}_{v,\rho}(h)$ with first entry $c_1=c$ therefore sum to
\[
  \sgn(\rho)(-1)^{b-1}(-1)^{c+v}\cdot\sgn(\rho')(-1)^{b-2}\;\Phi^{(b-1)}_{v',\rho'}\bigl(\iota(h)_{c,v}\bigr).
\]
It remains to see that $\sgn(\rho')=-(-1)^{c+v}\sgn(\rho)$. Let $\tilde\rho\in S_m$ be $\rho$ followed by the transposition of the values $v$ and $t$. Then $\tilde\rho(c)=v$, $\tilde\rho(x)=\psi(\rho(x))$ for $x\ne c$, and $\rho'$ is the pattern of $\tilde\rho$ with position $c$ and value $v$ deleted. So $\sgn(\tilde\rho)=-\sgn(\rho)$ and $\sgn(\tilde\rho)=(-1)^{c+v}\sgn(\rho')$.
\end{proof}

\begin{lemma}\label{lem:q1}
\begin{enumerate}
\item At $q=1$, $\Phi^{(b)}_{v,\rho}(\pi)=f^{(b)}_v(\rho\pi)$ for every $\pi\in S_m$.
\item $\Phi^{(b)}_{v,\rho}(1)=f^{(b)}_v(\rho)$, for every $q$.
\end{enumerate}
\end{lemma}

\begin{proof}
(1) Induction on $b$. For $b=1$ both sides are $\sgn(\rho)\sgn(\pi)$. Let $b\ge2$ and $c=\pi(v)$. At $q=1$, $\iota(\pi)_{c',v}=[c'=c]\,\pi'$, where $\pi'=\std_c\circ\pi\circ\std_v^{-1}$ is defined by $\pi\delta_v=\delta_c(1\oplus\pi')$. So by Lemma~\ref{lem:recursion} $\Phi^{(b)}_{v,\rho}(\pi)$ is $0$ if $c=l$ and $\Phi^{(b-1)}_{v',\rho'}(\pi')=f^{(b-1)}_{v'}(\rho'\pi')$ otherwise. We show that $f^{(b)}_v(\sigma)$, $\sigma=\rho\pi$, has the same two values. If $c=l$ then $\sigma(v)=\rho(l)=v$, so $v$ is a fixed point of $\sigma$ and $f^{(b)}_v(\sigma)=0$ as $b\ge2$. Otherwise $t=\rho(c)=\sigma(v)\ne v$, and $\rho'\pi'=\std_v\circ\psi\circ\sigma\circ\std_v^{-1}$. For $x\ne v$ we have $\sigma(x)\ne t$, and $\psi(\sigma(x))$ is $\sigma(x)$ if $\sigma(x)\ne v$ and $t$ if $\sigma(x)=v$. So $\psi\circ\sigma$, restricted to $[m]\setminus\{v\}$, is the permutation $\tau$ obtained from $\sigma$ by removing $v$ from its cycle, and $\rho'\pi'$ is conjugate to $\tau$ by the order-preserving bijection $\std_v$, with $v'=\std_v(t)$ corresponding to $t$. The cycle of $\tau$ through $t$ is the cycle of $\sigma$ through $v$ with $v$ removed, so it is one shorter, and $\sgn(\tau)=-\sgn(\sigma)$. Hence $f^{(b-1)}_{v'}(\rho'\pi')=(-1)^{b-2}\sgn(\tau)\,[\text{the cycle of $\sigma$ through $v$ has length}\ge b]=f^{(b)}_v(\sigma)$. No property of $\rho$ is used.

(2) Since $\iota(1)_{c,v}=\delta_{c,v}$, Lemma~\ref{lem:recursion} gives $\Phi^{(b)}_{v,\rho}(1)=[v\ne l]\,\Phi^{(b-1)}_{v',\rho'}(1)$ with $(v',\rho')$ taken at $c=v$, and $\Phi^{(1)}_{v,\rho}(1)=\sgn(\rho)$. So $\Phi^{(b)}_{v,\rho}(1)$ is an integer that does not depend on $q$, and it equals its value at $q=1$.
\end{proof}

\begin{remark}\label{rem:notnaive}
At generic $q$ the functional $\Phi^{(b)}_{v,\rho}$ is not the function $\pi\mapsto f^{(b)}_v(\rho\pi)$ evaluated on the $T$ basis. For example, $\Phi^{(2)}_2(T_{3214})=1-q$ in $H_4$, while $f^{(2)}_2(3214)=0$.
\end{remark}

\subsection{The module \texorpdfstring{$N_1$}{N\_1} and the bottom terms}
By \eqref{eq:epsK} and Theorem~\ref{thm:gbb}, applying the sign character $\eps'$ of $H'$ to $\iota(\K u)_{c,v}$ picks out the multiplicity of $\K e=1$:
\begin{equation}\label{eq:bottommult}
  m^{(v,c)}_{e,u}(q)=\eps'\bigl(\iota(\K u)_{c,v}\bigr)=\langle b_c,\K u\,b_v\rangle_{N_1},
\end{equation}
the second equality because $hb_v=hT_{\delta_v}\otimes1=\sum_cT_{\delta_c}\otimes\iota(h)_{c,v}=\sum_c\eps'(\iota(h)_{c,v})\,b_c$. We call $u\in S_m$ a \emph{monotone path} if $u=s_{i_1}s_{i_2}\cdots s_{i_r}$ with $r\ge1$ and either $i_{k+1}=i_k+1$ for all $k$ or $i_{k+1}=i_k-1$ for all $k$.

\begin{lemma}\label{lem:N1}
\begin{enumerate}
\item On $N_1$, $\K{s_i}=T_{s_i}+1$ is the rank-one map $n\mapsto\varphi_i(n)\,w_i$, where $w_i=b_i+b_{i+1}$ and $\varphi_i$ is the linear form with $\varphi_i(b_i)=1$, $\varphi_i(b_{i+1})=q$ and $\varphi_i(b_c)=0$ for $c\notin\{i,i+1\}$.
\item If $u\ne e$ is not a monotone path, then $\K u$ acts by zero on $N_1$.
\item If $u=s_{i_1}\cdots s_{i_r}$ is a monotone path, then $\langle b_c,\K ub_v\rangle=0$ unless $c\in\{i_1,i_1+1\}$ and $v\in\{i_r,i_r+1\}$, and in that case it is $q^{d}$ with
\[
  d=\#\{k<r:i_{k+1}=i_k+1\}+[v=i_r+1],
\]
which does not depend on $c$.
\end{enumerate}
\end{lemma}

\begin{proof}
(1) If $i\ne c-1,c$ then $s_i\delta_c=\delta_c\,s$ for a simple reflection $s\in S_{(1)}$, with lengths adding, so $T_{s_i}b_c=-b_c$. Also $s_c\delta_c=\delta_{c+1}$, so $T_{s_c}b_c=b_{c+1}$ and $T_{s_c}b_{c+1}=T_{s_c}^2b_c=(q-1)b_{c+1}+qb_c$. Hence $(T_{s_i}+1)b_c=0$ for $c\notin\{i,i+1\}$, $(T_{s_i}+1)b_i=w_i$ and $(T_{s_i}+1)b_{i+1}=qw_i$.

(3) By equation \eqref{eq:distinct} and part (1), $\K u$ acts as $\bigl(\prod_{k<r}\varphi_{i_k}(w_{i_{k+1}})\bigr)\,\varphi_{i_r}(\cdot)\,w_{i_1}$, and $\varphi_i(w_{i+1})=q$, $\varphi_{i+1}(w_i)=1$.

(2) For $m=1$ there is no $u\ne e$, so let $m\ge2$. By Lemma~\ref{lem:induced}, $N_1\otimes\Q(q^{1/2})$ has characteristic $e_1e_{m-1}=s_{(1^m)}+s_{(2,1^{m-2})}$, so its irreducible constituents have the characters $\chi^{(1^m)}_q$ and $\chi^{(2,1^{m-2})}_q$, and both shapes have at least $m-1$ parts. If $\K u$ does not act by zero on $N_1$, then $\mathrm{lis}(u)\ge m-1$ by Lemma~\ref{lem:cells}. A permutation of $[m]$ with an increasing subsequence of length $m-1$ is the identity with one entry moved from a position $i$ to a position $j$; so $u=e$, or $u$ is the cycle on $[\min(i,j),\max(i,j)]$, which is $s_ks_{k+1}\cdots s_{k'}$ or $s_{k'}\cdots s_{k+1}s_k$ with $k=\min(i,j)$, $k'=\max(i,j)-1$, a monotone path.
\end{proof}

Following \cite[Def.~4.3]{McN1}, for $l\le v$ in $[m]$ the \emph{down-rotation} of $[l,v]$ is the permutation $\rho$ with $\rho(l)=v$, $\rho(x)=x-1$ for $l<x\le v$, and $\rho(x)=x$ otherwise; for $v<l$ the \emph{up-rotation} of $[v,l]$ has $\rho(l)=v$, $\rho(x)=x+1$ for $v\le x<l$, and $\rho(x)=x$ otherwise. A \emph{good rotation} for $v$ is a down-rotation of some $[l,v]$ or an up-rotation of some $[v,l]$; the down-rotation of $[v,v]$ is the identity. Its anchor is $l=\rho^{-1}(v)$, and a good rotation whose interval has $k$ elements is a $k$-cycle through $v$ (the identity if $k=1$).

\begin{lemma}\label{lem:goodrot}
Let $\rho$ be a good rotation for $v$ with anchor $l$, let $c\ne l$, and let $(v',\rho')$ be given by \eqref{eq:closure}. If $c>l$, then $\rho'$ is the down-rotation of $[l,c-1]$ and $v'=c-1$. If $c<l$, then $\rho'$ is the up-rotation of $[c,l-1]$ and $v'=c$. In particular $\rho'$ is a good rotation for $v'$ and a $|c-l|$-cycle through $v'$.
\end{lemma}

\begin{proof}
Write $\rho'(\std_c(x))=\std_v(\psi(\rho(x)))$ for $x\ne c$. Let $\rho$ be the down-rotation of $[l,v]$, $l\le v$. If $c<l$, then $t=\rho(c)=c$ and $\psi(v)=c$. For $x=l$, $\std_c(l)=l-1$ and $\std_v(\psi(v))=\std_v(c)=c$; for $c<x<l$, $\rho'(x-1)=\std_v(x)=x$; for $l<x\le v$, $\rho'(x-1)=\std_v(x-1)=x-1$; and $\rho'$ fixes the other points, since there $\rho(x)=x\ne v$ and $\std_c(x)=\std_v(x)$. So $\rho'$ is the up-rotation of $[c,l-1]$, and $v'=\std_v(c)=c$. If $l<c\le v$, then $t=c-1$ and $\psi(v)=c-1$. For $x=l$, $\rho'(l)=\std_v(c-1)=c-1$; for $l<x<c$, $\rho'(x)=\std_v(x-1)=x-1$; for $c<x\le v$, $\rho'(x-1)=\std_v(x-1)=x-1$; and the other points are fixed. If $c>v$, then $t=c$ and $\psi(v)=c$. For $x=l$, $\rho'(l)=\std_v(c)=c-1$; for $l<x\le v$, $\rho'(x)=x-1$; for $v<x<c$, $\rho'(x)=\std_v(x)=x-1$; and the other points are fixed. In both cases $\rho'$ is the down-rotation of $[l,c-1]$, and $v'=\std_v(t)=c-1$. Finally, conjugation by $x\mapsto m+1-x$ (and by $x\mapsto m-x$ on $[m-1]$) commutes with $\std$ and $\psi$, exchanges down- and up-rotations, and reverses the order of $l$ and $c$; applied to the down-rotation case it gives the statement for up-rotations, with the same formulas.
\end{proof}

For $b\ge2$ put
\begin{equation}\label{eq:Hc}
  \eta_c=\Phi^{(b-1)}_{v',\rho'}(1)=f^{(b-1)}_{v'}(\rho')=(-1)^{b+|c-l|+1}\,\bigl[\,|c-l|\ge b-1\,\bigr]\qquad(c\ne l),
\end{equation}
by Lemma~\ref{lem:q1}(2) and Lemma~\ref{lem:goodrot}, and $\eta_l=0$; the formula on the right also gives $0$ at $c=l$.

\begin{lemma}[bottom terms]\label{lem:bottom}
Let $b\ge2$, let $\rho$ be a good rotation for $v$, and let $u\in S_m$, $u\ne e$. Then $\sum_{c}\eta_c\,m^{(v,c)}_{e,u}(q)$ is either $0$ or a power of $q$.
\end{lemma}

\begin{proof}
By \eqref{eq:bottommult} and Lemma~\ref{lem:N1}, the sum is $0$ unless $u=s_{i_1}\cdots s_{i_r}$ is a monotone path and $v\in\{i_r,i_r+1\}$, and then it is $q^d(\eta_k+\eta_{k+1})$ with $k=i_1$. As in \cite[Lemma~4.6]{McN1}, let $Z=[l-b+2,\,l+b-2]$, an interval of integers containing $l$. By \eqref{eq:Hc}, for $c\in[m]$ we have $\eta_c=0$ if $c\in Z$ and $\eta_c=(-1)^{b+|c-l|+1}$ if $c\notin Z$; here $k,k+1\in[m]$. If $k,k+1\in Z$ the sum $\eta_k+\eta_{k+1}$ is $0$. If neither is in $Z$, they lie on the same side of $l$, the distances $|k-l|$ and $|k+1-l|$ differ by one, and the sum is $0$. Otherwise exactly one of them is in $Z$ and the other is at distance $b-1$ from $l$, so the sum is $(-1)^{2b}=1$.
\end{proof}

\subsection{Positivity}

\begin{theorem}\label{thm:rotated}
For every $m\ge1$, $1\le b\le m$, $v\in[m]$, every good rotation $\rho$ for $v$ and every $u\in S_m$ with $u\ne e$,
\[
  \Phi^{(b)}_{v,\rho}(\K u)\in\N[q].
\]
\end{theorem}

\begin{proof}
Induction on $b$. For $b=1$, $\Phi^{(1)}_{v,\rho}(\K u)=\sgn(\rho)\eps(\K u)=0$ by \eqref{eq:epsK}. Let $b\ge2$. By Lemma~\ref{lem:recursion} and Theorem~\ref{thm:gbb},
\[
  \Phi^{(b)}_{v,\rho}(\K u)=\sum_{c\ne l}\ \sum_{u'\ne e}m^{(v,c)}_{u',u}(q)\,\Phi^{(b-1)}_{v',\rho'}(\K{u'})\;+\;\sum_{c\ne l}m^{(v,c)}_{e,u}(q)\,\Phi^{(b-1)}_{v',\rho'}(1).
\]
In the first sum each $\rho'$ is a good rotation for $v'$, by Lemma~\ref{lem:goodrot}. So $\Phi^{(b-1)}_{v',\rho'}(\K{u'})\in\N[q]$ by induction, and $m^{(v,c)}_{u',u}\in\N[q]$. The second sum is $\sum_c\eta_c\,m^{(v,c)}_{e,u}(q)$, which is in $\N[q]$ by Lemma~\ref{lem:bottom}.
\end{proof}

At $q=1$ this is \cite[Thm.~4.4]{McN1}, by Lemma~\ref{lem:q1}(1).

\begin{remark}\label{rem:tlproof}
Part (2) of Lemma~\ref{lem:N1} can also be seen at $q=1$, using Theorem~\ref{thm:gbb}, as in \cite{McN1}. By \eqref{eq:bottommult} and Theorem~\ref{thm:gbb}, every matrix entry $\langle b_c,\K ub_v\rangle$ is in $\N[q]$, so it vanishes if it vanishes at $q=1$. At $q=1$ it is $\sum_{\sigma(v)=c}P_{\sigma,u}(1)\sgn(\sigma')$, where $\sigma'$ is the pattern of $\sigma$ with position $v$ and value $c$ deleted, so that $\sgn(\sigma')=(-1)^{c+v}\sgn(\sigma)$. Since $\det x[\hat v,\hat c]=\sum_{\sigma(v)=c}\sgn(\sigma')\prod_{i\ne v}x_{i,\sigma(i)}$, this is the coefficient of the Kazhdan--Lusztig immanant of $u$ in $x_{vc}\det x[\hat v,\hat c]$ \cite[eq.~(2)]{McN1}. By the colouring rule of Rhoades and Skandera in the form \cite[Prop.~2.1]{McN1}, this coefficient is zero unless $u=e$ or $u$ is the $321$-avoiding permutation of a Temperley--Lieb diagram with one cup $\{j,j+1\}$, one cap $\{k',(k+1)'\}$ and order-preserving through-lines. A non-crossing diagram with exactly one cup and one cap is determined by their positions $j$ and $k$, since the through-lines are then forced; and the product of the Temperley--Lieb generators with indices running monotonically from $j$ to $k$ has one cup at $j$ and one cap at $k$. So the diagram is that product, and $u$ is a monotone path.
\end{remark}

\section{The graded Stembridge identity}\label{sec:stembridge}

We return to $H_n$ and its modules $N_k$, $0\le k\le n$. Define $A$-linear maps, on the bases $b'$, by
\begin{align*}
  C_k&\colon N_k\to N_k, & b'_{(x_1,\dots,x_k)}&\mapsto b'_{(x_k,x_1,\dots,x_{k-1})},\\
  R_k&\colon N_k\to N_k, & b'_{(x_1,\dots,x_k)}&\mapsto\textstyle\sum_{y\notin x}b'_{(y,x_1,\dots,x_{k-1})},\\
  \pi_k&\colon N_k\to N_{k-1}, & b'_{(x_1,\dots,x_k)}&\mapsto b'_{(x_1,\dots,x_{k-1})},\\
  E_k&\colon N_{k-1}\to N_k, & b'_{z}&\mapsto\textstyle\sum_{y\notin z}b'_{(y,z)},
\end{align*}
for $k\ge1$, and let $R_0$ be multiplication by $n$ on $N_0$. Put
\[
  \theta_k(h)=\tr_{N_k}(h\,C_k)\qquad(h\in H_n,\ 1\le k\le n).
\]
None of $C_k$, $R_k$, $E_k$ is $H_n$-linear in general, but $\pi_k$ is:

\begin{lemma}\label{lem:pi}
$\pi_k$ is the natural surjection $h\otimes1\mapsto h\otimes1$ of $H_n\otimes_{H_{(k)}}\eps$ onto $H_n\otimes_{H_{(k-1)}}\eps$. In particular it is a homomorphism of $H_n$-modules.
\end{lemma}

\begin{proof}
The natural map is well defined because $H_{(k)}\subseteq H_{(k-1)}$ and $\eps$ restricts to $\eps$. Let $d=d_x$ with $x=(x_1,\dots,x_k)$, and $d_1=d_{(x_1,\dots,x_{k-1})}$. Then $d=d_1z$ with $z\in S_{(k-1)}$ and lengths adding, so the natural map sends $b_x=T_{d_1}T_z\otimes1$ to $(-1)^{\ell(z)}b_{(x_1,\dots,x_{k-1})}$, and $b'_x$ to $b'_{(x_1,\dots,x_{k-1})}$.
\end{proof}

\begin{lemma}\label{lem:telescope}
For $0\le k\le n$ and $h\in H_n$,
\begin{equation}\label{eq:telescope}
  \tr_{N_k}(hR_k)=n\,\eps(h)-\sum_{j=1}^k\theta_j(h).
\end{equation}
In particular $\sum_{j=1}^n\theta_j=n\,\eps$.
\end{lemma}

\begin{proof}
From the definitions, $E_k\pi_k=R_k+C_k$ on $N_k$: the term $y=x_k$ of $E_k\pi_kb'_x$ is $C_kb'_x$, and the others give $R_kb'_x$. Also $\pi_kE_k=R_{k-1}$ on $N_{k-1}$, including $k=1$. Since $\pi_k$ commutes with $h$,
\[
  \tr_{N_k}(hE_k\pi_k)=\tr_{N_{k-1}}(\pi_khE_k)=\tr_{N_{k-1}}(h\pi_kE_k)=\tr_{N_{k-1}}(hR_{k-1}).
\]
So $\tr_{N_k}(hR_k)=\tr_{N_{k-1}}(hR_{k-1})-\theta_k(h)$, and $\tr_{N_0}(hR_0)=n\eps(h)$. For the last statement, $R_n=0$, because no $y$ lies outside a sequence of length $n$.
\end{proof}

\begin{proposition}\label{prop:theta}
For $1\le k\le n$, $\theta_k$ is a trace of $H_n$, with $\ch\theta_k=(-1)^{k-1}p_k\,e_{n-k}$.
\end{proposition}

\begin{proof}
Let $\zeta\in S_k$ be the rotation $\zeta(1)=k$, $\zeta(i)=i-1$ $(i\ge2)$, and let $C'$ be the $A$-linear endomorphism of $H_k$ with $C'T_y=(-1)^{\ell(y)+\ell(y\zeta)}T_{y\zeta}$. Put $\theta'_k(a)=\tr_{H_k}(a\,C')$, where $a\in H_k$ acts on $H_k$ by left multiplication. When $n=k$ we have $N_k=H_k$, $b'_{d}=(-1)^{\ell(d)}T_d$ and $C_k=C'$, so $\theta'_k$ is $\theta_k$ for $n=k$.

\emph{Claim: if $\theta'_k$ is a trace of $H_k$, then for every $n\ge k$, $\theta_k$ is a trace of $H_n$ with $\ch\theta_k=\ch\theta'_k\cdot e_{n-k}$.} Let $P=H_k\otimes H_{n-k}$ and $M=H_k\otimes\eps$, the regular module of $H_k$ tensored with the sign character of $H_{n-k}$. Then $N_k=H_n\otimes_PM$. A minimal representative $d_x$ of a coset of $S_{(k)}$ factors as $d_x=d\,y$, where $d\in D$ is the representative whose first $k$ values are the entries of $x$ in increasing order and $y\in S_k$ is the pattern of the sequence $x$, and $\ell(d_x)=\ell(d)+\ell(y)$. So $b'_x=(-1)^{\ell(d)}\,T_d\otimes\bigl((-1)^{\ell(y)}T_y\otimes1\bigr)$. Rotating the sequence $x$ replaces $y$ by $y\zeta$ and keeps $d$, so $C_k=\widehat C$ for $C=C'\otimes1$ in the notation of Lemma~\ref{lem:induced}. Since $\tr_M((a\otimes a')C)=\theta'_k(a)\,\eps(a')$, the claim follows from Lemma~\ref{lem:induced}.

We prove by induction on $k$ that $\theta'_k$ is a trace of $H_k$ with $\ch\theta'_k=(-1)^{k-1}p_k$; with the claim this proves the proposition. For $k=1$, $\theta'_1$ is the identity character of $H_1=A$, and $\ch\theta'_1=p_1$. Let $k\ge2$. By induction and the claim, applied in $H_k$, the functionals $\theta_j$ of $H_k$ with $j<k$ are traces with characteristic $(-1)^{j-1}p_je_{k-j}$. By Lemma~\ref{lem:telescope} in $H_k$,
\[
  \theta'_k=\theta_k=k\,\eps-\sum_{j=1}^{k-1}\theta_j,
\]
which is a trace with characteristic $ke_k-\sum_{j<k}(-1)^{j-1}p_je_{k-j}=(-1)^{k-1}p_k$, by Newton's identity.
\end{proof}

\begin{theorem}\label{thm:stembridge}
For $1\le a\le n$, $\sum_{v=1}^n\Phi^{(a)}_v=\kappa_a\,\phi^{(a,1^{n-a})}_q$, with $\kappa_a=1$ for $a\ge2$ and $\kappa_1=n$.
\end{theorem}

\begin{proof}
For $a=1$, $\Phi^{(1)}_v=\eps$ for every $v$, so the sum is $n\,\eps=n\,\phi^{(1^n)}_q$. Let $a\ge2$. For $\rho=e$ the anchor is $v$, so by Definition~\ref{def:Phi}
\[
  \sum_v\Phi^{(a)}_v(h)=(-1)^{a-1}\sum_{x}\ \sum_{v\notin x}\bigl\langle b'_{(x_1,\dots,x_{a-1})},\,h\,b'_{(v,x_1,\dots,x_{a-2})}\bigr\rangle=(-1)^{a-1}\tr_{N_{a-1}}(hR_{a-1}),
\]
the sum over the injective sequences $x$ of length $a-1$. By Lemma~\ref{lem:telescope} this is $(-1)^{a-1}\bigl(n\eps(h)-\sum_{j<a}\theta_j(h)\bigr)=(-1)^{a-1}\sum_{k\ge a}\theta_k(h)$. By Proposition~\ref{prop:theta} it is a trace with characteristic
\[
  \sum_{k=a}^n(-1)^{k-a}\,p_k\,e_{n-k}.
\]
For $j\ge0$, $p_k\,e_{j}=m_{(k,1^{j})}+m_{(k+1,1^{j-1})}$ for $k\ge2$ (with $m_{(k+1,1^{-1})}=0$), since a monomial $x_i^k\prod_{t\in U}x_t$ has $i\notin U$ or $i\in U$. So the sum telescopes to $m_{(a,1^{n-a})}$.
\end{proof}

At $q=1$, by Lemma~\ref{lem:q1}(1), Theorem~\ref{thm:stembridge} is Stembridge's formula \cite[Prop.~1.1]{Ste92}, \cite[eq.~(4)]{McN1}.

The argument of Lemma~\ref{lem:telescope} can be carried out at one vertex. The result expresses the functionals of all the hooks at a vertex through the functionals of the shapes $(r)$ of the algebras $H_r$, $r\le n$; it is used in Section~\ref{ssec:smooth}. For $v\in I\subseteq[n]$ let $\operatorname{rk}_I(v)$ be the number of elements of $I$ that are $\le v$, and for a set $I$ with $r$ elements let $h_{I,I}\in H_r\otimes H_{n-r}$ be the diagonal entry of Section~\ref{sec:prelim}, for $k=r$.

\begin{proposition}[the identity at one vertex]\label{prop:vertextelescope}
Let $v\in[n]$ and $1\le a\le n$. For every $h\in H_n$,
\[
  \Phi^{(a)}_v(h)=\sum_{r=a}^{n}(-1)^{r-a}\sum_{I\ni v}\bigl(\Phi^{(r)}_{\operatorname{rk}_I(v)}\otimes\eps\bigr)\bigl(h_{I,I}\bigr),
\]
the inner sum over the subsets $I$ with $r$ elements that contain $v$, where $\Phi^{(r)}_j$ is the functional of the algebra $H_r$ for the shape $(r)$ and the vertex $j$, and $(\Phi\otimes\eps)(g''\otimes g')=\Phi(g'')\,\eps(g')$ on $H_r\otimes H_{n-r}$.
\end{proposition}

\begin{proof}
We refine the proof of Lemma~\ref{lem:telescope}. On the bases $b'$ of the modules $N_k$ define
\[
  C_{k,v}\,b'_x=[x_k=v]\;b'_{(v,x_1,\dots,x_{k-1})},\qquad R_{k,v}\,b'_x=[v\notin x]\;b'_{(v,x_1,\dots,x_{k-1})},\qquad E_{k,v}\,b'_z=[v\notin z]\;b'_{(v,z)},
\]
with $C_{k,v},R_{k,v}\colon N_k\to N_k$ and $E_{k,v}\colon N_{k-1}\to N_k$ for $k\ge1$, and let $R_{0,v}$ be the identity of $N_0$. Then $E_{k,v}\pi_k=R_{k,v}+C_{k,v}$ and $\pi_kE_{k,v}=R_{k-1,v}$, as for the operators $E_k$, $R_k$, $C_k$, of which these are the terms $y=v$. Since $\pi_k$ commutes with $h$ (Lemma~\ref{lem:pi}), $\tr_{N_k}(hE_{k,v}\pi_k)=\tr_{N_{k-1}}(h\pi_kE_{k,v})$, so with $\theta_{k,v}(h)=\tr_{N_k}(hC_{k,v})$
\[
  \tr_{N_k}(hR_{k,v})=\tr_{N_{k-1}}(hR_{k-1,v})-\theta_{k,v}(h)\quad(k\ge1),\qquad\tr_{N_0}(hR_{0,v})=\eps(h),\qquad R_{n,v}=0 .
\]
By Definition~\ref{def:Phi} with $\rho=e$, $\Phi^{(a)}_v(h)=(-1)^{a-1}\tr_{N_{a-1}}(hR_{a-1,v})$ for $1\le a\le n$. Hence
\begin{equation}\label{eq:vertextelescope}
  \Phi^{(a)}_v(h)=(-1)^{a-1}\sum_{k=a}^{n}\theta_{k,v}(h)\qquad(1\le a\le n).
\end{equation}
It remains to compute $\theta_{r,v}$. As in the proof of Proposition~\ref{prop:theta}, $N_r=H_n\otimes_PM$ with $P=H_r\otimes H_{n-r}$ and $M=H_r\otimes\eps$, and $b'_x=(-1)^{\ell(d)}\,T_d\otimes\bigl((-1)^{\ell(y)}T_y\otimes1\bigr)$, where $d=d_I$ for the set $I$ of the entries of $x$ and $y\in S_r$ is the pattern of $x$. The entry $x_r$ is the element of $I$ of rank $y(r)$, and rotating $x$ replaces $y$ by $y\zeta$. So $C_{r,v}$ preserves each summand $T_{d_I}\otimes M$; it is zero on it if $v\notin I$, and if $v\in I$ it is $T_{d_I}\otimes m\mapsto T_{d_I}\otimes(C'_j\otimes1)m$ with $j=\operatorname{rk}_I(v)$, where $C'_j$ is the endomorphism $(-1)^{\ell(y)}T_y\mapsto[y(r)=j]\,(-1)^{\ell(y\zeta)}T_{y\zeta}$ of $H_r$. The computation in the proof of Lemma~\ref{lem:induced} uses only that the operator preserves the summands $T_d\otimes M$, so
\[
  \theta_{r,v}(h)=\sum_{I\ni v}\tr_M\bigl(h_{I,I}\,(C'_{\operatorname{rk}_I(v)}\otimes1)\bigr),\qquad\tr_M\bigl((g''\otimes g')(C'_j\otimes1)\bigr)=\tr_{H_r}(g''C'_j)\,\eps(g') .
\]
Now $g''\mapsto\tr_{H_r}(g''C'_j)$ is the functional $\theta_{r,j}$ of the algebra $H_r$, for which $N_r$ is the regular module. By \eqref{eq:vertextelescope} for $H_r$ and $a=r$ it is $(-1)^{r-1}\Phi^{(r)}_j$. With \eqref{eq:vertextelescope} for $H_n$ this proves the proposition.
\end{proof}

The sum of \eqref{eq:vertextelescope} over $v$ is the formula $\sum_v\Phi^{(a)}_v=(-1)^{a-1}\sum_{k\ge a}\theta_k$ of the proof of Theorem~\ref{thm:stembridge}; the single terms $\theta_{k,v}$ are not traces.

\section{Proofs of the main theorems, examples and remarks}\label{sec:proofs}

\begin{proof}[Proof of Theorem~\ref{thm:gbbintro}]
This is Theorem~\ref{thm:gbb}.
\end{proof}

\begin{proof}[Proof of Theorem~\ref{thm:pervertex}]
Put $\Phi^{(a)}_i=\Phi^{(a)}_{i,e}$. Part (1) is Lemma~\ref{lem:q1}(1), and part (3) is Theorem~\ref{thm:stembridge}. For part (2), the identity is a good rotation, so $\Phi^{(a)}_i(\K u)\in\N[q]$ for $u\ne e$ by Theorem~\ref{thm:rotated}. At $u=e$, $\Phi^{(a)}_i(1)=f^{(a)}_i(e)$ by Lemma~\ref{lem:q1}(2), which is $0$ for $a\ge2$ and $1$ for $a=1$.
\end{proof}

\begin{proof}[First proof of Theorem~\ref{thm:main}, without unimodality]
For $a\ge2$, $\phi^{(a,1^{n-a})}_q(\K w)=\sum_i\Phi^{(a)}_i(\K w)\in\N[q]$ by Theorem~\ref{thm:pervertex}. For $a=1$, $\phi^{(1^n)}_q=\eps$ and $\eps(\K w)=\delta_{w,e}$. Symmetry is the remark of Haiman recalled in Section~\ref{sec:prelim}. Unimodality is proved in Part~\ref{part:second}.
\end{proof}

\begin{exa}\label{exa:n3}
Let $n=3$ and $a=2$. The values $\Phi^{(2)}_i(\K u)$ and their sums $\phi^{(2,1)}_q(\K u)$ are:
\begin{center}
\begin{tabular}{lcccccc}
\toprule
$u$ & $123$ & $132$ & $213$ & $231$ & $312$ & $321$\\
\midrule
$\Phi^{(2)}_1(\K u)$ & $0$ & $0$ & $1$ & $0$ & $0$ & $0$\\
$\Phi^{(2)}_2(\K u)$ & $0$ & $1$ & $q$ & $q$ & $q$ & $0$\\
$\Phi^{(2)}_3(\K u)$ & $0$ & $q$ & $0$ & $0$ & $0$ & $0$\\
\midrule
$\phi^{(2,1)}_q(\K u)$ & $0$ & $1+q$ & $1+q$ & $q$ & $q$ & $0$\\
\bottomrule
\end{tabular}
\end{center}
At $q=1$ this is \cite[Lemma~4.1]{McN1}: the value of $f^{(2)}_i$ at the specialisation $\sum_xP_{x,u}(1)\,x$ of $\K u$ is $1$ for $u=s_{i-1}$, $s_i$, $s_{i-1}s_i$, $s_is_{i-1}$ and $0$ for the other $u$. The individual values are not symmetric about $q^{\ell(u)/2}$, for example $\Phi^{(2)}_1(\K{213})=1$ with $\ell(213)=1$; the sums are.
\end{exa}

\begin{exa}\label{exa:n4}
Let $n=4$ and $a=3$. The non-zero values of $\Phi^{(3)}_1$ on the Kazhdan--Lusztig basis are
\[
  \K{2314},\K{3124}\mapsto1,\qquad \K{3214}\mapsto1+q,\qquad \K{3241},\K{4213}\mapsto q,\qquad \K{4231}\mapsto q+q^2,
\]
which at $q=1$ are the values $1,1,2,1,1,2$ of \cite[Example~4.B]{McN1}. Some values of the four functionals, and their sums, are:
\begin{center}
\begin{tabular}{lccccc}
\toprule
$u$ & $\Phi^{(3)}_1(\K u)$ & $\Phi^{(3)}_2(\K u)$ & $\Phi^{(3)}_3(\K u)$ & $\Phi^{(3)}_4(\K u)$ & $\phi^{(3,1)}_q(\K u)$\\
\midrule
$3214$ & $1+q$ & $q+q^2$ & $q^2+q^3$ & $0$ & $1+2q+2q^2+q^3$\\
$3412$ & $0$ & $q+q^2$ & $q^2+q^3$ & $0$ & $q+2q^2+q^3$\\
$4231$ & $q+q^2$ & $q^2+q^3$ & $q^2+q^3$ & $q^3+q^4$ & $q+3q^2+3q^3+q^4$\\
$4321$ & $0$ & $0$ & $0$ & $0$ & $0$\\
\bottomrule
\end{tabular}
\end{center}
\end{exa}

\begin{remark}[unimodality]\label{rem:unimodal}
The proof above does not give the unimodality part of Conjecture~\ref{conj:haiman}. The multiplicities of Theorem~\ref{thm:gbb} come from a hyperbolic localization, not from a proper push-forward, and they carry no symmetry (Example~\ref{exa:gbb}). The values $\Phi^{(a)}_i(\K u)$ are not symmetric about $q^{\ell(u)/2}$ either: for $a\ge2$, $94$ of the $110$ non-zero values at $n=4$, $726$ of the $880$ at $n=5$ and $7{,}466$ of the $7{,}910$ at $n=6$ are not. Symmetry returns only in the sum over $i$, through the bar invariance of the trace. Each single value $\Phi^{(a)}_i(\K u)$ is unimodal for $n\le6$, but a sum of unimodal polynomials with different centres need not be unimodal. Part~\ref{part:second} replaces the sum over the vertices by a sum of polynomials with a common centre (Theorem~\ref{thm:hookformula}, Example~\ref{exa:hookn4}). Before, unimodality of $\phi^{(a,1^{n-a})}_q(\K w)$ had been verified by computer for $n\le10$ \cite{McN2}, and it holds for $a=2$, where the values can be computed: $\phi^{(2,1^{n-2})}_q(\K w)$ is $1+q$ at $w=s_k$, $q$ at $w=s_ks_{k\pm1}$ and $0$ otherwise, in agreement with the values at $q=1$ of \cite[Cor.~4.2]{McN1}. Indeed, by Definition~\ref{def:Phi} and $b'_c=(-1)^{c-1}b_c$, $\Phi^{(2)}_v(\K u)=\sum_{c\ne v}(-1)^{c+v+1}\langle b_c,\K ub_v\rangle$. This is $0$ for $u=e$, and by Lemma~\ref{lem:N1}(2) for every $u\ne e$ that is not a monotone path. For a monotone path $u=s_{i_1}\cdots s_{i_r}$, Lemma~\ref{lem:N1}(3) leaves the terms with $c\in\{i_1,i_1+1\}$, which have the same value $q^d$; if $v\notin\{i_1,i_1+1\}$ they have opposite signs and cancel, and otherwise only $c=v\pm1$ remains, with sign $+1$. So $\Phi^{(2)}_v(\K u)=q^d$ if $v$ lies in both $\{i_1,i_1+1\}$ and $\{i_r,i_r+1\}$, and it is $0$ otherwise. The two sets coincide for $r=1$, meet in one element for $r=2$ and are disjoint for $r\ge3$; summing over $v$ (Theorem~\ref{thm:stembridge}) gives $1+q$ for $r=1$, $q$ for $r=2$, where $d=1$ in both cases $u=s_ks_{k+1}$ and $u=s_{k+1}s_k$, and $0$ for $r\ge3$.
\end{remark}

\begin{remark}[computations]\label{rem:computations}
For $n\le6$ the accompanying script \texttt{hooks\_graded\_examples.py} (run as \texttt{python hooks\_graded\_examples.py --nmax 6}; without the option it checks $n\le5$) checks Theorem~\ref{thm:gbb} for every $(u,v,c)$, Lemmas~\ref{lem:q1} and~\ref{lem:N1}, Theorem~\ref{thm:rotated} for every good rotation, and the identity $\sum_k\theta_k=n\eps$, Proposition~\ref{prop:theta} and Theorem~\ref{thm:stembridge} on every $T_x$, with the functionals computed by the recursion of Lemma~\ref{lem:recursion}. The agreement of that recursion with Definition~\ref{def:Phi}, and \eqref{eq:telescope} for each $k$, are checked for $n\le4$. Theorem~\ref{thm:levi} is checked for every $k$, $u$, $d$, $d'$ with $n\le6$, and Corollary~\ref{cor:indprod} for every pair of monomial characters with $n\le5$. Corollaries~\ref{cor:chain} and~\ref{cor:MN}, the two symmetric function identities in their proofs, and Corollary~\ref{cor:semiring} for the products $s_\mu m_{(a,1^b)}$, are checked at every $\K u$ with $n\le5$, as are Lemma~\ref{lem:goodrot} and the last step of the proof of Lemma~\ref{lem:N1}(2). The monomial characters used for comparison are computed independently, from the class polynomials of Geck and Pfeiffer \cite{GP}, with the software of \cite{McN2}. For $n\le5$ it also checks Lemma~\ref{lem:Phirelative} (for every vertex), Lemma~\ref{lem:Phibase} and Theorem~\ref{thm:endvertex}(2) on every $T_x$, and Theorem~\ref{thm:endvertex}(1), Corollaries~\ref{cor:endunimodal} and~\ref{cor:residual} and the formulas of Remark~\ref{rem:interior} for every interior vertex at every $\K w$, against the multiplicities computed by the programs described in Remark~\ref{rem:hookcomputations}. Those programs assume the structure stated in that remark, so the comparisons with the multiplicities $M_c(w)$ are consistency checks in the same sense as there; the checks on the $T_x$ do not use them. Both parts of Proposition~\ref{prop:onerow}, and the values $\phi^{(n)}_q(T_{c_m\oplus d})=[m=n]\,[n]_q$ from its proof, are checked on every $T_x$ for $n\le5$, and Example~\ref{exa:onerow} for $n\le6$. Lemma~\ref{lem:reductionmaps}, Propositions~\ref{prop:endsymmetry} and~\ref{prop:partialtraces}(2) and the second formula of \eqref{eq:piecespartial} are checked on every $T_x$ for $n\le5$, Proposition~\ref{prop:partialtraces}(1) for $n\le4$, Theorem~\ref{thm:rankreduction} at every $\K w$ for $n\le6$, and Corollary~\ref{cor:onerowalg} and Proposition~\ref{prop:partialtraces}(3),(4) at every $\K w$ for $n\le5$, the last against the multiplicities $M_{c_a}(w)$ as above. The third script, \texttt{hooks\_graded\_smooth.py} (run as \texttt{python hooks\_graded\_smooth.py}; its defaults give the ranges below), checks Propositions~\ref{prop:vertextelescope} and~\ref{prop:vertexpartial}(1) on every $T_x$ for $n\le4$; Lemma~\ref{lem:smoothblocks} and Corollary~\ref{cor:smooth}(1),(2) at every smooth $w$ for $n\le5$, with Remark~\ref{rem:smooth}(2); Theorem~\ref{thm:orientations} at every smooth $w$ and the statements of Remark~\ref{rem:smooth}(3) at every singular $w$ for $n\le6$; and the unimodality stated in Example~\ref{exa:smooth} from the formula of Theorem~\ref{thm:orientations}(2) for $n\le10$.
\end{remark}

\subsection*{Consequences}
By Haiman \cite[Lemma~1.1 and its proof]{Hai}, $\chi^\lambda_q(\K w)\in\N[q]$ for every $\lambda$ and $w$: his lemma is stated for $\chi^\lambda-f^\lambda\chi^{(1^n)}$, and $\chi^{(1^n)}_q(\K w)=0$ for $w\ne e$, while $\K e=1$. With Theorem~\ref{thm:main} and Corollary~\ref{cor:indprod}, this gives graded forms of three results of \cite{McN1}.

\begin{corollary}[graded semiring]\label{cor:semiring}
Let $\mathcal R$ be the semiring generated by the Schur functions and the hook monomial symmetric functions $m_{(a,1^b)}$. If $\tau$ is a trace of $H_n$ with $\ch\tau\in\mathcal R$, then $\tau(\K w)\in\N[q]$ for every $w\in S_n$, with coefficients symmetric about $q^{\ell(w)/2}$.
\end{corollary}

\begin{proof}
The traces that take values in $\N[q]$ on the elements $\K w$ are closed under sums, and under induction products by Corollary~\ref{cor:indprod}. They contain the $\chi^\lambda_q$ by \cite[Lemma~1.1 and its proof]{Hai} and the $\phi^{(a,1^b)}_q$ by Theorem~\ref{thm:main}. Symmetry holds for every integer combination of the $\chi^\lambda_q$ (Section~\ref{sec:prelim}).
\end{proof}

At $q=1$ this is \cite[Cor.~1.5]{McN1}. A product such as $h_jm_{(a,1^b)}$ involves monomial symmetric functions of shapes that are not hooks, so Corollary~\ref{cor:semiring} is not contained in Theorem~\ref{thm:main}.

\begin{corollary}[graded hook chain]\label{cor:chain}
For every $n$, every $2\le k\le n$ and every $w\in S_n$,
\[
  (k-1)\,\chi^{(k,1^{n-k})}_q(\K w)-(n-k+1)\,\chi^{(k-1,1^{n-k+1})}_q(\K w)\in\N[q].
\]
\end{corollary}

\begin{proof}
We use the identity
\[
  (k-1)s_{(k,1^{b})}-(b+1)s_{(k-1,1^{b+1})}=\sum_{j=0}^{k-2}h_j\,m_{(k-j,1^{b})},\qquad b=n-k,
\]
of \cite[Cor.~5.1]{McN1}, and prove it by comparing the coefficients of $m_\mu$, for $\mu\vdash n$ with $\ell=\ell(\mu)$ parts. A semistandard tableau of hook shape $(a,1^{c})$ and content $\mu$ has $1$ in its corner, and below it a strictly increasing column of $c$ values chosen from $2,\dots,\ell$; the other entries fill the first row in weakly increasing order. So the Kostka number is $K_{(a,1^c),\mu}=\binom{\ell-1}{c}$, and the coefficient of $m_\mu$ on the left is $(k-1)\binom{\ell-1}{b}-(b+1)\binom{\ell-1}{b+1}=(k-1-(\ell-1-b))\binom{\ell-1}{b}=(n-\ell)\binom{\ell-1}{b}$. On the right, write $r=k-j\in[2,k]$. The coefficient of $x^\mu$ in $h_jm_{(r,1^b)}$ is the number of monomials $x^\alpha$ of $m_{(r,1^b)}$ that divide $x^\mu$, since the quotient is a monomial of degree $j$ and occurs once in $h_j$. Such an $\alpha$ is given by a position $p$ with $\mu_p\ge r$ for the exponent $r\ge2$ and $b$ of the other $\ell-1$ positions with $\mu_i\ge1$ for the exponents $1$. So the coefficient of $m_\mu$ on the right is $\binom{\ell-1}{b}\sum_{r=2}^{k}\#\{p:\mu_p\ge r\}=\binom{\ell-1}{b}\sum_p\bigl(\min(\mu_p,k)-1\bigr)$. If $\binom{\ell-1}{b}\ne0$ then $\ell\ge b+1=n-k+1$, so every part of $\mu$ is at most $n-(\ell-1)\le k$, and the sum is $\sum_p(\mu_p-1)=n-\ell$. The two coefficients agree.

The right side of the identity lies in $\mathcal R$ because $h_j=s_{(j)}$. Apply Corollary~\ref{cor:semiring}.
\end{proof}

Since $(k-1)\,\chi^{(k,1^{n-k})}(e)=(n-k+1)\,\chi^{(k-1,1^{n-k+1})}(e)$, Corollary~\ref{cor:chain} says that the normalised values $\widehat\chi_k(\K w)=\chi^{(k,1^{n-k})}_q(\K w)\big/\binom{n-1}{k-1}$ form a chain
\[
  \widehat\chi_n(\K w)\succeq\widehat\chi_{n-1}(\K w)\succeq\cdots\succeq\widehat\chi_1(\K w),
\]
where $f\succeq g$ means that $f-g$ has non-negative coefficients: in every degree, the multiplicities of the hook characters in $\K w$, divided by their dimensions, form a chain. At $q=1$ this is the statement of \cite[Cor.~5.1]{McN1} that the chain of normalised hook immanants $\operatorname{per}\ge\cdots\ge\det$ of Skandera \cite{Ska25} on totally non-negative matrices holds coefficient by coefficient in the Kazhdan--Lusztig immanants. Each difference in Corollary~\ref{cor:chain} is a non-negative combination of monomial characters, so the corollary would also follow from Conjecture~\ref{conj:haiman}, and for $n\le10$ it follows from \cite{McN2}. We have not found it in the literature for general $n$.

For a border strip $\lambda/\mu$ let $\mathrm{ht}(\lambda/\mu)$ be the number of its rows minus one.

\begin{corollary}[graded Murnaghan--Nakayama inequalities]\label{cor:MN}
Let $k\ge1$ and $\mu\vdash n-k$. For every $w\in S_n$,
\[
  \sum_\lambda(-1)^{\mathrm{ht}(\lambda/\mu)}\chi^\lambda_q(\K w)\in\N[q],
\]
the sum over all $\lambda\vdash n$ such that $\lambda/\mu$ is a border strip with $k$ boxes.
\end{corollary}

\begin{proof}
By the Murnaghan--Nakayama rule the characteristic of this trace is $s_\mu p_k$, and $p_k=m_{(k)}$ is a hook monomial symmetric function. Apply Corollary~\ref{cor:semiring}.
\end{proof}

At $q=1$ this is \cite[Cor.~5.2]{McN1}, where the factor $p_k$ needs no theorem: it is the characteristic of a non-negative function on $S_k$. At generic $q$ the trace $\phi^{(k)}_q$ is the one-row case of Theorem~\ref{thm:main}. For the staircase $\mu=(r,r-1,\dots,1)$ and $k=2$ the sum has two terms, $\chi^\lambda_q(\K w)-\chi^{\lambda'}_q(\K w)\in\N[q]$ with $\lambda=(r+2,r-1,\dots,1)$; for example $\chi^{(5,2,1)}_q(\K w)-\chi^{(3,2,1,1,1)}_q(\K w)\in\N[q]$ for every $w\in S_8$.

\begin{exa}\label{exa:chain}
Let $n=4$ and write $D_k$ for the trace of Corollary~\ref{cor:chain}, so that $D_4=3\chi^{(4)}_q-\chi^{(3,1)}_q$, $D_3=2\chi^{(3,1)}_q-2\chi^{(2,1,1)}_q$ and $D_2=\chi^{(2,1,1)}_q-3\chi^{(1^4)}_q$. Some values are:
\begin{center}
\begin{tabular}{lccc}
\toprule
$u$ & $D_4(\K u)$ & $D_3(\K u)$ & $D_2(\K u)$\\
\midrule
$2134$ & $1+q$ & $2+2q$ & $1+q$\\
$3214$ & $2+4q+4q^2+2q^3$ & $2+4q+4q^2+2q^3$ & $0$\\
$3412$ & $3+10q+14q^2+10q^3+3q^4$ & $4q+8q^2+4q^3$ & $0$\\
$4231$ & $3+11q+18q^2+18q^3+11q^4+3q^5$ & $2q+6q^2+6q^3+2q^4$ & $0$\\
\bottomrule
\end{tabular}
\end{center}
For $\mu=(1,1)$ and $k=2$, Corollary~\ref{cor:MN} concerns $\chi^{(3,1)}_q-\chi^{(2,2)}_q-\chi^{(1^4)}_q$, whose values at these four elements are $1+q$, $1+2q+2q^2+q^3$, $q+2q^2+q^3$ and $q+3q^2+3q^3+q^4$.
\end{exa}

\part{Unimodality: direct images of Lusztig varieties}\label{part:second}

\section{Lusztig varieties and their direct images}\label{sec:unimodal}

This part proves the unimodality part of Theorem~\ref{thm:main}. It does not use Sections~\ref{sec:gbb}--\ref{sec:stembridge}, and it gives a second proof of positivity. By a theorem of Lusztig, the values $\chi^\lambda_q(\K w)$ are the graded multiplicities of the irreducible characters of $S_n$ in the intersection cohomology of a variety $Y_w(X)$ of flags. We push the intersection complex of $Y_w(X)$ forward to the varieties of partial flags $F_1\subset\dots\subset F_R$, one $R$ at a time. Each push-forward is a proper map, so the relative hard Lefschetz theorem applies to it. The result is the formula of Theorem~\ref{thm:hookformula}, which writes $\phi^{(a,1^{n-a})}_q(\K w)$ as a sum of products of two polynomials, each symmetric and unimodal, with centres that add up to $\ell(w)/2$.

The logical structure is as follows. Sections~\ref{ssec:lusztig}--\ref{ssec:reduction} set up the varieties $\mathcal Y_w$, the strata $\mathcal S_{c,A}$ of the varieties of partial flags and the reduction to base elements (Proposition~\ref{prop:reduction}), whose outcome is that the direct images have unipotent local systems as cohomology sheaves along the strata (Theorem~\ref{thm:unipotent}). Section~\ref{ssec:decomposition} deduces the decomposition of the direct images, with the action of the stabilisers on the multiplicity spaces (Theorem~\ref{thm:decomposition}), and applies the relative hard Lefschetz theorem to the multiplicities (Proposition~\ref{prop:lefschetz}). Up to this point the structural statements are, in another form, results of Abreu and Nigro \cite{AN23}, from whom Theorem~\ref{thm:decomposition} can be taken instead (the paragraph before that theorem says which statements, and Remark~\ref{rem:othershapes} gives the dictionary); Proposition~\ref{prop:lefschetz}(2) is not stated there. The new arguments are in the last two subsections of Section~\ref{sec:decomp}. Section~\ref{ssec:generators} constructs, for every stratum, a permutation $w_c$ with a short longest increasing subsequence whose variety projects onto the closure of the stratum (Proposition~\ref{prop:generators}). Section~\ref{ssec:steps} combines Theorem~\ref{thm:decomposition}, Proposition~\ref{prop:lefschetz} and Proposition~\ref{prop:generators} with Lemma~\ref{lem:cells} to show that the multiplicities at the fixed flags are multiples of trivial characters (Proposition~\ref{prop:trivialsteps}); the hook formula (Theorem~\ref{thm:hookformula}) and Theorem~\ref{thm:main} follow from Propositions~\ref{prop:lefschetz} and~\ref{prop:trivialsteps}.

Throughout this part, varieties are over $\mathbb C$, sheaves are sheaves of $\Q$-vector spaces, and for a variety $Z$ of pure dimension, $\IC(Z)$ is the intersection complex of $Z$ with constant coefficients, normalised to be perverse: it is $\Q[\dim Z]$ on the smooth locus, and the sum of the intersection complexes of the irreducible components. We use the decomposition theorem and the relative hard Lefschetz theorem in the form of \cite[Thms.~6.2.5 and~6.2.10]{BBD}. A polynomial $\sum_ja_jq^j\in\N[q]$ is \emph{symmetric unimodal with centre $t_0/2$}, $t_0\in\Z$, if $a_j=a_{t_0-j}$ for all $j$ and $a_j\le a_{j+1}$ for $j<t_0/2$; the zero polynomial is so for every $t_0$. Sums of such polynomials with the same centre are again of this kind, and so are products, with the centres added \cite[Prop.~1]{Sta89}. The Frobenius characteristic of a representation $\rho$ of a symmetric group is written $\ch\rho$, and $\Lambda_j$ is the group of symmetric functions of degree $j$, with $\Lambda_0=\Z$.

\subsection{Lusztig varieties}\label{ssec:lusztig}
Let $G=GL_n(\mathbb C)$, $V=\mathbb C^n$, $T$ the diagonal torus, $T^{\mathrm{rs}}\subset T$ the open set of matrices with distinct eigenvalues, and $N(T)$ the normaliser of $T$, so that $N(T)/T=S_n$. For $A\subseteq[n]$ let $V_A=\langle e_i:i\in A\rangle$. The subspaces stable under $X\in T^{\mathrm{rs}}$ are the $V_A$. In the convention of Section~\ref{sec:gbb}, two flags are in relative position $w$ if and only if $\dim(F_i\cap F'_j)=\#\{a\le j:w(a)\le i\}$ for all $i,j$, and $O(w)\subset\Fl\times\Fl$ denotes the set of such pairs; its closure is the union of the $O(v)$, $v\le w$. Put
\[
  \mathcal Y^\circ_w=\{(X,F)\in T^{\mathrm{rs}}\times\Fl:\pos(F,XF)=w\},\qquad\mathcal Y_w=\bigsqcup_{v\le w}\mathcal Y^\circ_v .
\]
The fibres of $\mathcal Y_w$ over $X\in T^{\mathrm{rs}}$ are the \emph{Lusztig varieties} $Y_w(X)$. The group $N(T)$ acts on $T^{\mathrm{rs}}\times\Fl$ by $g(X,F)=(gXg^{-1},gF)$ and preserves $\mathcal Y_w$. The map $(X,F)\mapsto(F,XF)$ from $G\times\Fl$ to $\Fl\times\Fl$ is smooth, and the set of $(X,F)$ with $X$ regular semisimple is $G\times_{N(T)}(T^{\mathrm{rs}}\times\Fl)$. Hence $\mathcal Y^\circ_w$ is smooth of dimension $n+\ell(w)$ and dense in the closed set $\mathcal Y_w$, the pull-back of the intersection complex $\IC_w$ of $\overline{O(w)}$ along $\Theta\colon T^{\mathrm{rs}}\times\Fl\to\Fl\times\Fl$, $\Theta(X,F)=(F,XF)$, is a shift of $\IC(\mathcal Y_w)$, and $S_n$ permutes the irreducible components of $\mathcal Y^\circ_w$ transitively: the corresponding subset of $G\times\Fl$ is irreducible, and the connected group $T$ fixes each component.

Let $\mathrm{pr}\colon\mathcal Y_w\to T^{\mathrm{rs}}$ be the projection, and $\mathrm{Ch}_w=\sum_{\lambda\vdash n}\chi^\lambda_q(\K w)s_\lambda$ as in Remark~\ref{rem:restriction}.

\begin{theorem}[Lusztig {\cite[Cor.~14.11]{Lus85}, \cite[Thm.~23.1]{Lus86}}; see {\cite[Thm.~1.5]{AN24}}]\label{thm:lusztig}
The cohomology sheaves $\mathcal H^{\,j-n-\ell(w)}(\mathrm{pr}_*\IC(\mathcal Y_w))$ are constant on $T^{\mathrm{rs}}$. They vanish for odd $j$, and for $j=2k$ the characteristic of the action of $S_n=N(T)/T$ on the stalk, which is $IH^{2k}(Y_w(X))$, is the coefficient of $q^k$ in $\mathrm{Ch}_w$.
\end{theorem}

What is quoted and what is deduced. Lusztig's \cite[Cor.~14.11]{Lus85}, whose hypotheses \cite[13.10]{Lus85} hold for $GL_n$ in every characteristic by \cite[Thm.~23.1]{Lus86}, expresses $\sum_i(-1)^i(A_\chi:{}^p\mathcal H^i)\,q^{i/2}$, the multiplicities of the unipotent character sheaves $A_\chi$ in the perverse cohomology sheaves of the direct image of the intersection complex of the closed Lusztig variety to $G$, degree by degree, through the values $\chi_q(\K w)$; this is how Trinh \cite[Thm.~2.1 and its proof]{Tri} combines them, over a finite field and then over $\mathbb C$ by spreading out. (The assumption of \cite[13.10]{Lus85} is that $G$ is clean \cite[(13.9.2)]{Lus85}, which is \cite[Thm.~23.1(a)]{Lus86}; the condition (23.0.1) there on the characteristic is empty for $GL_n$.) The $S_n$-equivariant identity degree by degree, which is what Theorem~\ref{thm:lusztig} states, is \cite[Thm.~1.1]{Tri} for $G=GL_n$ \cite[Example~1.2]{Tri}: for $X\in G^{\mathrm{rs}}$ and $\sigma\in S_n$, $\sum_iv^{2i}\operatorname{tr}(\sigma\mid IH^{2i}(Y_w(X)))=v^{\ell(w)}\sum_\chi\chi_v(c_w)\chi(\sigma)$, the sum over the irreducible characters $\chi$ of $S_n$, where $S_n$ acts on $IH^*(Y_w(X))$ through the monodromy of $\pi_1(G^{\mathrm{rs}},X)$ described below. Trinh's Hecke algebra has the relation $\delta_s^2=(v^2-1)\delta_s+v^2$ and $c_w$ is the element $C'_w$ of \cite{KL79}, so with $v^2=q$ and $\delta=T$ the right-hand side is the class function with Frobenius characteristic $\mathrm{Ch}_w$, and $IH^{2i}$ gives the coefficient of $q^i$. His intersection cohomology is \'etale with $\overline{\Q}_\ell$ coefficients; by the comparison theorem it has the same graded character as the rational intersection cohomology used here. Abreu and Nigro state the resulting identity $\ch IH^*(Y_w(X))=\mathrm{Ch}_w$ \cite[Thm.~1.5]{AN24}, and in the form needed here, for the direct image of the intersection complex to $G$, whose stalks are the $IH^*(Y_w(X))$, in \cite[Prop.~2.5(3)]{AN23}. The constancy of the cohomology sheaves on $T^{\mathrm{rs}}$, the vanishing in odd degrees and the normalisation of the degrees are deduced in the two remarks that follow. First, the normalisation: $\IC(\mathcal Y_w)[-n-\ell(w)]$ is the constant sheaf in degree $0$ on $\mathcal Y^\circ_w$, so the degree $j-n-\ell(w)$ corresponds to $IH^j$ of the fibres, and the grading of \cite{AN24} gives $q^{j/2}$ to $IH^j$: in \cite[Section~2, before Prop.~2.5]{AN23} the characteristic of a sum $\bigoplus F_i[n_i]$ of shifted perverse sheaves $F_i$ induced by irreducible representations $\rho_{\lambda_i}$ is defined as $\sum q^{-n_i/2}s_{\lambda_i}$. The vanishing for odd $j$ follows. The summands in degree $j$ contribute to the power $q^{j/2}$ only, each with the same sign: no sign in the definition just quoted, and the sign $(-1)^i$, which depends only on the degree, in Lusztig's formula. So for odd $j$ the coefficient of the half-integral power $q^{j/2}$ is, up to that sign, a sum of Schur functions with the multiplicities of the summands as coefficients; since $\mathrm{Ch}_w\in\Lambda[q]$ has no half-integral powers of $q$, these multiplicities vanish. Second, the action: in \cite{AN24} the group $S_n$ acts by the monodromy of the family of all $Y_w(X)$ over the set $G^{\mathrm{rs}}$ of regular semisimple $X$, which factors through the group $S_n$ of the covering $G/T\times T^{\mathrm{rs}}\to G^{\mathrm{rs}}$, $(gT,X)\mapsto gXg^{-1}$. This is Lusztig's description of the $1$-character sheaves, as collected in \cite[Prop.~2.4(1),(3)]{AN23}: every simple summand of the direct image of the constant sheaf of a Bott--Samelson variety $\overline{\mathcal Y}_{\underline w}$ (a sequence $\underline w$ in $S_n$) to $G$ is the intermediate extension of a local system on $G^{\mathrm{rs}}$ induced by an irreducible representation of $S_n$ via $\pi_1(G^{\mathrm{rs}})\to S_n$; by the decomposition theorem $\IC(\mathcal Y_w)$ is a summand of such a direct image for a reduced word of $w$, so the same holds for its direct image. The covering $G/T\times T^{\mathrm{rs}}$ is connected, so the cohomology sheaves of the direct image become constant after pull-back to it; restricted to $\{eT\}\times T^{\mathrm{rs}}$, over which the pulled-back family is $\mathcal Y_w$ itself, this says that they are constant on $T^{\mathrm{rs}}$. The pulled-back family is the associated bundle $G\times^T\mathcal Y_w$, the quotient of $G\times\mathcal Y_w$ by $(g,X,F)\sim(gt^{-1},X,tF)$, $t\in T$, which maps to $(gT,X)$ and to $gF$; it is not in general a product. So the monodromy is the action of the covering group $N(T)/T$ on the stalks, given on $\mathcal Y_w$ by the action of $N(T)$, and this is well defined on the cohomology of the fibres because the connected group $T$ acts trivially on it. Throughout this part we let $S_n$ act through the group of permutation matrices; it acts freely on $T^{\mathrm{rs}}$, hence on all the varieties over $T^{\mathrm{rs}}$ below. For example $Y_e(X)$ is the set of the $n!$ flags of coordinate subspaces, and $\mathrm{Ch}_e=h_1^n$; for $n=2$, $Y_s(X)=\mathbb P^1$ and $\mathrm{Ch}_s=(1+q)h_2$. The second example fixes the normalisation of the action: $S_2$ acts trivially on the cohomology of $\mathbb P^1$, in agreement with $h_2$, whereas a twist of the action by the sign character would give $(1+q)e_2$ (the first example does not distinguish the two, since $h_1^n=e_1^n$). Trinh \cite[Thm.~1.1]{Tri} computes the graded character of the intersection cohomology of the closed Lusztig varieties over the regular semisimple locus for every connected reductive group, from the work of Lusztig and Abreu--Nigro.

\subsection{Push-forward to partial flags}
Let $0\le R\le n$. Let $\Fl_R$ be the variety of partial flags $x=(F_1\subset\dots\subset F_R)$ of $V$ with $\dim F_i=i$, let $\pi_R\colon\Fl\to\Fl_R$ forget the other spaces, and put
\[
  \mathcal P_R=T^{\mathrm{rs}}\times\Fl_R,\qquad\Pi_R\colon\mathcal Y_w\to\mathcal P_R,\qquad p_R\colon\mathcal P_{R+1}\to\mathcal P_R .
\]
So $\Pi_0=\mathrm{pr}$, $\Pi_R=p_R\Pi_{R+1}$, and all these maps are projective and $N(T)$-equivariant. Let $J=\{s_i:i>R\}$; it generates the group $S_{(R)}$ of Section~\ref{sec:prelim}, and $\pos(F,F')\in S_{(R)}$ if and only if $\pi_RF=\pi_RF'$.

Let $\mathcal C$ be the bounded $G$-equivariant derived category of constructible sheaves on $\Fl\times\Fl$ \cite{BL}, with the convolution $L*K=\mathrm{pr}_{13!}(\mathrm{pr}_{12}^*L\otimes\mathrm{pr}_{23}^*K)$, and let $\Delta_v$ be the extension by zero of the constant sheaf on $O(v)$. We use four standard facts: $\mathcal C$ is generated as a triangulated category by the $\Delta_v$ (the stabilisers of points of $O(v)$ are connected); $\Delta_u*\Delta_v\cong\Delta_{uv}$ if $\ell(uv)=\ell(u)+\ell(v)$; every $\Delta_v$ is invertible for $*$ (only the existence of an inverse is used below, in the proof of Proposition~\ref{prop:reduction}, so its normalisation plays no role); and $\Delta_s*\Delta_s$ lies in the triangulated subcategory generated by $\Delta_e$ and $\Delta_s$, being supported on $O(e)\cup O(s)$. For $K\in\mathcal C$ put
\[
  \Psi_R(K)=(\mathrm{id}\times\pi_R)_!\,\Theta^*K,
\]
a complex on $\mathcal P_R$ that is equivariant for $N(T)$, in particular for $S_n$. The convolution arguments below take place in $\mathcal C$. Of the complexes on $\mathcal P_R$ we use only the equivariance for the finite group $S_n$ of permutation matrices and its subgroups $\Sigma$, which act freely: a $\Sigma$-equivariant complex on $\mathcal P_R$ is the same as a complex on $\mathcal P_R/\Sigma$, and this is the category in which the decompositions of Section~\ref{ssec:decomposition} are stated. Then $\Psi_R$ is a triangulated functor to $S_n$-equivariant complexes, $\Psi_R(\Delta_v)$ is the direct image with compact supports of the constant sheaf of $\mathcal Y^\circ_v$, so that the set of points at which its stalks do not vanish is $\Pi_R(\mathcal Y^\circ_v)$ (a non-empty variety has non-zero cohomology with compact supports in its top degree), and $\Psi_R(\IC_w)$ is a shift of $\Pi_{R*}\IC(\mathcal Y_w)$.

\begin{lemma}[trace property]\label{lem:trace}
Let $L\in\mathcal C$ be supported on $\bigcup_{y\in S_{(R)}}O(y)$. Then $\Psi_R(L*K)\cong\Psi_R(K*L)$ for every $K\in\mathcal C$.
\end{lemma}

\begin{proof}
By base change, $\Psi_R(L*K)$ is the direct image with compact supports of $L(F,F_1)\otimes K(F_1,XF)$ along $(X,F,F_1)\mapsto(X,\pi_RF)$, and $\Psi_R(K*L)$ that of $K(F,F_1)\otimes L(F_1,XF)$. The automorphism $\mathrm{rot}(X,F,F_1)=(X,F_1,XF)$ of $T^{\mathrm{rs}}\times\Fl\times\Fl$ pulls the second sheaf back to $K(F_1,XF)\otimes L(XF,XF_1)$, which is $K(F_1,XF)\otimes L(F,F_1)$ by the equivariance of $L$. On the support of $L(F,F_1)$ we have $\pi_RF_1=\pi_RF$, so $\mathrm{rot}$ commutes with the two maps to $\mathcal P_R$. All the maps used commute with the action of $N(T)$, so the isomorphism is one of equivariant complexes.
\end{proof}

At the level of functions on the flags over a finite field, the lemma says that the count of the flags $F$ over a given $x\in\Fl_R$, weighted by a function of $\pos(F,XF)$, is a trace for the Hecke algebra of $S_{(R)}$.

\subsection{Greedy flags and strata}
Let $X\in T^{\mathrm{rs}}$ and $x\in\Fl_R$. Let $U_x=\mathbb C[X]F_R$ be the smallest $X$-stable subspace containing $F_R$ $(U_x=0$ if $R=0)$. It is $V_A$ for a set $A$ of some size $m\ge R$, the \emph{span} of $x$. The \emph{greedy flag} of $x$ is the flag $F_1\subset\dots\subset F_m=U_x$ extending $x$ with
\[
  F_i=F_{i-1}+XF_{j_i},\qquad j_i=\min\{j:XF_j\not\subset F_{i-1}\}\qquad(R<i\le m).
\]
It is well defined: for $R\le i-1<m$ the space $F_{i-1}$ contains $F_R$ and is smaller than $U_x$, so it is not $X$-stable and $j_i\le i-1$ exists, and $XF_{j_i-1}\subset F_{i-1}$ gives $\dim F_i=i$. Its \emph{type} is its relative position with its image under $X$, an element of $S_m$.

\begin{definition}\label{def:greedy}
For $0\le R\le m$ let $\mathcal G_{R,m}$ be the set of $c\in S_m$ such that the values $R+1,\dots,m$ occur from left to right in increasing order in the word $c(1)\cdots c(m)$, and every cycle of $c$ meets $[R]$. For $c\in\mathcal G_{R,m}$ and $r\in[R]$ let $k_r\ge0$ be minimal with $c^{k_r+1}(r)\in[R]$, and put $\sigma(r)=c^{k_r+1}(r)$. The elements $c(r),\dots,c^{k_r}(r)$ are the \emph{beads} of the \emph{chain} of $r$.
\end{definition}

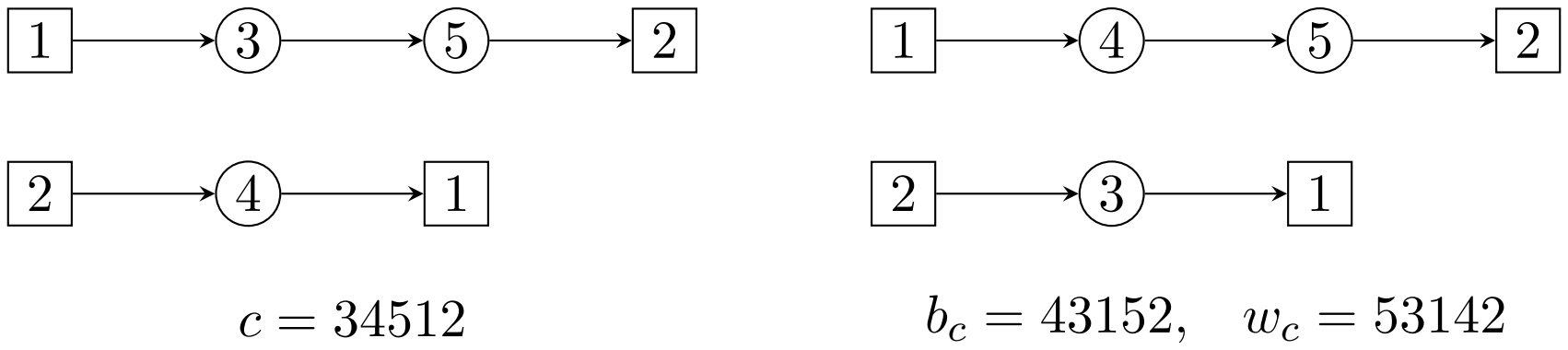
\begin{figure}[ht]
\centering
\begin{tikzpicture}[x=1.15cm,y=1cm,>=stealth,
  root/.style={draw,rectangle,inner sep=2.5pt,minimum size=13pt},bead/.style={draw,circle,inner sep=1.5pt,minimum size=13pt}]
\node[root] (r1) at (0,1.1) {$1$}; \node[bead] (a1) at (1.3,1.1) {$3$}; \node[bead] (a2) at (2.6,1.1) {$5$}; \node[root] (e1) at (3.9,1.1) {$2$};
\node[root] (r2) at (0,0) {$2$}; \node[bead] (b1) at (1.3,0) {$4$}; \node[root] (e2) at (2.6,0) {$1$};
\draw[->] (r1)--(a1); \draw[->] (a1)--(a2); \draw[->] (a2)--(e1); \draw[->] (r2)--(b1); \draw[->] (b1)--(e2);
\node at (1.95,-0.9) {$c=34512$};
\begin{scope}[xshift=6.2cm]
\node[root] (r1) at (0,1.1) {$1$}; \node[bead] (a1) at (1.3,1.1) {$4$}; \node[bead] (a2) at (2.6,1.1) {$5$}; \node[root] (e1) at (3.9,1.1) {$2$};
\node[root] (r2) at (0,0) {$2$}; \node[bead] (b1) at (1.3,0) {$3$}; \node[root] (e2) at (2.6,0) {$1$};
\draw[->] (r1)--(a1); \draw[->] (a1)--(a2); \draw[->] (a2)--(e1); \draw[->] (r2)--(b1); \draw[->] (b1)--(e2);
\node at (1.95,-0.9) {$b_c=43152$,\quad $w_c=53142$};
\end{scope}
\end{tikzpicture}
\caption{The element $c\in\mathcal G_{2,5}$ with $\sigma=(1\,2)$ and $k=(2,1)$. An arrow $i\to j$ means $c(i)=j$; squares are the roots, circles the beads. Left: the numbering of the beads by layers, which gives $c$. Right: the numbering by blocks, shorter chains first, which gives the element $b_c$ of Section~\ref{ssec:generators}; there $w_c$ is obtained from $b_c$ by exchanging the values $4$ and $5$, and has no increasing subsequence of length $3$.}\label{fig:chains}
\end{figure}

Thus $\mathcal G_{R,R}=S_R$, the set $\mathcal G_{0,m}$ is empty for $m>0$, and $\mathcal G_{1,m}$ consists of the cycle $c_m=23\cdots m1$. Every $i>R$ is a bead of one chain, $\sigma\in S_R$ and $\sum_rk_r=m-R$. The pair $(\sigma,k)$ determines $c$, and every pair occurs: the beads are the values greater than $R$, and the $t$-th beads of the chains stand in the positions of the $(t-1)$-th beads (of the roots $r$, for $t=1$), so the first condition holds if and only if the beads are numbered $R+1,R+2,\dots$ layer by layer, first the first beads of all chains in the order of their roots, then the second beads in the same order, and so on (Figure~\ref{fig:chains}). So $\#\mathcal G_{R,m}=R!\binom{m-1}{R-1}$ for $R\ge1$.

\begin{lemma}\label{lem:greedy}
\begin{enumerate}
\item Let $c\in S_m$ satisfy the first condition of Definition~\ref{def:greedy}. Then $c\in\mathcal G_{R,m}$ if and only if $c^{-1}(i)<i$ for every $i>R$.
\item The type of a greedy flag of span $m$ lies in $\mathcal G_{R,m}$.
\item Let $c\in\mathcal G_{R,m}$, let $U$ be an $X$-stable subspace of dimension $m$ and $F'$ a flag of $U$ with $\pos(F',XF')=c$. Then $F'$ is the greedy flag of $x=\pi_RF'$, and $U=U_x$.
\end{enumerate}
\end{lemma}

\begin{proof}
(1) Let $i>R$ and $j=c^{-1}(i)$. The values in the positions before $j$ are at most $R$ or, by the first condition, smaller than $i$. So $c\{1,\dots,j\}\subseteq\{1,\dots,i\}$ and $j\le i$. If $j<i$ for all $i>R$, then the cycle of $i$, followed backwards, decreases until it meets $[R]$. If $j=i$ for some $i>R$, then $i$ is a fixed point of $c$, a cycle that does not meet $[R]$.

(2) Let $c$ be the type. Since $XF_{j_i-1}\subset F_{i-1}$, $XF_{j_i}\not\subset F_{i-1}$ and $XF_{j_i}\subset F_i$, the dimension of $F_{i'}\cap XF_{j_i}$ exceeds that of $F_{i'}\cap XF_{j_i-1}$ exactly for $i'\ge i$, that is, $c(j_i)=i$. Also $XF_{j_i}\subset F_i$ gives $j_{i+1}>j_i$. So the values $R+1,\dots,m$ occur in increasing order, and $c^{-1}(i)=j_i<i$; apply (1).

(3) Let $i>R$ and $j=c^{-1}(i)$. By the proof of (1), $c(j')<i$ for $j'<j$, so $XF'_{j-1}\subset F'_{i-1}$, $XF'_j\subset F'_i$ and $XF'_j\not\subset F'_{i-1}$. Hence $F'_{i-1}$ is not $X$-stable and $F'_i=F'_{i-1}+XF'_j$ with $j$ minimal. By induction on $i$ the flag $F'$ is greedy, and $U=F'_m$ is the smallest stable subspace containing $F'_R$.
\end{proof}

For $c\in\mathcal G_{R,m}$ and $A\subseteq[n]$ with $\#A=m$ let
\[
  \mathcal S_{c,A}=\{(X,x)\in\mathcal P_R:\ U_x=V_A\text{ and the greedy flag of $x$ has type }c\}.
\]
By Lemma~\ref{lem:greedy}(2) these sets partition $\mathcal P_R$. An element $g\in S_n$ maps $\mathcal S_{c,A}$ to $\mathcal S_{c,gA}$, and the stabiliser of $A$ is $S_A\times S_{A^c}$, where $A^c$ is the complement of $A$. We write $\mathcal S_c=\mathcal S_{c,[m]}$ when $n=m$. For $d\in S_{n-m}$ let $c\oplus d\in S_n$ act as $c$ on $[m]$ and as $d$ on the last $n-m$ letters. For a composition $\alpha$ of $n-m$ let $d_\alpha$ be the product, in increasing order of $i$, of the simple reflections $s_i$ of the Young subgroup $S_\alpha$ of $S_{n-m}$, and call the elements $c\oplus d_\alpha$ the \emph{base elements}.

\begin{lemma}[strata]\label{lem:strata}
\begin{enumerate}
\item $\mathcal S_{c,A}$ is locally closed in $\mathcal P_R$. The map $(X,F')\mapsto(X,\pi_RF')$ is an isomorphism from $\{(X,F'):X\in T^{\mathrm{rs}},\ F'\text{ a flag of }V_A,\ \pos(F',XF')=c\}$ to $\mathcal S_{c,A}$. So $\mathcal S_{c,A}$ is smooth of dimension $n+\ell(c)$, the group $S_A$ permutes its connected components transitively, and $S_{A^c}$ preserves each of them.
\item For $d\in S_{n-m}$, $\Psi_R(\Delta_{c\oplus d})\cong\bigoplus_{\#A=m}i_{A!}\,\mathrm{pr}_A^*\,\mathcal E_d$, where $i_A$ is the inclusion of $\mathcal S_{c,A}$, $\mathrm{pr}_A(X,x)$ is the restriction of $X$ to $V_{A^c}$, a regular element $X''$ of the diagonal torus of $GL(V_{A^c})$, and $\mathcal E_d$ is the direct image with compact supports of the constant sheaf of the family of the $Y^\circ_d(X'')$. The isomorphism is compatible with the actions of $N(T)$.
\item The cohomology sheaves of $\mathcal E_{d_\alpha}$ are constant.
\end{enumerate}
\end{lemma}

\begin{proof}
(1) The condition that $XF_{j'}\subset F_{i-1}$ for $j'<j$ and $XF_j\not\subset F_{i-1}$ is locally closed, and where it holds $F_{i-1}+XF_j$ is a morphism to a Grassmannian. So the set where the greedy flag has a given sequence $(j_i)$ is locally closed, the greedy flag is a morphism on it, and the condition that it has type $c$ is locally closed. So is $U_x=V_A$: it says that $F_R\subseteq V_A$ and $F_R\not\subseteq V_{A'}$ for the proper subsets $A'$ of $A$. By Lemma~\ref{lem:greedy}(3) the map of the statement is a bijection onto $\mathcal S_{c,A}$, with inverse the greedy flag. Its source is an open subset of the product of the variety $\mathcal Y^\circ_c$ of $V_A$ and a torus, on which $S_{A^c}$ acts through the torus; the rest follows from the properties of $\mathcal Y^\circ_c$ recalled above.

(2) Since $c\oplus d$ maps $[m]$ to itself, a flag $F$ with $\pos(F,XF)=c\oplus d$ has $F_m$ stable under $X$, say $F_m=V_A$, the flag $(F_i)_{i\le m}$ of $V_A$ is in position $c$ with its image, and the flag $(F_{m+i}/F_m)_i$ of $V/V_A\cong V_{A^c}$ is in position $d$ with its image; conversely such a pair of flags gives $F$. So $\mathcal Y^\circ_{c\oplus d}$ is the disjoint union over $A$ of the fibre products of $\mathcal S_{c,A}$, by (1), with the family of the $Y^\circ_d(X'')$ over the torus of $V_{A^c}$, and $\Pi_R$ is the first projection. Apply base change.

(3) By (1) for $R=1$, the family of the $Y^\circ_{c_k}(X)$, $c_k=23\cdots k1$, is the family of the lines in $\mathbb C^k$ that lie in no proper coordinate subspace, a product of the base and the torus $(\mathbb C^*)^{k-1}$. By the argument of (2), $Y^\circ_{d_\alpha}(X'')$ is the disjoint union, over the ordered partitions of the eigenlines into blocks of sizes $\alpha_1,\alpha_2,\dots$, of products of such varieties. So the family is a product.
\end{proof}

\subsection{Reduction to base elements}\label{ssec:reduction}
The next statement is due to He \cite{He}; the case $R=0$, where $S_{(R)}=S_n$ acts by conjugation, is the theorem of Geck and Pfeiffer \cite[Thm.~3.2.9]{GP}.

\begin{proposition}[He {\cite[Cor.~2.6, Prop.~3.4, Cor.~3.8]{He}}]\label{prop:he}
Let $\mathcal O\subseteq S_n$ be an orbit of $S_{(R)}$ acting by conjugation, and $\mathcal O_{\min}$ the set of its elements of minimal length.
\begin{enumerate}
\item Every $v\in\mathcal O$ can be brought into $\mathcal O_{\min}$ by a sequence of steps $u\mapsto sus$ with $s\in J$ and $\ell(sus)\le\ell(u)$.
\item Any two elements of $\mathcal O_{\min}$ are joined by a sequence of steps $u\mapsto u'=yuy^{-1}$ with $y\in S_{(R)}$, $\ell(u')=\ell(u)$, and $\ell(yu)=\ell(y)+\ell(u)$ or $\ell(uy^{-1})=\ell(u)+\ell(y)$.
\item $\mathcal O$ contains an element $c\oplus d$ with $c\in\mathcal G_{R,m}$ and $d\in S_{n-m}$. Here $m$ and $c$ are determined by $\mathcal O$, and $d$ up to conjugacy in $S_{n-m}$. If $d$ has minimal length in its conjugacy class, then $c\oplus d\in\mathcal O_{\min}$. In particular the base element $c\oplus d_\alpha$ lies in $\mathcal O_{\min}$, where $\alpha$ lists the lengths of the cycles of $d$.
\end{enumerate}
\end{proposition}

\begin{proof}
We cite \cite{He} in the numbering of the arXiv version, arXiv:math/0611055v1. Its statements are for a Coxeter group $W$, a subset $J$ of its simple reflections and a twist, and they are formulated partly for elements and partly for pairs. The following dictionary summarises the translation; the proof justifies its lines.
\begin{center}
\small
\begin{tabular}{p{0.47\textwidth}p{0.45\textwidth}}
\toprule
In \cite{He} & Here\\
\midrule
Coxeter group $W$, subsets $J$, $J'$ of its simple reflections, isomorphism $\delta\colon W_J\to W_{J'}$ with $\delta(J)=J'$ & $S_n$, $J=J'=\{s_i:i>R\}$, $\delta=\mathrm{id}$, $W_J=S_{(R)}$\\
$W_J$-orbits in $W$ for the action $x\cdot y=xy\delta(x)^{-1}$; relations $\to_\delta$ and $\sim_\delta$ \cite[3.1, Cor.~3.8]{He} & orbits $\mathcal O$ of $S_{(R)}$ under conjugation; the steps of parts (1) and (2)\\
orbit representatives $wv$: $w$ of minimal length in $wW_{J'}$, $v\in W_{I(w,\delta)}$, $I(w,\delta)$ the largest $K\subseteq J'$ with $\delta(wKw^{-1})=K$ \cite[Cor.~2.6]{He}; applied to the orbit of the inverses & $w=c\oplus e$ with $c\in\mathcal G_{R,m}$, of minimal length in $S_{(R)}w$; $I=\{s_i:i>m\}$, with group $S_{n-m}$; $v=d$\\
$\sigma$-twisted conjugacy classes of $W_{I(w,\delta)}$, $\sigma(v)=\delta(wvw^{-1})$ & conjugacy classes of $S_{n-m}$, since $c\oplus e$ commutes with $S_{n-m}$\\
pairs $(w_1,w_2)\in W\times W$, of length $l(w_1)+l(w_2)$, and the double cosets $W_{c'}\backslash(W\times W)/W_c$ for $c=(J,J',\delta)$ and $c'$ the whole group with the identity \cite[3.3, Prop.~3.4, proof of Cor.~2.6]{He} & the elements $w_1^{-1}w_2$ and the orbits $\mathcal O$\\
pairs $(w_1v,w_2)$ with $v$ of minimal length in its $\sigma$-twisted class \cite[Prop.~3.4(2)]{He} & $c\oplus d\in\mathcal O_{\min}$ for $d$ of minimal length in its class, e.g.\ $d=d_\alpha$\\
\bottomrule
\end{tabular}
\end{center}
Parts (1) and (2) are \cite[Cor.~3.8]{He} for $W=S_n$, the subset $J$ and the trivial twist; its hypothesis, that $W_J$ is finite or the orbit meets the set of minimal coset representatives, holds because $S_{(R)}$ is finite. For (3), \cite[Cor.~2.6]{He}, applied to the inverses, says that $\mathcal O$ contains an element $wv$, where $w$ has minimal length in $S_{(R)}w$, that is, the values $R+1,\dots,n$ occur in increasing order in the word of $w$, and $v$ lies in the group generated by the largest subset $I\subseteq J$ with $wIw^{-1}=I$; that $w$ is determined by $\mathcal O$, and $v$ up to $w$-twisted conjugacy in that group, which conjugation by $w$ preserves because $wIw^{-1}=I$. \cite[Prop.~3.4]{He} is stated for pairs $(w_1,w_2)\in S_n\times S_n$, of length $\ell(w_1)+\ell(w_2)$, and their double cosets under the diagonal copies of $S_n$ on the left and of $S_{(R)}$ on the right; the map $(w_1,w_2)\mapsto w_1^{-1}w_2$ identifies these double cosets with the $S_{(R)}$-orbits \cite[proof of Cor.~2.6]{He}. In this case the pairs of \cite[Prop.~2.4, Prop.~3.4]{He} are the pairs $(1,x)$ with $x$ of minimal length in $xS_{(R)}$, and the set attached to $(1,x)$ in \cite[Prop.~2.4]{He}, the largest $K\subseteq J$ with $xKx^{-1}=K$ (both twists being trivial), is the set $I(x,\delta)$ of \cite[Cor.~2.6]{He}. For $x=w^{-1}$, with $w$ as above, this is the set $I$, because $w^{-1}Kw=K$ if and only if $wKw^{-1}=K$; so the two statements refer to the same subset $I$ and the same group. The minimal length of a pair in a double coset is the minimal length of an element of the orbit, since the pair $(w_1,w_2)$ is in the double coset of $(1,w_1^{-1}w_2)$ and $\ell(w_1^{-1}w_2)\le\ell(w_1)+\ell(w_2)$. So \cite[Prop.~3.4(2)]{He}, applied to the orbit $\mathcal O^{-1}$ of the inverses, gives $wv\in\mathcal O_{\min}$ for some $v$ of minimal length in its $w$-twisted conjugacy class, which is an ordinary conjugacy class because the twist is trivial (see below); hence $wv\in\mathcal O_{\min}$ for every such $v$, since $\ell(wv)=\ell(w)+\ell(v)$. (In \cite[Prop.~3.4]{He} the left group is the diagonal copy of the whole of $S_n$, so the first entry $w_1$ of his pair, a minimal coset representative for it, is $1$, and his pair $(w_1v,w_2)=(v,w_2)$, with $w_2=w^{-1}$ of minimal length in $w^{-1}S_{(R)}$, corresponds to the element $v^{-1}w^{-1}$ of $\mathcal O^{-1}$, whose inverse is $wv$. Here $\ell(wv)=\ell(w)+\ell(v)$ because $wv=(wvw^{-1})w$ and conjugation by $w$ permutes $I$.) It remains to identify $w$ and $I$. Let $M$ be the union of the cycles of $w$ that meet $[R]$ and $N$ its complement. The values in $N$ stand in the positions in $N$, in increasing order, so $w$ is the identity on $N$. If some $u\in M$ with $u>R$ were greater than some $u'\in N$, then its position $w^{-1}(u)$ would be greater than $u'$, the position of $u'$, and so on backwards along the cycle of $u$, which would never reach $[R]$. So $M=[m]$ for some $m$, and $w=c\oplus e$ with $c\in\mathcal G_{R,m}$. If $s_i\in I$, then $ws_iw^{-1}$, the transposition of $w(i)$ and $w(i+1)$, is in $I$, so $w(i),w(i+1)>R$ are consecutive and $s_{w(i)}\in I$; repeating this, the cycles of $i$ and $i+1$ do not meet $[R]$. Hence $I=\{s_i:i>m\}$, the twist is trivial, and $wv=c\oplus d$. An element of $S_{n-m}$ of cycle type $\mu$ has length at least $n-m-\ell(\mu)$, with equality exactly for the products of distinct simple reflections; so $d_\alpha$ has minimal length in the class of $d$.
\end{proof}

\begin{proposition}[reduction]\label{prop:reduction}
Let $v\in S_n$ and let $c\oplus d_\alpha$ be the base element of Proposition~\ref{prop:he}(3) for the orbit $\mathcal O$ of $v$.
\begin{enumerate}
\item If $v\in\mathcal O_{\min}$, then $\Psi_R(\Delta_v)\cong\Psi_R(\Delta_{c\oplus d_\alpha})$.
\item If $v\notin\mathcal O_{\min}$, then $\Psi_R(\Delta_v)$ lies in the triangulated subcategory generated by the $\Psi_R(\Delta_u)$ for the base elements $u$ with $\ell(u)<\ell(v)$.
\end{enumerate}
Hence $\Psi_R(K)$ lies in the triangulated subcategory generated by the $\Psi_R(\Delta_u)$, $u$ a base element, for every $K\in\mathcal C$.
\end{proposition}

\begin{proof}
(1) Let $u'=yuy^{-1}$ be a step of Proposition~\ref{prop:he}(2) with $\ell(yu)=\ell(y)+\ell(u)$. Then $yu=u'y$ and the lengths add on both sides, so $\Delta_y*\Delta_u\cong\Delta_{u'}*\Delta_y$ and, by Lemma~\ref{lem:trace} for $L=\Delta_y$,
\[
  \Psi_R(\Delta_{u'})\cong\Psi_R(\Delta_y*\Delta_u*\Delta_y^{-1})\cong\Psi_R(\Delta_u*\Delta_y^{-1}*\Delta_y)=\Psi_R(\Delta_u).
\]
The other case is the same, with $\Delta_u*\Delta_{y^{-1}}\cong\Delta_{y^{-1}}*\Delta_{u'}$.

(2) We use induction on $\ell(v)$. Take a sequence as in Proposition~\ref{prop:he}(1), and consider a step $u\mapsto sus$. If $sus=u$, the step changes nothing. If $\ell(sus)=\ell(u)$ and $sus\ne u$, then exactly one of $su$, $us$ is shorter than $u$; if $su<u$, then $\Delta_u\cong\Delta_s*\Delta_{su}$ and $\Delta_{sus}\cong\Delta_{su}*\Delta_s$, so $\Psi_R(\Delta_u)\cong\Psi_R(\Delta_{sus})$ by Lemma~\ref{lem:trace}, and likewise if $us<u$. If $\ell(sus)=\ell(u)-2$, then $\Delta_u\cong\Delta_s*\Delta_{sus}*\Delta_s$, so $\Psi_R(\Delta_u)\cong\Psi_R(\Delta_{sus}*\Delta_s*\Delta_s)$ lies in the subcategory generated by $\Psi_R(\Delta_{sus})$ and $\Psi_R(\Delta_{sus}*\Delta_s)=\Psi_R(\Delta_{su})$. Apply this to the first step of the sequence that shortens the element, and then the induction hypothesis and (1) to the two shorter elements.
\end{proof}

\begin{corollary}\label{cor:images}
Let $n=m$, $c\in\mathcal G_{R,m}$ and $v\in S_m$.
\begin{enumerate}
\item If $\ell(v)<\ell(c)$, then $\Pi_R(\mathcal Y^\circ_v)$ does not meet $\mathcal S_c$.
\item If $v$ is conjugate to $c$ under $S_{(R)}$ and $\ell(v)=\ell(c)$, then $\Pi_R(\mathcal Y^\circ_v)=\mathcal S_c$ and $\Pi_R(\mathcal Y_v)=\overline{\mathcal S_c}$.
\item $\Pi_R$ maps $\mathcal Y_c$ onto $\overline{\mathcal S_c}$, and it is an isomorphism over the open subset $\mathcal S_c$.
\end{enumerate}
\end{corollary}

\begin{proof}
By Lemma~\ref{lem:strata}(2), $c$ is the only base element $u$ of $S_m$ for which $\Psi_R(\Delta_u)$ is not zero on $\mathcal S_c$, and the stalks of $\Psi_R(\Delta_c)$ do not vanish exactly on $\mathcal S_c$. (For $u=c$ the only set $A$ is $[m]$, so $V_{A^c}=0$, $d$ is the empty permutation and $Y^\circ_d(X'')$ is a point; hence $\Psi_R(\Delta_c)$ is the extension by zero of the constant sheaf of $\mathcal S_c$.) The stalks of $\Psi_R(\Delta_v)$ do not vanish exactly on $\Pi_R(\mathcal Y^\circ_v)$, a set that need not be closed. So (1) and (2) follow from Proposition~\ref{prop:reduction}, since $c\in\mathcal O_{\min}$ by Proposition~\ref{prop:he}(3). For (3), every $v<c$ is shorter than $c$, so the part of $\mathcal Y_c$ over $\mathcal S_c$ is $\mathcal Y^\circ_c$; apply Lemma~\ref{lem:strata}(1).
\end{proof}

A local system is \emph{unipotent} if it is an iterated extension of constant sheaves.

\begin{theorem}[unipotent along the strata]\label{thm:unipotent}
Let $K\in\mathcal C$, let $\mathcal S_{c,A}$ be a stratum of $\mathcal P_R$ and $\Sigma$ a subgroup of $S_A$. Then the cohomology sheaves of the complex on $\mathcal S_{c,A}/\Sigma$ defined by the $\Sigma$-equivariant complex $\Psi_R(K)|_{\mathcal S_{c,A}}$ are unipotent local systems.
\end{theorem}

\begin{proof}
The group $\Sigma$ acts freely on $\mathcal S_{c,A}$, so the equivariant complex descends to the quotient, and $K\mapsto\Psi_R(K)|_{\mathcal S_{c,A}}$, followed by descent, is a triangulated functor from $\mathcal C$ to the derived category of $\mathcal S_{c,A}/\Sigma$; the isomorphisms of Lemma~\ref{lem:trace} and Proposition~\ref{prop:reduction} are isomorphisms of equivariant complexes, so they descend. The complexes on $\mathcal S_{c,A}/\Sigma$ whose cohomology sheaves are unipotent local systems form a triangulated subcategory, because unipotent local systems are closed under kernels, cokernels and extensions. By Proposition~\ref{prop:reduction} it is enough to treat $K=\Delta_u$ for a base element $u=c'\oplus d_\alpha$. By Lemma~\ref{lem:strata}, the restriction of $\Psi_R(\Delta_u)$ to $\mathcal S_{c,A}$ is zero if $c'\ne c$, and for $c'=c$ it is the pull-back of $\mathcal E_{d_\alpha}$, which has constant cohomology sheaves, along $\mathrm{pr}_A$; this map is constant on the orbits of $\Sigma$, because $S_A$ acts trivially on $V_{A^c}$, and the isomorphism of Lemma~\ref{lem:strata}(2) is equivariant. So the descended complex is the pull-back of $\mathcal E_{d_\alpha}$ along the induced map from $\mathcal S_{c,A}/\Sigma$.
\end{proof}

\section{The decomposition and the hook formula}\label{sec:decomp}

This section contains the decomposition of the direct images and the proof of the hook formula. The conventions of Section~\ref{sec:unimodal} remain in force.

\subsection{The decomposition}\label{ssec:decomposition}
For a stratum write $\IC(\overline{\mathcal S_{c,A}})$ for the sum of the $\IC(\overline C)$ over the connected components $C$ of $\mathcal S_{c,A}$. We prove the decomposition of the direct images in three steps: an equivariant splitting, the supports and local systems, and the action of the stabilisers.

\emph{Relation to \cite{AN23}.} The result of the three steps, Theorem~\ref{thm:decomposition}, can also be obtained from the work of Abreu and Nigro. Part (1) is the restriction to $T^{\mathrm{rs}}$ of \cite[Thm.~5.11]{AN23} for the set $J$ of this part, and part (2), with the product formula of Proposition~\ref{prop:lefschetz}(3), is \cite[Cor.~1.7]{AN23} for consecutive $R$. Three translations are needed to pass from their statements to ours: the identification of their index set with the pairs $(c,A)$, of their parabolic Lusztig varieties with the closures of the strata $\mathcal S_{c,A}$, and of their local systems, which over $T^{\mathrm{rs}}$ become constant sheaves tensored with representations of $S_{A^c}$. These are items (1)--(3) of Remark~\ref{rem:othershapes}. The lemmas of this subsection give an independent proof, in the form used later: over $T^{\mathrm{rs}}$, with the explicit strata and with the equivariance for $S_n$.

\begin{lemma}[equivariant splitting]\label{lem:splitting}
Let $\Sigma\subseteq S_n$ be a subgroup, $\mathcal Z$ a variety of pure dimension with a free action of $\Sigma$, and $f\colon\mathcal Z\to\mathcal P_R$ a projective $\Sigma$-equivariant map. Then there is an isomorphism of $\Sigma$-equivariant complexes $f_*\IC(\mathcal Z)\cong\bigoplus_i{}^p\mathcal H^i(f_*\IC(\mathcal Z))[-i]$, and each ${}^p\mathcal H^i(f_*\IC(\mathcal Z))$ is a semisimple perverse sheaf. It is a direct sum of simple perverse sheaves $\IC(Z,L)$, for closed irreducible subsets $Z$ of $\mathcal P_R$ and irreducible local systems $L$ on open subsets of them, and $\Sigma$ permutes its isotypic components. If $\operatorname{End}(\IC(Z,L))=\Q$, in particular if $L$ is constant, the isotypic component of $\IC(Z,L)$ is $\IC(Z,L)\otimes\operatorname{Hom}(\IC(Z,L),{}^p\mathcal H^i)$.
\end{lemma}

\begin{proof}
Let $\rho\colon\mathcal P_R\to\mathcal P_R/\Sigma$ and $\rho'\colon\mathcal Z\to\mathcal Z/\Sigma$ be the quotient maps, which are finite and \'etale, and $\bar f\colon\mathcal Z/\Sigma\to\mathcal P_R/\Sigma$ the induced map; the square they form with $f$ is cartesian, and $\bar f$ is projective, because the tensor product of the translates under $\Sigma$ of a line bundle that is relatively ample for $f$ is relatively ample and descends to $\mathcal Z/\Sigma$. The decomposition theorem for $\bar f$ gives $\bar f_*\IC(\mathcal Z/\Sigma)\cong\bigoplus_i{}^p\mathcal H^i[-i]$ with semisimple perverse cohomology sheaves. Pull back along $\rho$: we have $\rho^*\bar f_*=f_*\rho'^*$ and $\rho'^*\IC(\mathcal Z/\Sigma)=\IC(\mathcal Z)$, the functor $\rho^*$ commutes with perverse cohomology, and it maps a simple perverse sheaf $\IC(Z,L)$ to $\IC(\rho^{-1}Z,\rho^*L)$, which is semisimple: over $\Q$, the restriction of a semisimple representation of a group to a subgroup of finite index is semisimple. A complex pulled back from $\mathcal P_R/\Sigma$, and an isomorphism between two such, is $\Sigma$-equivariant. The isotypic components are canonical, so $\Sigma$ permutes them. If $\operatorname{End}(\IC(Z,L))=\Q$, the evaluation map $\IC(Z,L)\otimes\operatorname{Hom}(\IC(Z,L),{}^p\mathcal H^i)\to{}^p\mathcal H^i$ is an isomorphism onto the isotypic component of $\IC(Z,L)$, by Schur's lemma. (Over $\Q$ the endomorphism ring of a simple perverse sheaf can be larger than $\Q$, and then this form of the isotypic component fails.)
\end{proof}

The splitting into shifted perverse cohomology sheaves is not canonical; the lemma chooses one that is compatible with $\Sigma$. We apply it with $\Sigma=S_n$, and with smaller subgroups in the proof of Lemma~\ref{lem:stabiliser}; only the perverse cohomology sheaves, which do not depend on the choice, enter the statements below.

\begin{lemma}[supports and local systems]\label{lem:supports}
Let $\Sigma\subseteq S_n$, and let $P$ be a complex on $\mathcal P_R/\Sigma$ that is the sum of the shifts of its perverse cohomology sheaves, these being semisimple. Let $\IC(Z,L)$ be a simple summand of one of them, where $Z$ is closed and irreducible and $L$ is an irreducible local system on a dense open subset of $Z$. Let $\mathcal S$ be the stratum of $\mathcal P_R$ whose image contains a dense open subset of $Z$, and $\Sigma'$ the subgroup of $\Sigma$ preserving $\mathcal S$, so that this image is $\mathcal S/\Sigma'$. If the cohomology sheaves of $P$ on $\mathcal S/\Sigma'$ are unipotent local systems, then $Z=\overline\Omega$ for a connected component $\Omega$ of $\mathcal S/\Sigma'$, and $L$ is constant.
\end{lemma}

\begin{proof}
We may take $L$ to be defined on a dense open subset $Z^\circ$ of $Z$ that is smooth and contained in $\mathcal S/\Sigma'$. Let $\delta$ be the lowest degree in which the cohomology sheaves of this summand, shifted as in $P$, do not vanish. The cohomology sheaves of a direct summand of $P$ are direct summands of those of $P$, hence local systems on the smooth variety $\mathcal S/\Sigma'$. The one in degree $\delta$ restricts to $L$ on $Z^\circ$ and is supported on $Z$; so its support in $\mathcal S/\Sigma'$, which is open and closed since it is the support of a local system, is a union of connected components that is dense in $Z\cap(\mathcal S/\Sigma')$. This set is irreducible: it is a locally closed subset of the irreducible variety $Z$ containing the dense open subset $Z^\circ$, hence open in $Z$. So the support is one component $\Omega$, and $Z=\overline\Omega$. Moreover $L$ is irreducible and a direct summand of the restriction to $Z^\circ$ of the cohomology sheaf of $P$ in degree $\delta$, a unipotent local system on $\mathcal S/\Sigma'$; restrictions and direct summands of unipotent local systems are unipotent, and an irreducible unipotent local system is constant. So $L$ is constant.
\end{proof}

\emph{Equivariant structures.} The multiplicity spaces below carry actions of stabilisers, which depend on the equivariant structure chosen on the intersection complexes; we fix it as follows. Let $C$ be a connected component of a stratum and $\Sigma_C$ its stabiliser in $S_n$. The complex $\IC(\overline C)$ has a unique $\Sigma_C$-equivariant structure that restricts, on the smooth locus of $\overline C$, to the tautological structure of the constant sheaf, in which every $g\in\Sigma_C$ acts by the identity of $\Q$. Equivalently, for a subgroup $\Sigma\subseteq\Sigma_C$ with quotient map $\rho\colon\overline C\to\overline C/\Sigma$, it is the structure of $\IC(\overline C)=\rho^*\IC(\overline C/\Sigma)$ as a pull-back. On $\IC(\overline{\mathcal S_{c,A}})=\bigoplus_C\IC(\overline C)$ we take the structure, equivariant for the stabiliser $S_A\times S_{A^c}$ of $A$, that permutes the summands and restricts to this one on each of them. The spaces $\operatorname{Hom}(\IC(\overline C),{}^p\mathcal H^i(P))$ for an equivariant complex $P$ are always given the action of $\Sigma_C$ defined by this structure and that of $P$. With another choice the actions would be twisted by a character of the stabiliser.

\begin{lemma}[stabilisers]\label{lem:stabiliser}
Let $P$ be an $S_n$-equivariant complex on $\mathcal P_R$ that is, as an equivariant complex, the sum of the shifts of its perverse cohomology sheaves, with these semisimple, and such that for every stratum $\mathcal S_{c,A}$ and every $\Sigma\subseteq S_A$ the complex defined by $P$ on $\mathcal S_{c,A}/\Sigma$ has unipotent local systems as cohomology sheaves. Then:
\begin{enumerate}
\item every perverse cohomology sheaf of $P$ is $\bigoplus_C\IC(\overline C)\otimes M^i_C$, over the connected components $C$ of the strata, with $M^i_C=\operatorname{Hom}(\IC(\overline C),{}^p\mathcal H^i(P))$;
\item for $C\subseteq\mathcal S_{c,A}$ the stabiliser of $C$ in $S_n$ is $S_C\times S_{A^c}$ with $S_C\subseteq S_A$, and $S_C$ acts trivially on $M^i_C$.
\end{enumerate}
\end{lemma}

\begin{proof}
(1) By Lemma~\ref{lem:supports} for $\Sigma=1$, applied to every simple summand, these are the $\IC(\overline C)$ with constant coefficients; since $\overline C$ is irreducible, $\operatorname{End}(\IC(\overline C))=\Q$, and Lemma~\ref{lem:splitting} gives the stated form. For (2), the form of the stabiliser is Lemma~\ref{lem:strata}(1). Let $\rho\colon\mathcal P_R\to\mathcal P_R/S_C$ be the quotient map, and $\bar P$ the complex on $\mathcal P_R/S_C$ with $\rho^*\bar P=P$ as $S_C$-equivariant complexes. It is the sum of the shifts of its perverse cohomology sheaves, and these are semisimple: a perverse sheaf $Q$ on the quotient is a direct summand of $\rho_*\rho^*Q$, by the adjunction map $Q\to\rho_*\rho^*Q$ and the trace map divided by the degree, and the finite \'etale map $\rho$ maps $\IC(Z,L)$ to $\IC(\rho Z,\rho_*L)$, where $\rho_*L$ is semisimple because, over $\Q$, a representation induced from a semisimple representation of a subgroup of finite index is semisimple. The set $\Omega=C/S_C$ is a connected component of $\mathcal S_{c,A}/S_C$, with $\rho^{-1}(\Omega)=C$. A simple summand of ${}^p\mathcal H^i(\bar P)$ with support $\overline\Omega$ has a dense open subset of its support in $\mathcal S_{c,A}/S_C$, where the cohomology sheaves of $\bar P$ are unipotent local systems by hypothesis, since $S_C\subseteq S_A$. By Lemma~\ref{lem:supports} for $\Sigma=S_C$, with the stratum $\mathcal S=\mathcal S_{c,A}$ and $\Sigma'=S_C$, it is $\IC(\overline\Omega)$; and $\rho^*$ of a simple perverse sheaf with another support has no summand with support $\overline C$. So $\IC(\overline C)\otimes M^i_C$, with its $S_C$-equivariant structure, is $\rho^*$ of a sum of copies of $\IC(\overline\Omega)$, and $\rho^*\IC(\overline\Omega)$ is $\IC(\overline C)$ with the equivariant structure fixed before the lemma. Restricted to $C$, this says that the local system on $\Omega$ defined by the representation $M^i_C$ of the group $S_C$ of the connected covering $C\to \Omega$ is constant. So the representation is trivial.
\end{proof}

\begin{theorem}[cf.\ {\cite{AN23}} and Remark~\ref{rem:othershapes}]\label{thm:decomposition}
\begin{enumerate}
\item For $w\in S_n$ and $0\le R\le n$ there are finite-dimensional vector spaces $M^i_{c,A}(w)$ and an isomorphism of $S_n$-equivariant complexes
\[
  \Pi_{R*}\IC(\mathcal Y_w)\cong\bigoplus_{i\in\Z}\ \bigoplus_{(c,A)}\IC(\overline{\mathcal S_{c,A}})\otimes M^i_{c,A}(w)[-i],
\]
the sum being over the strata of $\mathcal P_R$. The group $S_n$ permutes the summands, and the stabiliser $S_A\times S_{A^c}$ of $A$ acts on $M^i_{c,A}(w)$ through $S_{A^c}$.
\item For a stratum $\mathcal S_{c,A}$ of $\mathcal P_{R+1}$ there are finite-dimensional vector spaces $B^i_{(c,A),(c',A')}$ and an isomorphism of $(S_A\times S_{A^c})$-equivariant complexes
\[
  p_{R*}\IC(\overline{\mathcal S_{c,A}})\cong\bigoplus_{i\in\Z}\ \bigoplus_{(c',A')}\IC(\overline{\mathcal S_{c',A'}})\otimes B^i_{(c,A),(c',A')}[-i],
\]
the sum being over the strata of $\mathcal P_R$ with $A'\subseteq A$. The stabiliser $S_{A'}\times S_{A\setminus A'}\times S_{A^c}$ of $A'$ acts on $B^i_{(c,A),(c',A')}$ through $S_{A\setminus A'}$.
\end{enumerate}
\end{theorem}

\begin{proof}
(1) Let $P=\Pi_{R*}\IC(\mathcal Y_w)$, a shift of $\Psi_R(\IC_w)$. By Lemma~\ref{lem:splitting} for $\Sigma=S_n$ and Theorem~\ref{thm:unipotent}, $P$ satisfies the hypotheses of Lemma~\ref{lem:stabiliser}. So every perverse cohomology sheaf of $P$ is $\bigoplus_C\IC(\overline C)\otimes M^i_C$, and the equivariant structure gives, for $g\in S_n$, isomorphisms $g\colon M^i_C\to M^i_{gC}$, compatible with composition. By Lemma~\ref{lem:strata}(1), $S_A$ permutes the components $C$ of $\mathcal S_{c,A}$ transitively, and $S_{A^c}$ preserves each of them. If $g,g'\in S_A$ both map $C$ to $C'$, then $g^{-1}g'$ lies in the stabiliser $S_C$ of $C$ in $S_A$, which acts trivially on $M^i_C$ by Lemma~\ref{lem:stabiliser}(2); so the isomorphism $M^i_C\to M^i_{C'}$ does not depend on the choice of $g$. These isomorphisms identify the spaces $M^i_C$, $C\subseteq\mathcal S_{c,A}$, with one space $M^i_{c,A}(w)$, and the sum over these $C$ becomes $\IC(\overline{\mathcal S_{c,A}})\otimes M^i_{c,A}(w)$. By construction $S_A$ acts trivially on $M^i_{c,A}(w)$. The group $S_{A^c}$ commutes with $S_A$ and maps each $C$ to itself, so its action on the spaces $M^i_C$ commutes with the identifications and defines an action on $M^i_{c,A}(w)$; hence the stabiliser $S_A\times S_{A^c}$ of $A$ acts through $S_{A^c}$. This is the statement.

(2) First let $A=[n]$, so $n=m$. By Corollary~\ref{cor:images}(3), $\IC(\overline{\mathcal S_c})$ is the summand of ${}^p\mathcal H^0(\Pi_{R+1*}\IC(\mathcal Y_c))$ with full support, an $S_m$-equivariant direct summand of $\Pi_{R+1*}\IC(\mathcal Y_c)$. So $p_{R*}\IC(\overline{\mathcal S_c})$ is an equivariant direct summand of $\Pi_{R*}\IC(\mathcal Y_c)$; it is the sum of the shifts of its perverse cohomology sheaves by Lemma~\ref{lem:splitting} for $f=p_R$, and these are equivariant direct summands of those of $\Pi_{R*}\IC(\mathcal Y_c)$. So its multiplicity spaces are subspaces of those of (1), stable under the stabilisers, and the statement follows from (1). In general let $\mathcal P^A_{R+1}$ and $\mathcal P^A_R$ be the varieties $\mathcal P_{R+1}$ and $\mathcal P_R$ of $V_A$, and $\mathcal U_A$ the set of pairs $(X',X'')$ of regular elements of the diagonal tori of $V_A$ and $V_{A^c}$ without common eigenvalue, so that $\mathcal U_A\cong T^{\mathrm{rs}}$. The closed subset of $\mathcal P_{R+1}$ where $F_{R+1}\subseteq V_A$ is the fibre product of $\mathcal P^A_{R+1}$ and $\mathcal U_A$ over the torus of $V_A$, and likewise for $R$. The projection $\kappa$ to $\mathcal P^A_{R+1}$ is smooth of relative dimension $n-m$, as an open subset of a product with the torus of $V_{A^c}$; it is equivariant for $S_A$, and $S_{A^c}$ acts along its fibres. The closure of $\mathcal S_{c,A}$ is the inverse image under $\kappa$ of the closure of the stratum $\mathcal S_c$ of $\mathcal P^A_{R+1}$, so $\IC(\overline{\mathcal S_{c,A}})=\kappa^*\IC(\overline{\mathcal S_c})[n-m]$, and the same holds for the strata of $\mathcal P_R$ with $A'\subseteq A$. By smooth base change $p_{R*}$ commutes with these pull-backs. So the decomposition for $A$ is the pull-back of that for $V_A$, with the same shift $[n-m]$ on both sides: the spaces $B^i_{(c,A),(c',A')}$ and their degrees are those of the case $n=m$, they do not depend on $n$, and $S_{A^c}$ acts trivially on them.
\end{proof}

We turn the multiplicity spaces into polynomials. For $c\in\mathcal G_{R,m}$ and $w\in S_n$, and for $c\in\mathcal G_{R+1,m}$ and $c'\in\mathcal G_{R,m'}$, put
\begin{align*}
  M_c(w)&=\sum_i\ch\bigl(M^i_{c,[m]}(w)\bigr)\,q^{(i+\ell(w)-\ell(c))/2}\in\Lambda_{n-m}[q],\\
  B_{c\to c'}&=\sum_i\ch\bigl(B^i_{(c,[m]),(c',[m'])}\bigr)\,q^{(i+\ell(c)-\ell(c'))/2}\in\Lambda_{m-m'}[q],
\end{align*}
where the symmetric groups are those of the letters $m+1,\dots,n$ and $m'+1,\dots,m$. By the end of the proof of Theorem~\ref{thm:decomposition}, $B_{c\to c'}$ does not depend on $n$. For $R=0$ the only stratum is $T^{\mathrm{rs}}$, with $c$ the element $\emptyset$ of $S_0$, and $M_\emptyset(w)=\mathrm{Ch}_w$ by Theorem~\ref{thm:lusztig}.

\begin{proposition}\label{prop:lefschetz}
\begin{enumerate}
\item The exponents of $q$ in $M_c(w)$ and $B_{c\to c'}$ are non-negative integers, and the coefficient of each power of $q$ is the characteristic of a representation.
\item For every $\mu$, the coefficient of $s_\mu$ in $M_c(w)$ is symmetric unimodal with centre $(\ell(w)-\ell(c))/2$, and that in $B_{c\to c'}$ is symmetric unimodal with centre $(\ell(c)-\ell(c'))/2$.
\item $M_{c'}(w)=\sum_cB_{c\to c'}\cdot M_c(w)$ for $c'\in\mathcal G_{R,m'}$, the sum being over $c\in\mathcal G_{R+1,m}$, $m'\le m\le n$, with the product of symmetric functions.
\item $M_c(c)=1$ for $c\in\mathcal G_{R,m}$ and $n=m$, and $M_c(w)\ne0$ whenever $n=m$ and $\Pi_R(\mathcal Y_w)=\overline{\mathcal S_c}$.
\end{enumerate}
\end{proposition}

\begin{proof}
We prove the parts in the order (4), (3), (1), (2). Part (4) uses only an argument on lowest cohomology sheaves, which is repeated in the proof of (1), and part (3) uses neither; part (1) uses (3) and (4), and part (2) uses (1).

(4) The first statement is Corollary~\ref{cor:images}(3). For the second, we first show that the support of $\Pi_{R*}\IC(\mathcal Y_w)$ is $\Pi_R(\mathcal Y_w)$. The lowest non-zero cohomology sheaf of $\IC(\mathcal Y_w)$ is the direct image $j_*\Q$ of the constant sheaf of the smooth locus under its inclusion $j$ (not derived), and $\Pi_R$ is proper; so the cohomology sheaf of $\Pi_{R*}\IC(\mathcal Y_w)$ in that degree is the direct image of $j_*\Q$, whose stalk at a point $x$ of $\Pi_R(\mathcal Y_w)$ is the space of sections of $j_*\Q$ over the fibre, and it contains the restriction of the section $1$, which is not zero. The supports of the simple summands are closed and irreducible, contained in $\Pi_R(\mathcal Y_w)=\overline{\mathcal S_c}$, and their union is $\overline{\mathcal S_c}$. The closure of a component of $\mathcal S_c$ is an irreducible component of $\overline{\mathcal S_c}$, so it is contained in, hence equal to, the support of some simple summand. By Theorem~\ref{thm:decomposition}(1) that summand contributes to $M_c(w)$, which is therefore not zero.

(3) Apply $p_{R*}$ to the decomposition of $\Pi_{R+1*}\IC(\mathcal Y_w)$ and use Theorem~\ref{thm:decomposition}(2). The multiplicity space of $\IC(\overline{\mathcal S_{c',[m']}})$ in degree $j$ becomes the sum of the $B^{i'}_{(c,A),(c',[m'])}\otimes M^i_{c,A}(w)$ over $i+i'=j$, $c$ and $A\supseteq[m']$. For fixed $c$ the group of the letters $m'+1,\dots,n$ permutes the sets $A$ transitively, and the stabiliser of $A=[m]$ acts on the first factor through the group of $m'+1,\dots,m$ and on the second through that of $m+1,\dots,n$. So the sum over $A$ is the induced representation, and its characteristic is the product.

(1) The coefficients are characteristics of representations by definition. Apply the direct image to $T^{\mathrm{rs}}$ to the decomposition of Theorem~\ref{thm:decomposition}(1). Let $Z$ be the closure of a component of $\mathcal S_{c,A}$, of dimension $n+\ell(c)$. The cohomology sheaves of $\IC(Z)$ vanish in the degrees below $-\dim Z$, and the one in degree $-\dim Z$ is the direct image $j_*\Q$ of the constant sheaf of the smooth locus of $Z$ under its inclusion $j$ (not derived; $Z$ need not be normal). So the cohomology sheaves of the direct image of $\IC(Z)$ to $T^{\mathrm{rs}}$ vanish below $-\dim Z$, and the one in degree $-\dim Z$ is the direct image of the sheaf $j_*\Q$, which is not zero because $j_*\Q$ has the section $1$. So if $M^i_{c,A}(w)\ne0$, then the cohomology sheaf of $\mathrm{pr}_*\IC(\mathcal Y_w)$ in degree $i-n-\ell(c)$ is not zero, as it contains the tensor product of this sheaf with $M^i_{c,A}(w)$, and by Theorem~\ref{thm:lusztig} the integer $i+\ell(w)-\ell(c)$ is even and non-negative. For $B_{c\to c'}$ use (3) and (4) with $n=m$ and $w=c$. The proof of (3) gives an isomorphism of graded representations between the multiplicity spaces, degree by degree in the perverse degree, before anything is known about the exponents; so no cancellation can occur between the term $B_{c\to c'}M_c(c)=B_{c\to c'}$ and the other terms, and the coefficients of $B_{c\to c'}$ are dominated by those of $M_{c'}(c)$.

(2) Let $\eta$ be the first Chern class of a $G$-equivariant ample line bundle on $\Fl$. It is relatively ample for $\Pi_R$, and invariant under $N(T)$. By the relative hard Lefschetz theorem, $\eta^i$ is an isomorphism from the perverse cohomology sheaf of $\Pi_{R*}\IC(\mathcal Y_w)$ in degree $-i$ to that in degree $i$, for $i\ge0$. So it induces isomorphisms $M^{-i}_{c,A}(w)\to M^i_{c,A}(w)$, and $\eta\colon M^i_{c,A}(w)\to M^{i+2}_{c,A}(w)$ is injective for $i<0$; these maps commute with $S_{A^c}$. The functor $\operatorname{Hom}(\IC(\overline{\mathcal S_{c,A}}),-)$ is exact on semisimple perverse sheaves, and taking isotypic components is exact for representations of the finite group $S_{A^c}$ over $\Q$, so the injectivity and the isomorphisms pass to the multiplicity of each irreducible representation, that is, to the coefficient of each $s_\mu$. With (1) this is the statement for $M_c(w)$. For $B_{c\to c'}$ the argument is the same, for the projective map $p_R$ and a relatively ample class on $\Fl_{R+1}$.
\end{proof}

Taking $R=0$ in (3) gives $\mathrm{Ch}_w=\sum_{m}[m]_q\,h_m\cdot M_{c_m}(w)$, $[m]_q=1+q+\dots+q^{m-1}$, since the closure of $\mathcal S_{c_m,A}$ is the family of the projective spaces of $V_A$, on whose cohomology $S_A$ acts trivially. This is Theorem~\ref{thm:decomposition}(1) for $R=1$, read through (3) for $R=0$; in that form it is due to Abreu and Nigro \cite[Cor.~1.9]{AN23}.

\subsection{Generators with few rows}\label{ssec:generators}
Recall from Section~\ref{ssec:cells} that $\mathrm{lis}(w)$ is the length of a longest increasing subsequence of the word of $w$.

\begin{proposition}\label{prop:generators}
For every $R\ge1$, $m\ge R$ and $c\in\mathcal G_{R,m}$ there is a $w_c\in S_m$ with $\mathrm{lis}(w_c)\le R$ and $\Pi_R(\mathcal Y_{w_c})=\overline{\mathcal S_c}$.
\end{proposition}

Let $(\sigma,k)$ be the data of $c$ (Definition~\ref{def:greedy}). Order the chains with $k_r\ge1$ by increasing $k_r$, and by increasing $r$ for equal $k_r$. Give them, in this order, consecutive intervals $[a_r,e_r]$ of length $k_r$ that fill $\{R+1,\dots,m\}$. Define $b_c$ and $w_c$ in $S_m$ as follows. If $k_r=0$, then $b_c(r)=w_c(r)=\sigma(r)$. If $k_r\ge1$, then
\[
\begin{aligned}
  b_c(r)&=a_r, & b_c(j)&=j+1\ \ (a_r\le j<e_r), & b_c(e_r)&=\sigma(r),\\
  w_c(r)&=e_r, & w_c(j)&=a_r+e_r-1-j\ \ (a_r\le j<e_r), & w_c(e_r)&=\sigma(r).
\end{aligned}
\]
So $b_c$ is $c$ with the beads renumbered chain by chain (Figure~\ref{fig:chains}), a conjugate of $c$ under $S_{(R)}$; and in $w_c$ the positions of the block $[a_r,e_r]$ carry the decreasing word $e_r-1,\dots,a_r,\sigma(r)$.

\begin{lemma}\label{lem:length}
$\ell(b_c)=\ell(c)$.
\end{lemma}

\begin{proof}
Let $\varpi$ be a numbering of the beads by $R+1,\dots,m$ that increases along each chain, and $c_\varpi$ the corresponding conjugate of $c$. We count the inversions of the word of $c_\varpi$, that is, the pairs of entries (position, value) in which the entry with the smaller position has the larger value. Let the chain of $r$ have beads $\beta_1<\dots<\beta_k$, and put $\beta_0=r$ and $s=\sigma(r)$. Its entries are $E_t=(\beta_t,\beta_{t+1})$ for $0\le t<k$, and $E_k=(\beta_k,s)$. Beads are greater than roots. So among the entries of one chain the inversions are the pairs $(E_t,E_k)$, $t<k$; and if $k=0$, then $E_0=(r,s)$ forms an inversion with an entry $(p,v)$ of another chain if and only if $(r-p)(s-v)<0$, which does not depend on $\varpi$ since $p$ and $v$ are compared with roots. Now let $r<r'$ be two roots with $k,k'\ge1$ beads, and let $\gamma_u$, $s'$, $E'_u$ be the data of $r'$. Then $(E_t,E'_u)$ is an inversion if and only if
\begin{align*}
  &\text{exactly one of }\beta_t<\gamma_u,\ \beta_{t+1}<\gamma_{u+1}\text{ holds} &&(t<k,\ u<k'),\\
  &\beta_t<\gamma_{k'} &&(t<k,\ u=k'),\\
  &\gamma_u<\beta_k &&(t=k,\ u<k'),\\
  &\text{exactly one of }\beta_k<\gamma_{k'},\ s<s'\text{ holds} &&(t=k,\ u=k').
\end{align*}
For the numbering by layers, $\beta_t<\gamma_u$ if and only if $t\le u$; the four lines give $0$, $\min(k,k'+1)$, $\min(k,k')$ and $[k\le k']+[s<s']$ modulo $2$. If the chain of $r$ is numbered before that of $r'$, then $\beta_t<\gamma_u$ unless $u=0<t$, and the lines give $k-1$, $k$, $1$ and $[s>s']$. If it is numbered after it, then $\beta_t<\gamma_u$ only for $t=0$, and the lines give $k'$, $1$, $k'$ and $[s<s']$. The first count is $2k+[s>s']$ if $k\le k'$ and $2k'+1+[s<s']$ if $k>k'$. So it agrees with the count for $b_c$, in which the chain of $r$ is numbered first exactly when $k\le k'$.
\end{proof}

\begin{lemma}\label{lem:saturation}
Let $s=s_i\in J$ and $w\in S_n$ with $sw>w>ws$; that is, the value $i$ stands to the left of the value $i+1$ in the word of $w$, and $w(i)>w(i+1)$. Then $\Pi_R(\mathcal Y_{sw})=\Pi_R(\mathcal Y_w)$.
\end{lemma}

\begin{proof}
Since $sw>w$, a pair $(F,F')$ lies in $\overline{O(sw)}$ if and only if $(F_1,F')\in\overline{O(w)}$ for some flag $F_1$ that differs from $F$ at most in the $i$-th space. Since $ws<w$, the set $\overline{O(w)}$ is stable under changing the $i$-th space of the second flag. Let $(X,F)\in\mathcal Y_{sw}$, and take $F_1$ as above for $F'=XF$. Then $XF_1$ differs from $XF$ at most in the $i$-th space, so $(F_1,XF_1)\in\overline{O(w)}$, and $\pi_RF_1=\pi_RF$ because $i>R$. So $\Pi_R(\mathcal Y_{sw})\subseteq\Pi_R(\mathcal Y_w)$, and the other inclusion holds because $w<sw$.
\end{proof}

\begin{lemma}\label{lem:rows}
$w_c$ is obtained from $b_c$ by steps $w\mapsto s_iw$ as in Lemma~\ref{lem:saturation}, and $\mathrm{lis}(w_c)\le R$.
\end{lemma}

\begin{proof}
\emph{Steps.} The blocks do not interact, so consider one chain, with root $r$ and block $[a,e]$, and use induction on $e-a$. The entries of $b_c$ in the positions $r,a,\dots,e$ are $a,a+1,\dots,e,\sigma(r)$. By induction, applied to the block $[a+1,e]$ with the position $a$ in the role of the root, steps of the required kind turn them into $a,e,e-1,\dots,a+1,\sigma(r)$. Now exchange the values $a$ and $a+1$, then $a+1$ and $a+2$, and so on up to $e-1$ and $e$. Before the exchange of $i$ and $i+1$ the value $i$ stands in position $r$, to the left of $i+1$, and the entries in the positions $a,\dots,e$ decrease, so those in the positions $i$, $i+1$ form a descent. The result is $e,e-1,\dots,a,\sigma(r)$.

\emph{Rows.} Let $t$ be the number of chains with $k_r\ge1$. The entries of $w_c$ with values at most $R$ are those in the $R-t$ positions $r$ with $k_r=0$ and those at the ends $e_r$ of the $t$ blocks. Call the other entries large. An increasing subsequence $I$ takes its large entries after its other entries. It has at most one large entry from each chain, where the entry in position $r$ is counted with the chain of $r$: the large entries of a block decrease, and the entry $e_r$ in position $r$ is greater than them and stands to their left. If $I$ contains no end of a block, it has at most $(R-t)+t$ entries. Otherwise let the last end in $I$ be that of the $i$-th block. Then $I$ has at most $R-t$ entries in positions $r$ with $k_r=0$, at most $i$ ends, and its large entries stand to the right of the $i$-th block, at most one in each of the $t-i$ later blocks.
\end{proof}

\begin{proof}[Proof of Proposition~\ref{prop:generators}]
By Lemma~\ref{lem:length} and Corollary~\ref{cor:images}(2), $\Pi_R(\mathcal Y_{b_c})=\overline{\mathcal S_c}$. By Lemmas~\ref{lem:saturation} and~\ref{lem:rows}, $\Pi_R(\mathcal Y_{w_c})=\Pi_R(\mathcal Y_{b_c})$ and $\mathrm{lis}(w_c)\le R$.
\end{proof}

\emph{An example with $R=3$.} Let $m=8$, $\sigma=231$ and $k=(2,1,2)$. Numbering the beads by layers gives the chains $1\to4\to7\to2$, $2\to5\to3$ and $3\to6\to8\to1$, so $c=45673821\in\mathcal G_{3,8}$, with $\ell(c)=17$ and $\mathrm{lis}(c)=5$. The chains are ordered by length, that of the root $2$ first, then those of the roots $1$ and $3$, and they receive the blocks $[4,4]$, $[5,6]$ and $[7,8]$. So the chains of $b_c$ are $2\to4\to3$, $1\to5\to6\to2$ and $3\to7\to8\to1$, that is, $b_c=54736281$, and $\ell(b_c)=17$ as in Lemma~\ref{lem:length}. The proof of Lemma~\ref{lem:rows} makes two steps: it exchanges the values $5$ and $6$ (the value $5$ stands in position $1$, to the left of $6$, and the positions $5,6$ carry the descent $6,2$), which gives $64735281$, and then the values $7$ and $8$ (the value $7$ stands in position $3$, and the positions $7,8$ carry the descent $8,1$), which gives $w_c=64835271$. Each block now carries a decreasing word: $3$ in position $4$, then $5,2$ in the positions $5,6$, then $7,1$ in the positions $7,8$. We have $\ell(w_c)=19$ and $\mathrm{lis}(w_c)=3$, a longest increasing subsequence being $4,5,7$. So $\Pi_3(\mathcal Y_{w_c})=\overline{\mathcal S_c}$, and by Lemma~\ref{lem:cells} only Schur functions with at most three rows occur in $\mathrm{Ch}_{w_c}$, whereas the bound for $c$ itself would be five rows.

\subsection{Steps into the fixed flags}\label{ssec:steps}
Let $\mathrm{id}_k\in\mathcal G_{k,k}$ be the identity of $S_k$. The stratum $\mathcal S_{\mathrm{id}_k,A}$ is the product of $T^{\mathrm{rs}}$ and the $k!$ flags of coordinate subspaces of $V_A$, and $M_{\mathrm{id}_k}(w)\in\Lambda_{n-k}[q]$ records the summands of $\Pi_{k*}\IC(\mathcal Y_w)$ supported on a fixed flag.

\begin{proposition}\label{prop:trivialsteps}
Let $k\ge0$ and $c\in\mathcal G_{k+1,m}$. Then $B_{c\to \mathrm{id}_k}=\beta_c(q)\,h_{m-k}$ for a polynomial $\beta_c\in\N[q]$ that is symmetric unimodal with centre $\ell(c)/2$. Moreover $\beta_{c_m}=[m]_q$, and for $m=k+1$, $\beta_c=1$ if $c=\mathrm{id}_{k+1}$ and $\beta_c=0$ otherwise.
\end{proposition}

\begin{proof}
The case $k=0$ was treated after Proposition~\ref{prop:lefschetz}. If $m=k+1$, then $p_k$ is injective on the closure of $\mathcal S_{c,A}$, where $F_{k+1}=V_A$; so the direct image of $\IC(\overline{\mathcal S_{c,A}})$ is the intersection complex of the image, which is supported on fixed flags only if $c=\mathrm{id}_{k+1}$.

Let $k\ge1$, and take $n=m$ and $w=w_c$ as in Proposition~\ref{prop:generators} for $R=k+1$. Applying the direct image to $T^{\mathrm{rs}}$ to the decomposition of $\Pi_{k*}\IC(\mathcal Y_w)$, the summands with $c=\mathrm{id}_k$ contribute the representations induced from $S_A\times S_{A^c}$ to $S_m$ of the tensor product of the regular representation of $S_A$ and $M^i_{\mathrm{id}_k,A}(w)$. So, at $q=1$, $\mathrm{Ch}_w-h_1^k\cdot M_{\mathrm{id}_k}(w)$ is the characteristic of a representation, and so is $M_{\mathrm{id}_k}(w)-B_{c\to \mathrm{id}_k}\,M_c(w)$ by Proposition~\ref{prop:lefschetz}(3), where $M_c(w)$ is a positive integer at $q=1$ by Proposition~\ref{prop:lefschetz}(4). Let $s_\mu$ occur in $B_{c\to \mathrm{id}_k}$ at $q=1$. Then $s_{(\mu,1^k)}$ occurs in $h_1^ks_\mu$, hence in $\mathrm{Ch}_w$ at $q=1$. By Lemma~\ref{lem:cells}, a Schur function $s_\nu$ that occurs in $\mathrm{Ch}_w$ has at most $\mathrm{lis}(w)$ parts. So $\ell(\mu)+k\le\mathrm{lis}(w_c)\le k+1$, and $\mu=(m-k)$. The coefficient of every $q^js_\mu$ in $B_{c\to\mathrm{id}_k}$ is a non-negative integer, by Proposition~\ref{prop:lefschetz}(1), so a Schur function that does not occur at $q=1$ does not occur in any degree, and $B_{c\to\mathrm{id}_k}$ is $h_{m-k}$ times a polynomial. The rest is Proposition~\ref{prop:lefschetz}(1),(2).
\end{proof}

\begin{theorem}[hook formula]\label{thm:hookformula}
Let $a\ge2$, $n=a+b$ and $w\in S_n$. For $c\in\mathcal G_{k+1,a+k}$ let $\varsigma_c(w)\in\N[q]$ be the multiplicity of the sign character of $S_{b-k}$ in $M_c(w)$. Then
\begin{equation}\label{eq:hookformula}
  \phi^{(a,1^b)}_q(\K w)=\sum_{k=0}^{b}\ \sum_{c\in\mathcal G_{k+1,a+k}}\beta_c(q)\,\varsigma_c(w)(q).
\end{equation}
In every term, $\beta_c$ is symmetric unimodal with centre $\ell(c)/2$ and $\varsigma_c(w)$ is symmetric unimodal with centre $(\ell(w)-\ell(c))/2$.
\end{theorem}

\begin{proof}
For a symmetric function $f$ let $[h_\lambda]f$ be the coefficient of $h_\lambda$. Then $[h_\lambda]\,\mathrm{Ch}_w=\phi^\lambda_q(\K w)$, because $\langle h_\lambda,m_\mu\rangle=\delta_{\lambda\mu}$, and $[h_{(1^j)}]f=\langle f,e_j\rangle$ is the multiplicity of the sign character. Put $\xi_k=[h_{(a,1^{b-k})}]M_{\mathrm{id}_k}(w)$ for $0\le k\le b$, so that $\xi_0=\phi^{(a,1^b)}_q(\K w)$. By Propositions~\ref{prop:lefschetz}(3) and~\ref{prop:trivialsteps},
\[
  M_{\mathrm{id}_k}(w)=\sum_{m>k}\ \sum_{c\in\mathcal G_{k+1,m}}\beta_c\,h_{m-k}\cdot M_c(w).
\]
A product $h_{m-k}h_\nu$ equals $h_{(a,1^{b-k})}$ if and only if $m-k=a$ and $\nu=(1^{b-k})$, or $m-k=1$ and $\nu=(a,1^{b-k-1})$; here $a\ge2$ is used. In the second case only $c=\mathrm{id}_{k+1}$ contributes, with $\beta_c=1$. Hence
\[
  \xi_k=\sum_{c\in\mathcal G_{k+1,a+k}}\beta_c\,\varsigma_c(w)+\xi_{k+1}\quad(k<b),\qquad \xi_b=\sum_{c\in\mathcal G_{b+1,n}}\beta_c\,\varsigma_c(w),
\]
and \eqref{eq:hookformula} follows. The last statement is Proposition~\ref{prop:trivialsteps} and Proposition~\ref{prop:lefschetz}(2) for $\mu=(1^{b-k})$.
\end{proof}

\begin{proof}[Second proof of Theorem~\ref{thm:main}, with unimodality]
For $a=1$ the value is $\eps(\K w)=\delta_{w,e}$. For $a\ge2$ every term of \eqref{eq:hookformula} is a product of two symmetric unimodal polynomials in $\N[q]$ whose centres add up to $\ell(w)/2$. So every term, and the sum, is in $\N[q]$ and symmetric unimodal with centre $\ell(w)/2$.
\end{proof}

\begin{remark}[Lefschetz strings]\label{rem:strings}
A polynomial in $\N[q]$ is symmetric unimodal with centre $t_0/2$ if and only if it is $\sum_{j\le t_0/2}a_jq^j[t_0-2j+1]_q$ with $a_j\in\N$. For $\beta_c$ and $\varsigma_c(w)$ the numbers $a_j$ are the dimensions of the primitive parts, for the Lefschetz operators of Proposition~\ref{prop:lefschetz}(2), of the multiplicity spaces. Since $q^i[r]_q\cdot q^j[s]_q=\sum_{t=0}^{\min(r,s)-1}q^{i+j+t}[r+s-1-2t]_q$, formula \eqref{eq:hookformula} expresses the successive differences of the coefficients of $\phi^{(a,1^b)}_q(\K w)$, up to the middle, as sums of products of such dimensions.
\end{remark}

\begin{exa}\label{exa:hookn3}
Let $n=3$ and $a=2$. Here $\mathcal G_{1,2}=\{21\}$ with $\beta_{21}=1+q$, and $\mathcal G_{2,3}=\{132,231,312,321\}$. For $R=2$ the map $\Pi_2$ is the identity of $\mathcal Y_w$, so $\varsigma_c(w)=1$ if $w=c$ and $0$ otherwise, for $c\in\mathcal G_{2,3}$. The fibres of $\overline{\mathcal S_{132}}$ are the pairs of an eigenline $F_1$ and a plane through it, so $p_1$ maps each component to a fixed line with fibre $\mathbb P^1$, and $\beta_{132}=1+q$. For $c=231$ the condition is $XF_1\subset F_2$, for $c=312$ it is $X^{-1}F_1\subset F_2$; in both cases $p_1$ is the blow-up of the plane $\mathbb P(V)$ in the three eigenlines, the direct image of the intersection complex is that of $\mathbb P(V)$ plus one copy of the constant sheaf on each eigenline, in degree $0$, and $\beta_c=q$. For $c=321$, $p_1$ is the projection of the flag variety to $\mathbb P(V)$ and $\beta_{321}=0$. Finally $\Pi_1(Y_w(X))$ is the union of the three coordinate lines of $\mathbb P(V)$ for $w=213$, with $M_{21}(213)=h_1$, and no summand of $\Pi_{1*}\IC(\mathcal Y_w)$ has these lines as support for $w\ne213$. So \eqref{eq:hookformula} has one term for each $w\ne123,321$ and gives the last row of the table of Example~\ref{exa:n3}:
\[
  \phi^{(2,1)}_q(\K{213})=\beta_{21}\cdot1,\qquad\phi^{(2,1)}_q(\K{132})=\beta_{132}=1+q,\qquad\phi^{(2,1)}_q(\K{231})=\phi^{(2,1)}_q(\K{312})=q .
\]
\end{exa}

\begin{exa}\label{exa:hookn4}
Let $n=4$ and $a=3$. The terms of \eqref{eq:hookformula} for the first three rows of the table of Example~\ref{exa:n4} are:
\begin{center}
\begin{tabular}{lcccccc}
\toprule
$w$ & $\ell(w)$ & $k$ & $c$ & $\beta_c$ & $\varsigma_c(w)$ & $\phi^{(3,1)}_q(\K w)$\\
\midrule
$3214$ & $3$ & $0$ & $231$ & $1+q+q^2$ & $1+q$ & $1+2q+2q^2+q^3$\\
\midrule
$3412$ & $4$ & $1$ & $3412$ & $q^2$ & $1$ & \\
 & & $1$ & $1342$ & $1+q+q^2$ & $q$ & $q+2q^2+q^3$\\
\midrule
$4231$ & $5$ & $0$ & $231$ & $1+q+q^2$ & $q+q^2$ & \\
 & & $1$ & $3241$ & $q^2$ & $1+q$ & $q+3q^2+3q^3+q^4$\\
\bottomrule
\end{tabular}
\end{center}
In each row the centres $\ell(c)/2$ and $(\ell(w)-\ell(c))/2$ of the two factors add up to $\ell(w)/2$. The functionals of Section~\ref{sec:pervertex} split the same values into four polynomials with different centres (Example~\ref{exa:n4}).
\end{exa}

\begin{remark}[computations]\label{rem:hookcomputations}
The accompanying script \texttt{hooks\_graded\_examples.py} checks Lemma~\ref{lem:greedy}(1) and the count of $\mathcal G_{R,m}$ for all $R$ and $m\le6$ by enumeration of $S_m$, and for $R\le5$ and $7\le m\le10$ on all permutations with the first property of Definition~\ref{def:greedy}; it checks Lemmas~\ref{lem:length} and~\ref{lem:rows} for $R\le5$ and $m\le10$ ($36{,}100$ elements $c$), and it asserts the numbers of Figure~\ref{fig:chains}, of the example with $R=3$ after Proposition~\ref{prop:generators} and of Example~\ref{exa:hookn3}. The factors $\beta_c$ and $\varsigma_c(w)$ of Examples~\ref{exa:hookn3} and~\ref{exa:hookn4} are computed and asserted by the second accompanying script, \texttt{hook\_formula\_check.py}, which finds the multiplicities $M_c(w)$ and $B_{c\to c'}$ from the traces of the stalks of $\Psi_R(\IC_w)$ on the strata, by the recursion in the proof of Proposition~\ref{prop:reduction}, and compares the resulting terms with hook values computed independently from the class polynomials. This computation assumes the structure given by Lemma~\ref{lem:strata}(2), Corollary~\ref{cor:images}(3) and Theorem~\ref{thm:decomposition}: the supports are the closures of the strata, with constant coefficients on which $S_A$ acts trivially. Given that structure, \eqref{eq:hookformula} is formal once the steps into the fixed flags are multiples of trivial characters. What the computation tests is Proposition~\ref{prop:trivialsteps}, the non-negativity, symmetry and unimodality of every factor, and that the peeling of the stalks leaves no remainder, which is a consistency check of the structure, not an independent proof of it. It does so for every $w$ with $3\le n\le7$ and $b\le2$, and with $n\le6$ and $b=3$; at $n=7$ ($b\le2$) and $n=6$ ($b\le3$) there are $27{,}433$ non-zero terms, all in $\N[q]$, symmetric about $q^{\ell(w)/2}$ and unimodal.
\end{remark}

\begin{remark}[related work and other shapes]\label{rem:othershapes}
Theorem~\ref{thm:decomposition} is, up to the form of the statement, a case of results of Abreu and Nigro \cite{AN23}, whose numbering we quote from the arXiv version. For every $J$ they define \emph{parabolic Lusztig varieties} $\mathcal Y_{z,J}\subseteq G\times G/P_J$, indexed by the $z\in S_n$ in whose word the letters $j$ and $j+1$ occur in this order for $s_j\in J$, and show that the direct image of $\IC(\mathcal Y_w)$ to $G\times G/P_J$ is the sum of the intersection complexes of the $\mathcal Y_{z,J}$ with coefficients in local systems induced by representations of the centraliser of $z$ in the group generated by $J_z=\bigcap_iz^iJz^{-i}$ \cite[Thm.~5.11]{AN23}. For our $J=\{s_{R+1},\dots,s_{n-1}\}$ the dictionary is as follows.
\begin{enumerate}
\item The index set: by the argument in the proof of Proposition~\ref{prop:he}(3), $z=c\oplus e$ with $c\in\mathcal G_{R,m}$, where $n-m$ is the number of fixed points at the end of the word of $z$, counted up to $n-R$; and $J_z=\{s_i:i>m\}$ when $n-m\ge2$ \cite[Lemmas~7.1, 7.3]{AN23}, so the group is $S_{n-m}$.
\item The varieties: the open part $\mathcal Y^\circ_{z,J}$ is the isomorphic image, under the forgetful map, of the set of the $(X,F_1\subset\dots\subset F_m)$ in relative position $z$ \cite[Prop.~3.13, Remarks~3.14, 3.15]{AN23}, that is, with $XF_m=F_m$ and the flag $(F_i)_{i\le m}$ of $F_m$ in position $c$ with its image. Over $T^{\mathrm{rs}}$ this is the union over $A$ of the sources of the isomorphisms of Lemma~\ref{lem:strata}(1). So $\mathcal Y_{z,J}$ meets $\mathcal P_R$ in the union over $A$ of the closures of the $\mathcal S_{c,A}$, which is the form in which \cite[Prop.~7.5]{AN23} describes $Y_{z,J}(X)$.
\item The local systems: the monodromy of \cite[Prop.~7.4]{AN23} is that of the covering which orders the eigenlines outside $F_m$. Over $T^{\mathrm{rs}}$ this covering is trivial, and a local system induced by a representation $\rho$ of $S_{n-m}$ becomes the constant sheaf on each $\mathcal S_{c,A}$ tensored with $\rho$, on which $S_{A^c}$ acts. With this, Theorem~\ref{thm:decomposition}(1) is \cite[Thm.~5.11]{AN23} restricted to $T^{\mathrm{rs}}$, the product in Proposition~\ref{prop:lefschetz}(3) for $R=0$ is \cite[Thm.~1.6, Prop.~7.6]{AN23}, and Theorem~\ref{thm:decomposition}(2) and Proposition~\ref{prop:lefschetz}(3) are \cite[Cor.~1.7]{AN23} for consecutive $R$; and Theorem~\ref{thm:decomposition}(1) for $R=1$, equivalently Proposition~\ref{prop:lefschetz}(3) for $R=0$, is \cite[Cor.~1.9]{AN23}.
\end{enumerate}
The proofs are different: \cite{AN23} classifies the simple summands by means of Lusztig's parabolic character sheaves \cite{Lus04} and a Galois covering of an open subset of $\mathcal Y^\circ_{z,J}$, whereas Section~\ref{ssec:decomposition} uses the trace property, the reduction of He and equivariance for the stabilisers. We have kept our proofs because the later arguments use the strata in the explicit form of Lemma~\ref{lem:strata}, Corollary~\ref{cor:images}, and the statement over $T^{\mathrm{rs}}$ with its $S_n$-equivariance; a reader who prefers to may take Theorem~\ref{thm:decomposition} from \cite{AN23} through the dictionary above. Relative hard Lefschetz for the multiplicities (Proposition~\ref{prop:lefschetz}(2)), on which the unimodality rests, is not stated in \cite{AN23}. Abreu and Nigro conjecture that for $w$ contained in no proper Young subgroup the local systems of the steps between consecutive $R$ are induced by permutation representations \cite[Conj.~1.8]{AN23}, and they note that for other $J$ the summands need not be $h$-positive \cite[Example~5.12]{AN23}. Proposition~\ref{prop:trivialsteps} says that the representations of the steps into the fixed flags are multiples of the trivial one, for every stratum. The functor $\Psi_R$ is the restriction to regular semisimple elements of the functor that defines Lusztig's parabolic character sheaves \cite{Lus04}, and Lemma~\ref{lem:trace} and Proposition~\ref{prop:reduction} are close to results of \cite{Lus04} and \cite{He}.

We have not found the generators of Proposition~\ref{prop:generators}, Proposition~\ref{prop:trivialsteps} or the formula \eqref{eq:hookformula} in the literature. For a shape $\lambda$ that is not a hook, iterating Proposition~\ref{prop:lefschetz}(3) gives
\[
  \phi^\lambda_q(\K w)=\sum[h_\lambda]\bigl(B_{c_1\to\emptyset}\cdot B_{c_2\to c_1}\cdots B_{c_R\to c_{R-1}}\cdot M_{c_R}(w)\bigr)
\]
for every $R$, the sum being over the sequences of elements $c_i\in\mathcal G_{i,m_i}$. Hooks are special because only the steps into the fixed flags matter for them, and these are multiples of trivial characters. The other $B_{c\to c'}$ are not all of this kind, so the argument does not extend to other shapes as it stands.
\end{remark}

\begin{corollary}[chromatic quasisymmetric functions]\label{cor:chromatic}
Let $G$ be the incomparability graph of a natural unit interval order on $[n]$, with edge set $E$, and $X_G(\mathbf x,q)$ its chromatic quasisymmetric function \cite{SW16}. For every hook $(a,1^b)$ of size $n$, the coefficient of $e_{(a,1^b)}$ in $X_G(\mathbf x,q)$ is in $\N[q]$, symmetric and unimodal with centre $\#E/2$.
\end{corollary}

\begin{proof}
Let $w$ be the codominant permutation of the Hessenberg function of $G$. Then $\ell(w)=\#E$ and $X_G(\mathbf x,q)=\omega\,\mathrm{Ch}_w$ \cite{CHSS}, \cite[Cor.~3.6]{AN24}, so the coefficient of $e_\lambda$ in $X_G$ is that of $h_\lambda$ in $\mathrm{Ch}_w$, which is $\phi^\lambda_q(\K w)$. Apply Theorem~\ref{thm:main}.
\end{proof}

Shareshian and Wachs conjecture this for every partition \cite{SW16}. For hooks a combinatorial description of the coefficients, hence the positivity, is given in \cite[Section~4.4]{Hwa}, and the unimodality is proved for some classes of graphs and shapes in \cite{CH}. At $q=1$, the $e$-positivity of $X_G$ for every partition, the Stanley--Stembridge conjecture, has been proved by Hikita \cite{Hik} and by Griffin, Mellit, Romero, Weigl and Wen \cite{GMRWW}. These results concern codominant permutations. By \cite[Cor.~7.5]{CHSS} the chromatic quasisymmetric function of the corresponding unit interval order is also $\omega\,\mathrm{Ch}_w$ for every $w$ that avoids the patterns $3412$ and $4231$, so for these $w$ the positivity part of Theorem~\ref{thm:main} follows from the description of the hook coefficients in \cite{Hwa}. That description is a sum of powers of $q$ over a set of combinatorial objects, and we do not know how to read unimodality from it. What Theorem~\ref{thm:main} adds is the positivity for the other $w$ and the unimodality for every $w$.

\part{The two proofs compared}\label{part:third}

\section{Relative traces and the end vertices}\label{sec:observations}

The first proof (Part~\ref{part:first}) uses one geometric input, the positivity of Theorem~\ref{thm:gbb}; the rest is the Hecke algebra: modules induced from sign characters, the recursion of Lemma~\ref{lem:recursion} and Newton's identity. It proves more than positivity of the character: every functional $\Phi^{(a)}_i$ is non-negative on the Kazhdan--Lusztig basis, a graded form of Stembridge's per-vertex functions. Its mechanism does not refer to the shape until Stembridge's formula is used. It gives no unimodality for a general hook: the values $\Phi^{(a)}_i(\K u)$ are not symmetric about a common centre (Remark~\ref{rem:unimodal}). The shape $(n)$ is an exception: there the positivity theorem itself gives unimodality, by a reduction of the rank (Section~\ref{ssec:onerow}).

The second proof (Part~\ref{part:second}) uses Lusztig's theory of character sheaves, the decomposition of the direct images, the results of He and the relative hard Lefschetz theorem. It gives unimodality, because every term of \eqref{eq:hookformula} is symmetric and unimodal about $\ell(w)/2$. It uses the shape in an essential way: only the steps into the fixed flags contribute to hooks, and these are multiples of trivial characters (Proposition~\ref{prop:trivialsteps}).

The two proofs meet at the end vertices. The following theorem identifies $\Phi^{(a)}_1$ and $\Phi^{(a)}_n$ with the multiplicities $M_{c_a}(w)$ of Section~\ref{ssec:decomposition}, the pieces of Abreu and Nigro \cite[Cor.~1.9]{AN23}, and explains why the positivity of the single functionals does not give unimodality of their sum: the piece $M_{c_a}(w)$ is centred at $(\ell(w)-a+1)/2$, and only the factor $[a]_q$ with which it enters the second proof moves the centre to $\ell(w)/2$. For the shape $(n)$ the two decompositions coincide at every vertex (Section~\ref{ssec:onerow}). For the permutations with a smooth Schubert variety the functionals of the first proof at every vertex, and with them the sign multiplicities of the pieces $M_{c_a}(w)$, count acyclic orientations of a graph with a given sink and marked sources (Section~\ref{ssec:smooth}). The first proof separates the vertices and the second the supports; the orientations describe the first decomposition, and of the second only the term of the pieces $M_{c_a}(w)$.

\subsection*{The end vertices and the Abreu--Nigro pieces}
Let $\theta$ be the automorphism of $H_n$ with $\theta(T_{s_i})=T_{s_{n-i}}$, so that $\theta(T_x)=T_{w_0xw_0}$ and $\theta(\K w)=\K{w_0ww_0}$. For $m\le n$ and $d\in S_{n-m}$ let $c_m\oplus d\in S_n$ act as $c_m=23\cdots m1$ on $[m]$ and as $d$, shifted, on $m+1,\dots,n$.

\begin{theorem}\label{thm:endvertex}
Let $1\le a\le n$ and $w\in S_n$.
\begin{enumerate}
\item $\Phi^{(a)}_1(\K w)=\langle M_{c_a}(w),e_{n-a}\rangle$, the graded multiplicity of the sign character of $S_{n-a}$ in $M_{c_a}(w)$.
\item $\Phi^{(a)}_n(h)=q^{a-1}\,\Phi^{(a)}_1(\theta(h))$ for every $h\in H_n$. In particular
\[
  \Phi^{(a)}_n(\K w)=q^{a-1}\langle M_{c_a}(w_0ww_0),e_{n-a}\rangle.
\]
\end{enumerate}
\end{theorem}

\begin{corollary}\label{cor:endunimodal}
For every $w\in S_n$, $\Phi^{(a)}_1(\K w)$ and $\Phi^{(a)}_n(\K w)$ are symmetric and unimodal, with centres $(\ell(w)-a+1)/2$ and $(\ell(w)+a-1)/2$.
\end{corollary}

\begin{proof}
By Proposition~\ref{prop:lefschetz}(2) the coefficient of $s_{(1^{n-a})}$ in $M_{c_a}(w)$ is symmetric and unimodal with centre $(\ell(w)-\ell(c_a))/2$, and $\ell(c_a)=a-1$. Apply Theorem~\ref{thm:endvertex}, and note $\ell(w_0ww_0)=\ell(w)$.
\end{proof}

So the functionals at the two end vertices are unimodal; open problem~1 below asks the same for the interior vertices. For $n=3$, $a=2$ (Example~\ref{exa:n3}) the theorem gives $\Phi^{(2)}_1(\K{213})=1$ and $\Phi^{(2)}_3(\K{132})=q$, the only non-zero values at the end vertices; in Example~\ref{exa:hookn3}, $M_{21}(213)=h_1$.

The proof compares two functionals of the same kind. For a set $I$ of simple reflections let $H_I$ be the subalgebra generated by the $T_s$, $s\in I$. A linear map $\tau$ from $H_n$ to a $\Z[q^{\pm1/2}]$-module is an \emph{$I$-relative trace} if $\tau(T_sh)=\tau(hT_s)$ for all $s\in I$ and $h\in H_n$. We use the same name for $\Z[q]$-linear maps defined on the $\Z[q]$-form $\bigoplus_w\Z[q]\,T_w$ of $H_n$, and for linear maps on its specialisation at an integer $q=Q\ge2$; in these two cases the target is assumed to have no $q$-torsion, respectively no $Q$-torsion, as it has in all our uses (the targets are $\Z[q]$, $\Lambda[q]$ and $\Z$). Such a map extends uniquely to a linear map after $q$, respectively $Q$, is inverted, the extension is again an $I$-relative trace, and the elements $T_y$ are then invertible; we use this extension without comment when an inverse $T_y^{-1}$ appears. For $v\in[n]$ let $J_v$ be the set of the $s_i$ with $v\notin\{i,i+1\}$, the simple reflections of the group $S_{v-1}\times S_1\times S_{n-v}$ of the permutations that fix $v$ and preserve $[v-1]$. Put $J=J_1=\{s_2,\dots,s_{n-1}\}$ and $J'=J_n=\theta(J)=\{s_1,\dots,s_{n-2}\}$.

\begin{lemma}\label{lem:reldetermined}
A $J$-relative trace $\tau$ is determined by the values $\tau(T_{c_m\oplus d})$, $1\le m\le n$, $d\in S_{n-m}$: every $\tau(T_v)$ is a $\Z[q]$-linear combination of them with coefficients that do not depend on $\tau$. The same holds for $J'$-relative traces and the elements $\theta(c_m\oplus d)$.
\end{lemma}

\begin{proof}
This is the argument of Proposition~\ref{prop:reduction} at the level of the Hecke algebra, with $R=1$, so that $S_{(1)}$ is generated by $J$ and $\mathcal G_{1,m}=\{c_m\}$. Let $u'=yuy^{-1}$ be a step of Proposition~\ref{prop:he}(2) with $\ell(yu)=\ell(y)+\ell(u)$. Then $T_yT_u=T_{u'}T_y$, and since $T_y\in H_J$, $\tau(T_{u'})=\tau(T_yT_uT_y^{-1})=\tau(T_uT_y^{-1}T_y)=\tau(T_u)$; the other case is the same. For a step $u\mapsto sus$ of Proposition~\ref{prop:he}(1), the same argument gives $\tau(T_{sus})=\tau(T_u)$ if $\ell(sus)=\ell(u)$, and if $\ell(sus)=\ell(u)-2$ then $T_u=T_sT_{sus}T_s$, so $\tau(T_u)=\tau(T_{sus}T_s^2)=(q-1)\tau(T_{su})+q\,\tau(T_{sus})$, with $\ell(su),\ell(sus)<\ell(u)$. By induction on the length, $\tau(T_v)$ is a combination of values at elements of minimal length in their orbits, and by Proposition~\ref{prop:he}(2),(3) each of these equals $\tau(T_{c_m\oplus d_\alpha})$ for the base element of its orbit. For $J'$ apply $\theta$, which preserves lengths and maps $J$ to $J'$.
\end{proof}

\begin{lemma}\label{lem:Phirelative}
For every $v\in[n]$ and $1\le a\le n$, $\Phi^{(a)}_v$ is a $J_v$-relative trace. In particular $\Phi^{(a)}_1$ is a $J$-relative trace and $\Phi^{(a)}_n$ is a $J'$-relative trace.
\end{lemma}

\begin{proof}
For $a=1$, $\Phi^{(1)}_v=\eps$ is a trace. Let $a\ge2$ and $k=a-1$. By Definition~\ref{def:Phi}, $\Phi^{(a)}_v(h)=(-1)^{k}\tr_{N_k}(hS_v)$, where $S_vb'_x=b'_{(v,x_1,\dots,x_{k-1})}$ if $v$ does not occur in $x$, and $S_vb'_x=0$ otherwise. Since $\tr(T_shS_v)=\tr(hS_vT_s)$, it suffices to show that $S_v$ commutes with $T_s$ for $s=s_i\in J_v$. Write $sx$ for the sequence $x$ with the values $i$ and $i+1$ exchanged. If neither value occurs in $x$, then $sd_x=d_xs'$ with $s'$ a simple reflection of $S_{(k)}$, and $T_sb'_x=-b'_x$. Otherwise $sd_x=d_{sx}$, and $\ell(sd_x)>\ell(d_x)$ if and only if $i$ stands to the left of $i+1$ in $d_x$; so
\[
  T_sb'_x=-b'_{sx}\quad\text{if }\ell(sd_x)>\ell(d_x),\qquad T_sb'_x=(q-1)\,b'_x-q\,b'_{sx}\quad\text{if }\ell(sd_x)<\ell(d_x).
\]
If $v$ occurs in $x$ it occurs in $sx$, because $v\notin\{i,i+1\}$, and $S_vT_sb'_x=0=T_sS_vb'_x$. Let $v$ not occur in $x$, and $y=(v,x_1,\dots,x_{k-1})$, so that $S_vb'_x=b'_y$ and, when $i$ or $i+1$ occurs in $x$, $S_vb'_{sx}=b'_{sy}$.

\emph{Neither $i$ nor $i+1$ is among $x_1,\dots,x_{k-1}$.} Then neither occurs in $y$, so $T_sS_vb'_x=-b'_y$, and $sy=y$. If neither is $x_k$, then $S_vT_sb'_x=-b'_y$. If one of them is $x_k$, then $S_vT_sb'_x$ is $-b'_y$ in the first case of the display and $(q-1)b'_y-q\,b'_y=-b'_y$ in the second.

\emph{One of them is among $x_1,\dots,x_{k-1}$.} Then $i$ stands to the left of $i+1$ in $d_y$ if and only if it does in $d_x$: this is clear if both are among $x_1,\dots,x_{k-1}$, and otherwise the one among $x_1,\dots,x_{k-1}$ stands to the left of the other in both $d_x$ and $d_y$, since the other is $x_k$ or does not occur in $x$. So the same case of the display applies to $b'_x$ and to $b'_y$, and applying $S_v$ to the formula for $T_sb'_x$ gives the formula for $T_sb'_y$.
\end{proof}

\begin{lemma}\label{lem:Phibase}
For $1\le m\le n$ and $d\in S_{n-m}$,
\[
  \Phi^{(a)}_1(T_{c_m\oplus d})=[m\ge a]\,(-1)^{m-a+\ell(d)},\qquad\Phi^{(a)}_n(T_{\theta(c_m\oplus d)})=q^{a-1}\,[m\ge a]\,(-1)^{m-a+\ell(d)}.
\]
\end{lemma}

\begin{proof}
For $a=1$ both sides are $\eps(T_{c_m\oplus d})=(-1)^{m-1+\ell(d)}$. Let $a\ge2$ and use Lemma~\ref{lem:recursion} with $\rho=e$. At $v=1$: since $\delta_1=e$ and $c_m\oplus d=\delta_2\,(1\oplus(c_{m-1}\oplus d))$ with lengths adding (for $m\ge2$), $\iota(T_{c_m\oplus d})_{c,1}=[c=2]\,T_{c_{m-1}\oplus d}$, and $c=2$ gives $v'=1$, $\rho'=e$. So $\Phi^{(a)}_1(T_{c_m\oplus d})=\Phi^{(a-1)}_1(T_{c_{m-1}\oplus d})$, computed in $H_{n-1}$. For $m=1$ the only non-zero entry is in the row $c=1$ of the anchor, which Lemma~\ref{lem:recursion} excludes, so the value is $0$. Induction on $a$ gives the first formula. At $v=n$: let $y=\theta(c_m\oplus d)$. For $m=1$, $y$ fixes $n$, so $T_yT_{\delta_n}=T_{\delta_n}T_{1\oplus y'}$ with $y'\in S_{n-1}$ the restriction of $y$; the only non-zero entry of the column $n$ of $\iota(T_y)$ is in the row $n$ of the anchor, and the value is $0$. For $m\ge2$, $y(n)=n-1$ and $y=s_{n-1}(y''\oplus1)$ with $y''=\theta(c_{m-1}\oplus d)\in S_{n-1}$, where $\theta$ is that of $S_{n-1}$, and $\ell(y)=\ell(y'')+1$. Then $T_{y''\oplus1}T_{\delta_n}=T_{\delta_n}T_{1\oplus y''}$; and $s_{n-1}\delta_n=\delta_{n-1}$ is shorter than $\delta_n$, so $T_{s_{n-1}}T_{\delta_n}=(q-1)T_{\delta_n}+qT_{\delta_{n-1}}$. Hence the column $v=n$ of $\iota(T_y)$ has the entries $(q-1)T_{y''}$ in the row $n$ of the anchor, which is excluded, and $q\,T_{y''}$ in the row $n-1$, which gives $v'=n-1$, $\rho'=e$. So $\Phi^{(a)}_n(T_y)=q\,\Phi^{(a-1)}_{n-1}(T_{\theta(c_{m-1}\oplus d)})$, and the second formula follows by induction as before.
\end{proof}

\begin{proposition}\label{prop:piecesbase}
For $0\le i\le n-1$ there is a $J$-relative trace $\rho_i\colon H_n\to\Lambda_i[q^{\pm1/2}]$ with $\rho_{n-a}(\K w)=M_{c_a}(w)$ for all $w$, and
\[
  \rho_{n-a}(T_{c_m\oplus d})=(-1)^{m-a}\,e_{m-a}\cdot\ch(T_d)\qquad(1\le m\le n,\ d\in S_{n-m}),
\]
where $\ch(T_d)=\sum_{\nu\vdash n-m}\chi^\nu_q(T_d)\,s_\nu$ and $e_{m-a}=0$ for $m<a$.
\end{proposition}

The proof counts points over finite fields. Let $Q$ be a power of a prime $p$, take $G$, $\Fl$ and the Hecke algebra over $\overline\F_Q$ as in the geometric proof of Theorem~\ref{thm:gbb}, so that $H_n$ at $q=Q$ acts on the functions on $\Fl(\F_Q)$ by $(T_vf)(F)=\sum_{\pos(F,F')=v}f(F')$. For $X\in G(\F_Q)$ regular semisimple, Frobenius permutes the eigenlines of $X$, and the \emph{type} of $X$ is the corresponding permutation $\sigma\in S_n$ (up to conjugacy); the \emph{support} of a line $\ell$ is the set $A$ of eigenlines on which it has a non-zero component, a $\sigma$-stable set. Put
\[
  N_v(X,\ell)=\#\{F\in\Fl(\F_Q):F_1=\ell,\ \pos(F,XF)=v\}.
\]

\begin{lemma}\label{lem:counts}
Let $X\in G(\F_Q)$ be regular semisimple of type $\sigma$ and $\ell$ a rational line of support $A$.
\begin{enumerate}
\item The linear map $\nu_{X,\ell}\colon H_n|_{q=Q}\to\Z$, $T_v\mapsto N_v(X,\ell)$, is a $J$-relative trace.
\item $\nu_{X,\ell}(T_{c_m\oplus d})=[\,|A|=m\,]\cdot\ch(T_d)(\sigma|_{A^c})$, where $\ch(T_d)(\tau)=\sum_\nu\chi^\nu_Q(T_d)\chi^\nu(\tau)$.
\end{enumerate}
\end{lemma}

\begin{proof}
(1) Let $G(\F_Q)$ act on the functions on $\Fl(\F_Q)$ by $(gf)(F)=f(g^{-1}F)$, and let $E_\ell$ be the projection onto the functions supported on the flags with $F_1=\ell$. Then $(X\,T_vE_\ell f)(F)$ is the sum of the $f(F')$ over the $F'$ with $F'_1=\ell$ and $\pos(X^{-1}F,F')=v$, so $\tr(X\circ T_v\circ E_\ell)=\#\{F:F_1=\ell,\ \pos(X^{-1}F,F)=v\}=N_v(X,\ell)$, as $\pos(X^{-1}F,F)=\pos(F,XF)$. For $s=s_k$, $k\ge2$, $T_s$ changes only $F_k$, so it commutes with $E_\ell$, and it commutes with $X$ because $\pos$ is $G$-invariant. Hence $\tr(XT_shE_\ell)=\tr(XhE_\ell T_s)=\tr(XhT_sE_\ell)$; this is the function-level form of Lemma~\ref{lem:trace}.

(2) Let $v=c_m\oplus d$. It lies in the parabolic subgroup of the blocks $[m]$ and $[m+1,n]$, so $\pos(F,XF)=v$ forces $XF_m=F_m$, that is, $F_m=V_S$ is a sum of $m$ eigenlines, rational, so $S$ is $\sigma$-stable; and then $v$ is the pair of relative positions of the flag $(F_i)_{i\le m}$ of $V_S$ with its image, $c_m$, and of the induced flag of $V/V_S\cong V_{S^c}$ with its image, $d$. The condition $\pos=c_m$ says $\dim(F_i\cap XF_j)=\#\{k\le j:c_m(k)\le i\}$; for $j<m$ it gives $XF_j\subseteq F_{j+1}$ and $\dim(F_j\cap XF_j)=j-1$, so by induction $F_j=\langle\ell,X\ell,\dots,X^{j-1}\ell\rangle$. So $F_m$ is the cyclic span of $\ell$, which is $V_A$: hence $S=A$, $|A|=m$, and the first flag is determined by $\ell$; conversely the cyclic flag of a line of support $A$, $|A|=m$, is in position $c_m$: the vectors $u,Xu,\dots,X^{m-1}u$, $u\in\ell$, are linearly independent (a Vandermonde determinant in the $m$ distinct eigenvalues of $A$), so $\dim F_j=j$, $XF_j\subseteq F_{j+1}$ and $\ell\not\subseteq XF_j$ for $j<m$. So $N_v(X,\ell)=[\,|A|=m\,]\cdot\#\{F''\in\Fl(V_{A^c})(\F_Q):\pos(F'',XF'')=d\}$, and this count is $\ch(T_d)(\sigma|_{A^c})$. Indeed, as in (1) it is the trace of $X\circ T_d$ on the functions on the rational flags of $V_{A^c}$, a space which is the sum over $\nu$ of the $E_\nu\otimes U_\nu$ as a module for the Hecke algebra at $q=Q$ and the finite general linear group, where $E_\nu$ has the character $\chi^\nu_Q$ and $U_\nu$ is the unipotent representation attached to $\nu$; and the character of $U_\nu$ at a regular semisimple element of type $\tau$ is $\chi^\nu(\tau)$, by the character formula of Deligne and Lusztig \cite{DL}. Compare \cite[Prop.~2.5]{AN23}.
\end{proof}

\begin{proof}[Proof of Proposition~\ref{prop:piecesbase}]
Let $(\widetilde P_{u,v})$ be the inverse of the unitriangular matrix $(P_{u,v})$ and define $\rho_{n-a}(T_v)=\sum_{u\le v}\widetilde P_{u,v}M_{c_a}(u)$, so that $\rho_{n-a}$ is $\Z[q]$-linear with values in $\Lambda_{n-a}[q]$ (Proposition~\ref{prop:lefschetz}(1)) and $\rho_{n-a}(\K w)=M_{c_a}(w)$. Both the relative trace property and the base values are identities between polynomials in $q$, so it suffices to prove them at $q=Q$ for all large powers $Q$ of all large primes $p$. For $Q$ large, every $\sigma\in S_n$ is the type of a regular semisimple $X\in G(\F_Q)$ (take distinct irreducible polynomials of the degrees of the cycles of $\sigma$), and every non-empty $\sigma$-stable set is the support of a rational line (take a rational vector with a non-zero component in each of the corresponding rational summands of $V$).

\emph{Reduction to finite fields.} The varieties $T^{\mathrm{rs}}\times\Fl$, $\mathcal Y_w$ and $\mathcal P_1$, the map $\Pi_1$, the closures of the strata and the action of $S_n$ are defined over $\Z$. We use the comparison theorem \cite[6.1.9--6.1.10]{BBD} for the finitely many complexes $\IC(\mathcal Y_w)$, $\Pi_{1*}\IC(\mathcal Y_w)$, its perverse cohomology sheaves and the $\IC(\overline{\mathcal S_{c_m,A}})$, and the finitely many morphisms between them given by the elements of $S_n$: for all but finitely many $p$ these objects over $\overline\F_p$ correspond to those over $\mathbb C$ under an equivalence that commutes with direct images, perverse truncations and intermediate extensions. The equivalence is not between the full derived categories: it is between the categories of complexes that are constructible for a fixed finite stratification with prescribed local systems on the strata, chosen fine enough to contain the objects just listed; here the stratifications are those by the relative position $\pos(F,XF)$ on $\mathcal Y_w$ and by the strata $\mathcal S_{c_m,A}$ on $\mathcal P_1$, with constant local systems. The multiplicity space of $\IC(\overline{\mathcal S_{c_m,A}})$ in a perverse cohomology sheaf ${}^p\mathcal H^i$ is $\mathrm{Hom}(\IC(\overline{\mathcal S_{c_m,A}}),{}^p\mathcal H^i)$, so that Frobenius and the stabilisers act on it by functoriality, and these actions commute. So for $p$ large every perverse cohomology sheaf of $\Pi_{1*}\IC(\mathcal Y_w)$ over $\overline\F_p$ is the sum of the $\IC(\overline{\mathcal S_{c_m,A}})\otimes M^i_{c_m,A}(w)$, with multiplicity spaces of the same dimensions and with the same actions of the stabilisers as in Theorem~\ref{thm:decomposition}(1) for $R=1$: since the correspondence is an equivalence of categories, it identifies the spaces of homomorphisms, compatibly with composition with the morphisms given by the elements of $S_n$, so the multiplicity spaces correspond as representations of the stabilisers, not only in dimension. Only this decomposition of the perverse cohomology sheaves is used, with the Frobenius maps that it induces on the multiplicity spaces; no splitting of the complex compatible with Frobenius is needed, because the trace of Frobenius on a stalk of a complex is the alternating sum of its traces on the stalks of the perverse cohomology sheaves.

\emph{Stalks.} The strata are $\mathcal S_{c_m,A}$, with closure $T^{\mathrm{rs}}\times\mathbb P(V_A)$, which is smooth, so $\IC(\overline{\mathcal S_{c_m,A}})$ is a shifted constant sheaf. Let $\sigma\in S_n$, acting by permutation matrices, and $F_\sigma=\sigma\circ F$, the Frobenius of the form of $T^{\mathrm{rs}}\times\Fl$ twisted by $\sigma$. A point $(t,F)$ fixed by $F_\sigma$ corresponds, after conjugating by $g\in G(\overline\F_Q)$ with $g^{-1}F(g)=\sigma$ (Lang), to a rational $X=gtg^{-1}$ of type $\sigma$ and a rational flag. Take the trace of $F_\sigma$ on the stalk of $\Pi_{1*}\IC(\mathcal Y_w)$ at a fixed point $(t,\ell)$, with $\ell$ of support $A$, in two ways. Since $\IC(\mathcal Y_w)$ is smooth-locally the intersection complex of a Schubert variety, the Grothendieck trace formula gives, up to the sign $(-1)^{n+\ell(w)}$ of the normalisation, $\sum_vP_{v,w}(Q)N_v(X,\ell)=\nu_{X,\ell}(\K w)$ (the stalk trace of $\IC_w$ on $O(v)$ is $P_{v,w}(Q)$ \cite{KL80}, also for $F_\sigma$, since $\IC_w$ is $G$-equivariant and $\sigma\in G(\F_Q)$). On the other side, $F_\sigma$ maps the summand of $A'$ to that of $\sigma(A')$, the stalk of the summand of $A'$ at $(t,\ell)$ is non-zero only if $A\subseteq A'$, and on $M^i_{c_m,A'}(w)$ with $\sigma(A')=A'$ the endomorphism $F_\sigma$ acts as $\sigma|_{A'^c}\circ\varphi$, where $\varphi$ is the Frobenius of the Weil structure (Theorem~\ref{thm:decomposition}(1): $S_{A'}$ acts trivially), and $\varphi$ commutes with $S_{A'^c}$. The stalk of $\IC(\overline{\mathcal S_{c_m,A'}})[-i]$ is in degree $i-n-\ell(c_m)$. So, after division by the common sign $(-1)^{n+\ell(w)}$, the summand of $A'$ in degree $i$ contributes $(-1)^{i+\ell(w)-\ell(c_m)}$ times the trace of $F_\sigma$ on $M^i_{c_m,A'}(w)$, $m=|A'|$, to $\nu_{X,\ell}(\K w)$.

\emph{Frobenius on the multiplicity spaces.} First let $\sigma=e$ and $Q>n$, so that $t$ and $\ell$ are rational. The left side $\nu_{t,\ell}(\K w)$ is a polynomial in $Q$ with integer coefficients that does not depend on $Q$: by Lemma~\ref{lem:counts}(1) and Lemma~\ref{lem:reldetermined} it is a combination, with coefficients in $\Z[q]$ independent of $Q$, of the values of Lemma~\ref{lem:counts}(2), which are polynomials in $Q$. Möbius inversion over the sets $A'\supseteq A$ then shows that for each $A'$ the alternating trace of $\varphi^r$ on $\bigoplus_iM^i_{c_m,A'}(w)$ is a polynomial in $Q^r$ independent of $r$. The perverse cohomology sheaves of $\Pi_{1*}\IC(\mathcal Y_w)$ are pure \cite[5.4.4]{BBD}, so $M^i_{c_m,A'}(w)$ is pure of weight $i+\ell(w)-\ell(c_m)$, as in the proof of Proposition~\ref{prop:lefschetz}(1). By Lemma~\ref{lem:rigid} with $t_0=\ell(c_m)-\ell(w)$, $\varphi=Q^{(i+\ell(w)-\ell(c_m))/2}(1+N)$ on $M^i_{c_m,A'}(w)$ with $N$ nilpotent, the exponent being an integer; so the signs above are $+1$ on the non-zero spaces. The map $N$ commutes with $S_{A'^c}$, so $\sigma N$ is nilpotent on each eigenspace of $\sigma$ and has trace $0$. Hence for every $\sigma$ the trace of $F_\sigma$ on this space is $Q^{(i+\ell(w)-\ell(c_m))/2}$ times the character of $\sigma|_{A'^c}$, and, with $B=A'^c$,
\begin{equation}\label{eq:stalkformula}
  \nu_{X,\ell}(\K w)=\sum_{B\subseteq A^c\ \sigma\text{-stable}}M_{c_{n-|B|}}(w)\big|_{q=Q}(\sigma|_B).
\end{equation}

\emph{Conclusion.} By \eqref{eq:stalkformula}, $\nu_{X,\ell}$ depends only on $\sigma$ and $A$ on the basis $\K w$, hence on $H_n$; write $\nu_{\sigma,A}$. For a $\sigma$-stable $C\ne[n]$ put $r_{\sigma,C}=\sum_{B\subseteq C}(-1)^{\gamma(C\setminus B)}\nu_{\sigma,[n]\setminus B}$, the sum over $\sigma$-stable $B$, with $\gamma$ the number of cycles of $\sigma$. By Möbius inversion on the Boolean lattice of $\sigma$-stable sets, \eqref{eq:stalkformula} gives $r_{\sigma,C}(\K w)=M_{c_{n-|C|}}(w)|_{q=Q}(\sigma|_C)$, so $r_{\sigma,C}(h)=\rho_{|C|}(h)|_{q=Q}(\sigma|_C)$ for all $h$. Each $r_{\sigma,C}$ is a $J$-relative trace by Lemma~\ref{lem:counts}(1), and every $\tau\in S_{n-a}$ is $\sigma|_C$ for $\sigma=e_{[a]}\times\tau$ and $C=[a+1,n]$; so $\rho_{n-a}$ is a $J$-relative trace at $q=Q$. By Lemma~\ref{lem:counts}(2), $r_{\sigma,C}(T_{c_m\oplus d})=\sum_{B}(-1)^{\gamma(C\setminus B)}\ch(T_d)(\sigma|_B)$ over the $\sigma$-stable $B\subseteq C$ with $|B|=n-m$. Since $(-1)^k\,e_k$ takes the value $(-1)^{\gamma(\tau)}$ at $\tau\in S_k$, this is $\bigl((-1)^{|C|-n+m}e_{|C|-n+m}\cdot\ch(T_d)\bigr)(\sigma|_C)$, which for $|C|=n-a$ is the value of $(-1)^{m-a}e_{m-a}\cdot\ch(T_d)$ at $\sigma|_C$.
\end{proof}

\begin{proof}[Proof of Theorem~\ref{thm:endvertex}]
(1) The map $h\mapsto\langle\rho_{n-a}(h),e_{n-a}\rangle$ is a $J$-relative trace by Proposition~\ref{prop:piecesbase}. At $T_{c_m\oplus d}$ its value is $(-1)^{m-a}\langle e_{m-a}\,\ch(T_d),e_{n-a}\rangle=(-1)^{m-a}\langle\ch(T_d),e_{n-m}\rangle=(-1)^{m-a}\eps(T_d)$, since $e_{m-a}^\perp e_{n-a}=e_{n-m}$ and the coefficient of $s_{(1^{n-m})}$ in $\ch(T_d)$ is the value of the sign character; this is $[m\ge a](-1)^{m-a+\ell(d)}$. By Lemmas~\ref{lem:Phirelative} and~\ref{lem:Phibase}, $\Phi^{(a)}_1$ is a $J$-relative trace with the same values, so the two agree on $H_n$ by Lemma~\ref{lem:reldetermined}. Evaluate at $\K w$.
(2) Both sides are $J'$-relative traces (Lemma~\ref{lem:Phirelative}, and $\theta(J')=J$), and by Lemma~\ref{lem:Phibase} they agree at the elements $\theta(c_m\oplus d)$. Apply Lemma~\ref{lem:reldetermined} for $J'$, and then (1) at $w_0ww_0$.
\end{proof}

\begin{corollary}\label{cor:residual}
Let $2\le a\le n$ and $w\in S_n$. Then
\[
  \phi^{(a,1^{n-a})}_q(\K w)-[a]_q\,\Phi^{(a)}_1(\K w)\qquad\text{and}\qquad\phi^{(a,1^{n-a})}_q(\K w)-[a]_{q^{-1}}\,\Phi^{(a)}_n(\K w)
\]
are in $\N[q]$, symmetric and unimodal with centre $\ell(w)/2$. In particular $[a]_q\Phi^{(a)}_1(\K w)\le\phi^{(a,1^{n-a})}_q(\K w)$ coefficientwise.
\end{corollary}

\begin{proof}
The term $k=0$ of \eqref{eq:hookformula} is $\beta_{c_a}\varsigma_{c_a}(w)=[a]_q\,\Phi^{(a)}_1(\K w)$, by Theorem~\ref{thm:endvertex}(1) and $B_{c_a\to\emptyset}=[a]_qh_a$. So the first difference is the sum of the terms with $k\ge1$, each of which is in $\N[q]$ and symmetric unimodal with centre $\ell(w)/2$. For the second apply this to $w_0ww_0$: the character $\phi^{(a,1^{n-a})}_q$ is invariant under $\theta$, and $[a]_q\Phi^{(a)}_1(\K{w_0ww_0})=[a]_q\,q^{1-a}\,\Phi^{(a)}_n(\K w)$ by Theorem~\ref{thm:endvertex}(2).
\end{proof}

The three elements of Examples~\ref{exa:n4} and~\ref{exa:hookn4} show the three possibilities for $a=3$. At $w=3214$ the first difference is $0$: the term $[3]_q\,\Phi^{(3)}_1(\K w)=(1+q+q^2)(1+q)$ is the whole value. At $w=3412$, $\Phi^{(3)}_1(\K w)=0$ and the whole value $q+2q^2+q^3$ is the difference. At $w=4231$ both occur: $[3]_q\,\Phi^{(3)}_1(\K w)=(1+q+q^2)(q+q^2)$, and the difference is $q^2+q^3$.

\begin{remark}[the pieces in the Hecke algebra]\label{rem:piecesalgebra}
Proposition~\ref{prop:piecesbase} and Lemma~\ref{lem:reldetermined} determine the multiplicities $M_{c_a}(w)$, the pieces of Abreu and Nigro, inside the Hecke algebra, as symmetric functions and not only their sign multiplicities. The proof of Lemma~\ref{lem:reldetermined} is an algorithm that writes every $J$-relative trace at $T_v$ as $\sum_{m,d}A_{v;m,d}(q)\,\tau(T_{c_m\oplus d})$ with $A_{v;m,d}$ independent of $\tau$; the coefficients are in $\N[q-1]$, because a step that lowers the length uses $q-1$ and $q=1+(q-1)$. Then
\[
  M_{c_a}(w)=\sum_{v\le w}P_{v,w}(q)\sum_{m\ge a}\sum_{d\in S_{n-m}}A_{v;m,d}(q)\,(-1)^{m-a}\,e_{m-a}\cdot\ch(T_d).
\]
No intersection cohomology has to be computed.
\end{remark}

\begin{remark}[interior vertices]\label{rem:interior}
By Lemma~\ref{lem:Phirelative}, $\Phi^{(a)}_v$ is for every $v$ a relative trace for $S_{v-1}\times S_1\times S_{n-v}$, which contains the group $S_{(v)}$ of Part~\ref{part:second} for $R=v$. For $1<v<n\le5$ a computation shows more: for every $a$ and every $w\in S_n$,
\[
  \Phi^{(a)}_v(\K w)=\sum_{m\ge a}\ \sum_{c\in\mathcal G_{v,m}}\alpha^{(a)}_{v,c}(q)\,\langle M_c(w),e_{n-m}\rangle,
\]
where $M_c(w)$ is the multiplicity of Theorem~\ref{thm:decomposition} for $R=v$ and the coefficients $\alpha^{(a)}_{v,c}\in\N[q]$ depend on $v$, $a$ and $c$ only, not on $w$ or on $n$ (the last for $v=2$, where $n=3,4,5$ occur, and for $v=3$, where $n=4,5$ occur; for $v=4$ only $n=5$ occurs). So only the sign multiplicities enter, as at the end vertices. The coefficients are listed in the file \texttt{interior\_vertex\_coefficients.json} that accompanies the script \texttt{hooks\_graded\_examples.py}, which asserts the identity in every case; there are $32$ non-zero coefficients for $v=2$, $105$ for $v=3$ and $204$ for $v=4$, where all $1\le a\le5$ and all $m\le5$ are counted (for $a=1$ the only one is that of $c=\mathrm{id}_v$, since $\Phi^{(1)}_v=\eps$). The coefficients are determined by these identities: for each $v$ and $a$, the linear system for the coefficients of $q^s$, $s<13$, in the $\alpha^{(a)}_{v,c}$, given by the identities for all $w\in S_n$ and all $n\le5$, has only one solution, also without the condition that they be non-negative. Uniqueness is checked by an exact rank computation modulo a prime (full column rank modulo $p$ implies full column rank over $\Q$), and it is claimed among coefficients of degree less than $13$, which exceeds the largest degree $\ell(w_0)=10$ of the values for $n\le5$. The simplest case is $a=2$, $v=2$, where for $3\le n\le5$ and every $w\in S_n$
\[
  \Phi^{(2)}_2(\K w)=q\,\langle M_{21}(w),e_{n-2}\rangle+\langle M_{132}(w)+q\,M_{231}(w)+q\,M_{312}(w),\,e_{n-3}\rangle,
\]
with $21\in\mathcal G_{2,2}$ and $132,231,312\in\mathcal G_{2,3}$. So $\Phi^{(a)}_v$ is not a coefficient of a single multiplicity, and the terms have different centres: by Proposition~\ref{prop:lefschetz}(2) they are $(\ell(w)+1)/2$ for the first term, $(\ell(w)-1)/2$ for the second and $\ell(w)/2$ for the third and fourth. The centres lie in an interval of length $1$, and this is enough for unimodality: a sum of symmetric unimodal polynomials in $\N[q]$ whose centres lie in an interval $[r,s]$ with $s-r\le1$ is unimodal. Indeed the difference of consecutive coefficients $f_{j+1}-f_j$ of a summand with centre $c$ is $\ge0$ for $j+\frac12\le c$ and $\le0$ for $j+\frac12\ge c$; so the differences of the sum are $\ge0$ for $j+\frac12\le r$ and $\le0$ for $j+\frac12\ge s$, and at most one $j$ has $r<j+\frac12<s$, the centres being half-integers. The same argument would apply to any formula of this kind whose terms have centres within $1$ of each other. The formulas above for the other $v$ and $a$ are not all of this kind: a coefficient $\alpha^{(a)}_{v,c}$ can have several terms and need not be palindromic, for example $\alpha^{(4)}_{3,34251}=2q^3+q^4$, so that the centres of the terms $q^s\langle M_c(w),e_{n-m}\rangle$ are spread over a longer interval.
\end{remark}

\section{One row}\label{ssec:onerow}

For the shape $(n)$, where $\phi^{(n)}_q$ is the trace with characteristic $m_{(n)}=p_n$, the two proofs give the same decomposition: the functional at the vertex $v$ is the term $q^{v-1}$ of the factor $[n]_q=\beta_{c_n}$.

\begin{proposition}[one row]\label{prop:onerow}
Let $n\ge1$.
\begin{enumerate}
\item For $1\le v<n$ and every $h\in H_n$, $\Phi^{(n)}_{v+1}(T_{s_v}h)=q\,\Phi^{(n)}_v(h\,T_{s_v})$.
\item For every $v\in[n]$, $\Phi^{(n)}_v=q^{v-1}\,\Phi^{(n)}_1$ and $[n]_q\,\Phi^{(n)}_1=\phi^{(n)}_q$. In particular every $\Phi^{(n)}_v$ is a trace of $H_n$.
\end{enumerate}
Consequently, for every $w\in S_n$, $\phi^{(n)}_q(\K w)$ is divisible by $[n]_q$ in $\N[q]$, and $\Phi^{(n)}_v(\K w)$ is symmetric and unimodal with centre $(\ell(w)-n+1)/2+v-1$ for every $v$.
\end{proposition}

\begin{proof}
For $k=n-1$ the group $S_{(n-1)}$ is trivial, so $N_{n-1}$ is the left regular module of $H_n$, with $b_x=T_{d_x}$, where $d_x\in S_n$ is the permutation whose first $n-1$ values are the sequence $x$. Let $\gamma=c_n=23\cdots n1$, so that $(d\gamma)(j)=d(j+1)$ for $j<n$ and $(d\gamma)(n)=d(1)$. In Definition~\ref{def:Phi} with $b=n$ and $\rho=e$, the sequence $(v,c_1,\dots,c_{n-2})$ belongs to the permutation $d$ with values $v,c_1,\dots,c_{n-1}$, and the sequence $(c_1,\dots,c_{n-1})$ to $d\gamma$. Since $\sgn(d\gamma)=(-1)^{n-1}\sgn(d)$, the signs cancel and
\begin{equation}\label{eq:onerow}
  \Phi^{(n)}_v(h)=\sum_{d(1)=v}\bigl[T_{d\gamma}\bigr]\bigl(h\,T_d\bigr),
\end{equation}
where $[T_y](A)$ is the coefficient of $T_y$ in $A$.

(1) Let $d(1)=v$ and $d^+=s_vd$, so that $d^+(1)=v+1$; the map $d\mapsto d^+$ is a bijection onto the permutations with first value $v+1$. In $d$ the value $v$ stands before $v+1$, so $T_{d^+}=T_{s_v}T_d$. In $d\gamma$ the value $v$ stands in the last position, after $v+1$, so $y_0=d^+\gamma=s_v(d\gamma)$ is shorter than $d\gamma$. Let $A=\sum_ya_yT_y$. The products $T_{s_v}T_y$ that involve $T_{y_0}$ are those with $y=y_0$ or $y=s_vy_0$; but $T_{s_v}T_{y_0}=T_{s_vy_0}$, and $T_{s_v}T_{d\gamma}=(q-1)T_{d\gamma}+q\,T_{y_0}$. Hence $[T_{y_0}](T_{s_v}A)=q\,[T_{d\gamma}](A)$. With $A=h\,T_{s_v}T_d$ this is $[T_{d^+\gamma}](T_{s_v}h\,T_{d^+})=q\,[T_{d\gamma}](h\,T_{s_v}T_d)$, and summing over $d$ gives (1) by \eqref{eq:onerow}.

(2) For $n=1$ there is nothing to prove. Let $n\ge2$ and $\tau=\phi^{(n)}_q=\sum_\lambda a_\lambda\chi^\lambda_q$, so that $\sum_\lambda a_\lambda s_\lambda=p_n$. We first show that $\tau$ vanishes on $P=H_m\otimes H_{n-m}$ for $1\le m<n$. Over $\Q(q^{1/2})$ both $P$ and $H_n$ are split semisimple, so by Frobenius reciprocity the multiplicity of $\chi^\mu_q\otimes\chi^\nu_q$ in the restriction of $\chi^\lambda_q$ to $P$ is the multiplicity of $\chi^\lambda_q$ in the character induced from $\chi^\mu_q\otimes\chi^\nu_q$, which is the Littlewood--Richardson coefficient $\langle s_\lambda,s_\mu s_\nu\rangle$ (Lemma~\ref{lem:induced}). Hence the coefficient of $\chi^\mu_q\otimes\chi^\nu_q$ in the restriction of $\tau$ is $\sum_\lambda a_\lambda\langle s_\lambda,s_\mu s_\nu\rangle=\langle p_n,s_\mu s_\nu\rangle$, and this is $0$: the product $s_\mu s_\nu$ of two symmetric functions of positive degree is a combination of the $p_\kappa$ with at least two parts, which are orthogonal to $p_n$. In particular $\tau(T_{c_m\oplus d})=0$ for $m<n$ and $d\in S_{n-m}$, because $T_{c_m\oplus d}=T_{c_m}\otimes T_d\in P$.

By Lemma~\ref{lem:Phibase} with $a=n$, $\Phi^{(n)}_1(T_{c_m\oplus d})$ is $0$ for $m<n$ and $1$ for $m=n$. So the $J$-relative traces $\tau$ and $\tau(T_{c_n})\,\Phi^{(n)}_1$ (Lemma~\ref{lem:Phirelative}) agree on the elements $T_{c_m\oplus d}$, and by Lemma~\ref{lem:reldetermined} they are equal. Since $\tau\ne0$, $\tau(T_{c_n})\ne0$, and $\Phi^{(n)}_1=\tau(T_{c_n})^{-1}\tau$ is a trace. If $\Phi^{(n)}_v$ is a trace, then by (1) $\Phi^{(n)}_{v+1}(T_{s_v}h)=q\,\Phi^{(n)}_v(T_{s_v}h)$ for every $h$; since $T_{s_v}$ is invertible, $\Phi^{(n)}_{v+1}=q\,\Phi^{(n)}_v$, which is again a trace. So $\Phi^{(n)}_v=q^{v-1}\Phi^{(n)}_1$ for every $v$, and by Theorem~\ref{thm:pervertex}(3), $\phi^{(n)}_q=\sum_vq^{v-1}\Phi^{(n)}_1=[n]_q\,\Phi^{(n)}_1$; in particular $\phi^{(n)}_q(T_{c_n})=[n]_q$.

For the last statement, $\Phi^{(n)}_1(\K w)\in\N[q]$ by Theorem~\ref{thm:pervertex}(2), and it is symmetric and unimodal with centre $(\ell(w)-n+1)/2$ by Corollary~\ref{cor:endunimodal}.
\end{proof}

The proof of the identities in (1) and (2) stays within the Hecke algebra: it uses Lemmas~\ref{lem:reldetermined}--\ref{lem:Phibase}, which rest on the reduction of He (Proposition~\ref{prop:he}), and the graded Stembridge identity, but neither the direct images of Part~\ref{part:second} nor Proposition~\ref{prop:piecesbase}. With Theorem~\ref{thm:pervertex}(2) it shows, by the first proof alone, that $\phi^{(n)}_q(\K w)/[n]_q\in\N[q]$; the quotient is symmetric because $\phi^{(n)}_q(\K w)$ and $[n]_q$ are. In Proposition~\ref{prop:onerow} only the unimodality uses the second proof; Corollary~\ref{cor:onerowalg} below proves it without the second proof. From that side the same identity can be read off the hook formula: for $a=n$ and $b=0$, \eqref{eq:hookformula} has the single term $\beta_{c_n}\varsigma_{c_n}(w)$, which is $[n]_q\,\Phi^{(n)}_1(\K w)$ as in the proof of Corollary~\ref{cor:residual}. So for one row the problem of the interior vertices (Section~\ref{ssec:open}) does not arise. For $a<n$ the functionals at different vertices are not proportional: for $w=3214$ and $a=3$ they are $1+q$, $q+q^2$, $q^2+q^3$ and $0$ (Example~\ref{exa:n4}).

\begin{exa}\label{exa:onerow}
Let $a=n$ and let $w_0$ be the longest element. Here \eqref{eq:onerow} can be evaluated directly: $\K{w_0}=\sum_xT_x$ and $\K{w_0}T_d=q^{\ell(d)}\K{w_0}$, so
\[
  \Phi^{(n)}_v(\K{w_0})=\sum_{d(1)=v}q^{\ell(d)}=q^{v-1}\,[n-1]_q!\,,\qquad\phi^{(n)}_q(\K{w_0})=\sum_{v=1}^nq^{v-1}\,[n-1]_q!=[n]_q\cdot[n-1]_q!\,,
\]
where $[r]_q!=[1]_q[2]_q\cdots[r]_q$; in \eqref{eq:hookformula} the factors are $\beta_{c_n}=[n]_q$ and $\varsigma_{c_n}(w_0)=[n-1]_q!$. The values at the $n$ vertices are symmetric and unimodal with the centres $(n-1)(n-2)/4+v-1$, which fill an interval of length $n-1$, and their sum has the centre $\ell(w_0)/2=n(n-1)/4$. For $n=5$ they are $q^{v-1}(1+3q+5q^2+6q^3+5q^4+3q^5+q^6)$, with centres $3,4,5,6,7$. So the distance between the centres of the single functionals and the centre of their sum is not bounded: the first proof cannot give unimodality by a comparison of centres, and the second obtains it because the vertices are collected into the one factor $[n]_q$. A singular element with the same structure is $w=34152$ in $S_5$, with $\ell(w)=5$: there $\Phi^{(5)}_v(\K w)=q^{v-1}(1+q)$ and $\phi^{(5)}_q(\K w)=[5]_q\,(1+q)=1+2q+2q^2+2q^3+2q^4+q^5$.
\end{exa}

\subsection*{Unimodality for one row within the Hecke algebra}
We now prove the unimodality of $\Phi^{(n)}_1(\K w)$ without Part~\ref{part:second}. The only input that is not elementary is the positivity of Theorem~\ref{thm:levi}, for the expansion of $\K w$ itself. Write
\[
  \lambda_n=\Phi^{(n)}_1=\phi^{(n)}_q/[n]_q ,
\]
a trace of $H_n$ by Proposition~\ref{prop:onerow}(2); $\lambda_1$ is the identity of $H_1=A$. Let $n\ge2$ and $s=s_{n-1}$. In the rest of this section $S_{n-1}\subset S_n$ is the group of the permutations that fix $n$, and $H_{n-1}\subset H_n$ is its Hecke algebra, the algebra $H_{J'}$ of Section~\ref{sec:observations}, with $T_{y\oplus1}=T_y$. Every $w\in S_n\setminus S_{n-1}$ has a unique factorisation
\begin{equation}\label{eq:xsy}
  w=x\,s\,y,\qquad x\in S_{n-1},\quad y=s_{n-2}s_{n-3}\cdots s_k,\qquad\ell(w)=\ell(x)+1+\ell(y),
\end{equation}
where $k$ is the position of the value $n$ in $w$ (and $y=e$ if $k=n-1$): the elements $s\,y=s_{n-1}\cdots s_k$ are the minimal representatives of the non-trivial cosets $S_{n-1}z$. Define $A$-linear maps $\mathrm{pr},\partial\colon H_n\to H_{n-1}$ by
\[
  \mathrm{pr}(T_w)=T_w,\ \ \partial(T_w)=0\quad(w\in S_{n-1}),\qquad\mathrm{pr}(T_w)=0,\ \ \partial(T_w)=T_xT_y\quad(w=x\,s\,y\text{ as in \eqref{eq:xsy}}).
\]

\begin{lemma}\label{lem:reductionmaps}
Let $n\ge2$.
\begin{enumerate}
\item $\partial(a\,T_s\,b)=ab$ for all $a,b\in H_{n-1}$, and $\mathrm{pr}$ and $\partial$ are homomorphisms of $H_{n-1}$-bimodules.
\item For every $h\in H_n$, $\partial(\overline h)=q^{-1}\,\overline{\partial(h)}$ and $\mathrm{pr}(\overline h)=\overline{\mathrm{pr}(h)}+(q^{-1}-1)\,\overline{\partial(h)}$.
\item $\lambda_n=\lambda_{n-1}\circ\partial$.
\end{enumerate}
\end{lemma}

\begin{proof}
(1) Let $x,y'\in S_{n-1}$, and write $y'=u\,y$ with $u$ in the group generated by $s_1,\dots,s_{n-3}$, $y=s_{n-2}\cdots s_k$ and $\ell(y')=\ell(u)+\ell(y)$. Since $T_s$ commutes with $T_u$, $T_xT_sT_{y'}=(T_xT_u)\,T_sT_y$, and $T_xT_u$ is a combination of elements $T_{x'}$, $x'\in S_{n-1}$. For each of them $x'sy$ is a factorisation \eqref{eq:xsy}, so $T_{x'}T_sT_y=T_{x'sy}$ and $\partial(T_{x'}T_sT_y)=T_{x'}T_y$. Hence $\partial(T_xT_sT_{y'})=T_xT_uT_y=T_xT_{y'}$, and by linearity $\partial(aT_sb)=ab$. The same computation shows that $H_{n-1}T_sH_{n-1}$ is the span of the $T_w$ with $w\notin S_{n-1}$. So $H_n=H_{n-1}\oplus H_{n-1}T_sH_{n-1}$ as a bimodule, $\mathrm{pr}$ is the projection to the first summand, and $\partial$ is zero on the first summand and $aT_sb\mapsto ab$ on the second; both are bimodule maps.

(2) Both sides of each identity are additive and semilinear in $h$, so it suffices to take $h\in H_{n-1}$ or $h=aT_sb$ with $a,b\in H_{n-1}$. The bar involution preserves $H_{n-1}$, so for $h\in H_{n-1}$ both identities are clear. For $h=aT_sb$, $\overline{T_s}=T_s^{-1}=q^{-1}T_s+(q^{-1}-1)$ gives $\overline h=q^{-1}\,\overline a\,T_s\,\overline b+(q^{-1}-1)\,\overline a\,\overline b$, so $\partial(\overline h)=q^{-1}\,\overline{ab}$ and $\mathrm{pr}(\overline h)=(q^{-1}-1)\,\overline{ab}$, while $\partial(h)=ab$ and $\mathrm{pr}(h)=0$.

(3) By (1), $\lambda_{n-1}(\partial(T_th))=\lambda_{n-1}(T_t\,\partial(h))=\lambda_{n-1}(\partial(h)\,T_t)=\lambda_{n-1}(\partial(hT_t))$ for $t\in J'$, so $\lambda_{n-1}\circ\partial$ is a $J'$-relative trace; so is the trace $\lambda_n$. By Lemma~\ref{lem:reldetermined} it suffices to compare them at the elements $T_y$, $y=\theta(c_m\oplus d)$. The character $\phi^{(n)}_q$ is invariant under $\theta$, which is conjugation by $T_{w_0}$; so by Lemma~\ref{lem:Phibase} with $a=n$, $\lambda_n(T_y)=\lambda_n(T_{c_m\oplus d})=[m=n]$. If $m=1$ then $y\in S_{n-1}$ and $\partial(T_y)=0$. If $m\ge2$ then, as in the proof of Lemma~\ref{lem:Phibase}, $y=s\,(y''\oplus1)$ with $y''=\theta(c_{m-1}\oplus d)\in S_{n-1}$ and $\ell(y)=\ell(y'')+1$, so $\partial(T_y)=T_{y''}$ and $\lambda_{n-1}(\partial(T_y))=[m-1=n-1]$, by the same lemma for $n-1$. The two values agree in all cases.
\end{proof}

By (1) and (3), $\lambda_n$ vanishes on $H_{n-1}$ and $\lambda_n(a\,T_{s_{n-1}}b)=\lambda_{n-1}(ab)$ for $a,b\in H_{n-1}$. The trace of Jones and Ocneanu \cite{Jon87}, with values in $A[z]$, is the family of traces of the algebras $H_n$, compatible with the inclusions $H_{n-1}\subset H_n$, defined by $\operatorname{tr}(1)=1$ and $\operatorname{tr}(a\,T_{s_{n-1}}b)=z\operatorname{tr}(ab)$ for $a,b\in H_{n-1}$; on $H_n$ it has degree at most $n-1$ in $z$, and its coefficient of $z^{n-1}$ satisfies the same two rules, which determine a linear map on $H_n=H_{n-1}\oplus H_{n-1}T_{s_{n-1}}H_{n-1}$ by induction. So $\lambda_n$ is the coefficient of $z^{n-1}$ in the trace of Jones and Ocneanu. Webster and Williamson \cite[Theorem~6]{WW11} interpret this trace geometrically. Their Hecke algebra of type $A_{n-1}$ is $H_n$, the empty Dynkin diagram giving $H_1=A$, and their group is semisimple, so that no factor for a central torus appears. In the normalisation $\operatorname{Tr}$ with $\operatorname{Tr}(a)=\frac{1+q^{1/2}t}{1-q}\operatorname{Tr}'(a)$ and $\operatorname{Tr}(q^{-1/2}T_{s_{n-1}}a)=-t\operatorname{Tr}'(a)$ for $a\in H_{n-1}$, where $\operatorname{Tr}'$ is the trace on $H_{n-1}$, the value $\operatorname{Tr}(q^{-\ell(w)/2}K_w)$ is the mixed Poincar\'e series of the intersection cohomology of $\overline{BwB}$, equivariant for conjugation by $B$, and so has non-negative coefficients. Comparing the two sets of rules gives $\lambda_n(h)=\operatorname{Tr}(h)|_{t=-q^{-1/2}}$. This specialisation is an alternating sum of the coefficients, so neither the positivity nor the unimodality in Corollary~\ref{cor:onerowalg} is an immediate consequence of their theorem.

\begin{theorem}[reduction of the rank]\label{thm:rankreduction}
Let $n\ge2$ and $w\in S_n\setminus S_{n-1}$, and write $\mathrm{pr}(\K w)=\sum_{u\in S_{n-1}}e_{u,w}(q)\,\K u$ with $e_{u,w}=\sum_je_{u,w,j}\,q^j\in\Z[q]$.
\begin{enumerate}
\item $e_{u,w}\in\N[q]$, and $e_{u,w,j}\ne0$ implies $2j\le\ell(w)-\ell(u)-1$.
\item $\displaystyle\partial(\K w)=\sum_{u\in S_{n-1}}\ \sum_{j}e_{u,w,j}\;q^{j}\,\bigl[\ell(w)-\ell(u)-2j\bigr]_q\ \K u .$
\end{enumerate}
So the coefficient of $\K u$ in $\partial(\K w)$ is in $\N[q]$, symmetric and unimodal with centre $(\ell(w)-\ell(u)-1)/2$.
\end{theorem}

\begin{proof}
The maps $\mathrm{pr}$ and $\partial$ preserve the $\Z[q]$-span of the $T_x$, of which the $\K u$ are a basis, so $\mathrm{pr}(\K w)$ and $\partial(\K w)=\sum_uA_u\K u$ have coefficients in $\Z[q]$.

\emph{Positivity.} In the notation of Section~\ref{sec:prelim} for $k=n-1$, where $P=H_{n-1}\otimes H_1=H_{n-1}$, we have $\K w=\sum_{d'\in D}T_{d'}(\K w)_{d'e}$, and the terms with $d'\ne e$ lie in the span of the $T_y$, $y\notin S_{n-1}$. So $\mathrm{pr}(\K w)=(\K w)_{ee}$, and $e_{u,w}\in\N[q]$ by Theorem~\ref{thm:levi}.

\emph{The degree bound.} Let $u\in S_{n-1}$. Comparing the coefficients of $T_u$ in $\mathrm{pr}(\K w)$ gives $P_{u,w}=\sum_{t\in S_{n-1},\,t\ge u}e_{t,w}P_{u,t}$, that is, $e_{u,w}=P_{u,w}-\sum_{t>u}e_{t,w}P_{u,t}$. Since $u\ne w$, $\deg P_{u,w}\le(\ell(w)-\ell(u)-1)/2$. By downward induction on $\ell(u)$, each term with $t>u$ has degree at most $(\ell(w)-\ell(t)-1)/2+(\ell(t)-\ell(u)-1)/2$, which is smaller. This proves (1); it does not use the positivity.

\emph{The formula.} Apply $\mathrm{pr}$ to $\overline{\K w}=q^{-\ell(w)}\K w$ and use Lemma~\ref{lem:reductionmaps}(2) and $\overline{\K u}=q^{-\ell(u)}\K u$:
\[
  q^{-\ell(w)}\sum_ue_{u,w}\K u=\sum_u\Bigl(\overline{e_{u,w}}+(q^{-1}-1)\,\overline{A_u}\Bigr)q^{-\ell(u)}\,\K u .
\]
Comparing coefficients and applying the bar involution, $(q-1)A_u=q^{\ell(w)-\ell(u)}\,\overline{e_{u,w}}-e_{u,w}$. The term $e_{u,w,j}\,q^j$ of $e_{u,w}$ contributes $e_{u,w,j}\,(q^{\ell(w)-\ell(u)-j}-q^j)/(q-1)=e_{u,w,j}\,q^j\,[\ell(w)-\ell(u)-2j]_q$, where $\ell(w)-\ell(u)-2j\ge1$ by (1). The polynomial $q^j[\ell(w)-\ell(u)-2j]_q$ is symmetric and unimodal with centre $j+(\ell(w)-\ell(u)-2j-1)/2$.
\end{proof}

The positivity used here is that of the expansion of $\K w$ itself in the basis $T_{d'}\K u$, the column $d=e$ of Theorem~\ref{thm:levi}. This case is also \cite[Cor.~1.2]{XZ}, proved by Xie and Zhou for all Coxeter groups by Soergel bimodules. In their notation $q=v^{-2}$, $H_y=v^{\ell(y)}T_y$, $C_w=q^{-\ell(w)/2}\K w$, and $C_w=\sum_{x,y}p_{x,y,w}(v)\,C_xH_y$ with $x$ in the parabolic subgroup and $y$ a minimal representative of a right coset, the parabolic factor standing on the left. The anti-automorphism $T_z\mapsto T_{z^{-1}}$ maps $\K w$ to $\K{w^{-1}}$ and exchanges the two sides, so $e_{u,w}(q)=q^{(\ell(w)-\ell(u))/2}\,p_{u^{-1},e,w^{-1}}(q^{-1/2})$; part (i) of their corollary is the positivity, and part (iii), $p_{x,y,w}\in v\N[v]$ for $xy<w$, is the degree bound of (1). The rest of the proof uses only the definition of the Kazhdan--Lusztig basis: the hybrid coefficients $e_{u,w}$ are not symmetric, and the formula in (2) completes each of their terms to a symmetric string.

\begin{corollary}[one row, within the Hecke algebra]\label{cor:onerowalg}
For every $n\ge1$ and $w\in S_n$, $\lambda_n(\K w)=\phi^{(n)}_q(\K w)/[n]_q$ is in $\N[q]$, symmetric and unimodal with centre $(\ell(w)-n+1)/2$. For $n\ge2$ it is $0$ if $w\in S_{n-1}$, and if $w\notin S_{n-1}$
\begin{equation}\label{eq:onerowrecursion}
  \lambda_n(\K w)=\sum_{u\in S_{n-1}}\ \sum_{j}e_{u,w,j}\;q^{j}\,\bigl[\ell(w)-\ell(u)-2j\bigr]_q\ \lambda_{n-1}(\K u) .
\end{equation}
Hence $\phi^{(n)}_q(\K w)=[n]_q\,\lambda_n(\K w)$ is in $\N[q]$, symmetric and unimodal with centre $\ell(w)/2$: Conjecture~\ref{conj:haiman} for the shape $(n)$. The proof uses Theorem~\ref{thm:levi} and Proposition~\ref{prop:onerow}(2), and not Part~\ref{part:second}.
\end{corollary}

\begin{proof}
For $n=1$ the value is $1$. Let $n\ge2$. By Lemma~\ref{lem:reductionmaps}(3), $\lambda_n(\K w)=\lambda_{n-1}(\partial(\K w))$. If $w\in S_{n-1}$ this is $0$, and otherwise Theorem~\ref{thm:rankreduction}(2) gives \eqref{eq:onerowrecursion}. By induction on $n$ each $\lambda_{n-1}(\K u)$ is in $\N[q]$, symmetric and unimodal with centre $(\ell(u)-n+2)/2$, so each term of \eqref{eq:onerowrecursion} is a product of two symmetric unimodal polynomials in $\N[q]$ whose centres add up to $(\ell(w)-\ell(u)-1)/2+(\ell(u)-n+2)/2=(\ell(w)-n+1)/2$. Multiplying by $[n]_q$, with centre $(n-1)/2$, gives the last statement.
\end{proof}

\begin{exa}\label{exa:rankreduction}
For $n=4$ and $w=2431$, with $\ell(w)=4$: $\mathrm{pr}(\K w)=\K{231}$, so the only term has $u=231$, $j=0$, and $\partial(\K w)=[4-2]_q\,\K{231}=(1+q)\,\K{231}$. Since $\lambda_3(\K{231})=1$, $\lambda_4(\K{2431})=1+q$. For the element $w=34152$ of Example~\ref{exa:onerow}, with $\ell(w)=5$: $\mathrm{pr}(\K w)=\K{3412}$ and $\ell(3412)=4$, so $\partial(\K w)=[1]_q\,\K{3412}$ and $\lambda_5(\K w)=\lambda_4(\K{3412})=1+q$.
\end{exa}

\section{The end vertices within the Hecke algebra}\label{ssec:endalgebra}

Corollary~\ref{cor:endunimodal} obtains the symmetry and the unimodality of the functionals at the end vertices together, from the relative hard Lefschetz theorem. The symmetry has a proof within the Hecke algebra. We extend the functionals $\Phi^{(a)}_v$ to $A$-linear maps $H_n\to A$.

\begin{proposition}[symmetry at the end vertices]\label{prop:endsymmetry}
For $1\le a\le n$ and every $h\in H_n$,
\[
  \Phi^{(a)}_1(\overline h)=q^{1-a}\,\overline{\Phi^{(a)}_1(h)},\qquad\Phi^{(a)}_n(\overline h)=q^{a-1}\,\overline{\Phi^{(a)}_n(h)} .
\]
Consequently, for every $w\in S_n$ the coefficients of $\Phi^{(a)}_1(\K w)$ and $\Phi^{(a)}_n(\K w)$ are symmetric about $(\ell(w)-a+1)/2$ and $(\ell(w)+a-1)/2$.
\end{proposition}

\begin{proof}
Let $\tau(h)=\overline{\Phi^{(a)}_1(\overline h)}$, an $A$-linear map. A $J$-relative trace $\Phi$ satisfies $\Phi(T_s^{-1}g)=\Phi(gT_s^{-1})$ for $s\in J$ (put $h=T_s^{-1}gT_s^{-1}$ in the definition), and $\overline{T_sh}=T_s^{-1}\overline h$; so $\tau$ is a $J$-relative trace, by Lemma~\ref{lem:Phirelative}. By Lemma~\ref{lem:reldetermined} it suffices to show $\tau(T_{c_m\oplus d})=q^{a-1}\Phi^{(a)}_1(T_{c_m\oplus d})$, that is, by Lemma~\ref{lem:Phibase},
\begin{equation}\label{eq:barbase}
  \Phi^{(a)}_1\bigl(\overline{T_{c_m\oplus d}}\bigr)=q^{1-a}\,[m\ge a]\,(-1)^{m-a+\ell(d)} .
\end{equation}
By Lemma~\ref{lem:Phibase} and linearity, $\Phi^{(a)}_1(T_{c_j}\,g)=[j\ge a]\,(-1)^{j-a}\,\eps(g)$ for $1\le j\le n$ and every $g\in H_{(j)}$. Now $c_m=s_1s_2\cdots s_{m-1}$, so $\overline{T_{c_m\oplus d}}=\prod_{i=1}^{m-1}q^{-1}\bigl(T_{s_i}-(q-1)\bigr)\cdot g_0$ with $g_0=\overline{T_{1^m\oplus d}}\in H_{(m)}$, $\eps(g_0)=(-1)^{\ell(d)}$, the product taken in increasing order of $i$. Expand the product over the sets $\{j_1<\dots<j_k\}\subseteq[m-1]$ of the indices at which the term $-(q-1)$ is taken: the remaining factors multiply to $T_{c_j}\,g$, where $j=j_1$ (and $j=m$ if $k=0$) and $g=T_y\in H_{(j)}$ for the product $y$ of the cycles on the intervals $[j_1+1,j_2],\dots,[j_k+1,m]$, with $\eps(g)=(-1)^{m-j-k}$; and $g\,g_0\in H_{(j)}$. So the term contributes $q^{1-m}\,(-(q-1))^k\,[j\ge a]\,(-1)^{j-a}(-1)^{m-j-k}(-1)^{\ell(d)}=q^{1-m}\,[j\ge a]\,(-1)^{m-a+\ell(d)}\,(q-1)^k$. For given $j<m$ there are $\binom{m-j-1}{k-1}$ sets with $j_1=j$ and $k$ elements, and $\sum_{k\ge1}\binom{m-j-1}{k-1}(q-1)^k=(q-1)\,q^{m-j-1}$. Hence, for $m\ge a$, the left side of \eqref{eq:barbase} is $q^{1-m}(-1)^{m-a+\ell(d)}\bigl(1+\sum_{j=a}^{m-1}(q-1)q^{m-j-1}\bigr)=q^{1-m}(-1)^{m-a+\ell(d)}\,q^{m-a}$, and for $m<a$ it is $0$. This proves \eqref{eq:barbase} and the first identity. The second follows from it and Theorem~\ref{thm:endvertex}(2), because $\theta$ commutes with the bar involution: $\Phi^{(a)}_n(\overline h)=q^{a-1}\Phi^{(a)}_1(\overline{\theta(h)})=\overline{\Phi^{(a)}_1(\theta(h))}=q^{a-1}\,\overline{q^{a-1}\Phi^{(a)}_1(\theta(h))}=q^{a-1}\,\overline{\Phi^{(a)}_n(h)}$. Finally apply the identities to $h=\K w$, with $\overline{\K w}=q^{-\ell(w)}\K w$: $q^{-\ell(w)}\Phi^{(a)}_1(\K w)=q^{1-a}\,\overline{\Phi^{(a)}_1(\K w)}$, and similarly for $\Phi^{(a)}_n$.
\end{proof}

The proof uses Lemmas~\ref{lem:reldetermined}--\ref{lem:Phibase} and, for the vertex $n$, the part of Theorem~\ref{thm:endvertex}(2) that concerns the functionals, whose proof uses the same lemmas only. So at the end vertices the symmetry is a consequence of the bar involution, as it is for traces, and only the unimodality requires Part~\ref{part:second}.

Next we express the relative traces $\rho_i$ of Proposition~\ref{prop:piecesbase}, and so the pieces $M_{c_a}(w)$, through the matrix entries of Theorem~\ref{thm:levi}. Let $1\le r\le n$ and $P=H_r\otimes H_{n-r}$, with the set $D$ and the entries $h_{I',I}=h_{d_{I'}d_I}$ of Section~\ref{sec:prelim} for $k=r$, where $I$ and $I'$ are subsets of $[n]$ with $r$ elements. Let $\ch\colon H_{n-r}\to\Lambda_{n-r}[q^{\pm1/2}]$ be the map $g\mapsto\sum_{\nu\vdash n-r}\chi^\nu_q(g)\,s_\nu$ of Proposition~\ref{prop:piecesbase} (the identity of $A$ for $r=n$), and $\lambda_r=\Phi^{(r)}_1$, the trace of $H_r$ of Section~\ref{ssec:onerow}. Define
\[
  \mathfrak B_r(h)=\sum_{I\ni1}\bigl(\lambda_r\otimes\ch\bigr)\bigl(h_{I,I}\bigr)\in\Lambda_{n-r}[q^{\pm1/2}]\qquad(h\in H_n),
\]
the sum over the subsets $I$ with $r$ elements that contain $1$. Without the condition $1\in I$ this would be a trace of $H_n$ (Lemma~\ref{lem:induced}).

\begin{proposition}[partial traces]\label{prop:partialtraces}
Let $1\le r\le n$.
\begin{enumerate}
\item $\mathfrak B_r$ is a $J$-relative trace.
\item $\mathfrak B_r(T_{c_m\oplus d})=[m=r]\,\ch(T_d)$ for $1\le m\le n$ and $d\in S_{n-m}$.
\item $\displaystyle\mathfrak B_r=\sum_{a=r}^{n}h_{a-r}\cdot\rho_{n-a}$ and $\displaystyle\rho_{n-a}=\sum_{r=a}^{n}(-1)^{r-a}\,e_{r-a}\cdot\mathfrak B_r$ for $1\le a\le n$. In particular, for every $w\in S_n$ and every $h\in H_n$,
\begin{equation}\label{eq:piecespartial}
  M_{c_a}(w)=\sum_{r=a}^{n}(-1)^{r-a}\,e_{r-a}\cdot\mathfrak B_r(\K w),\qquad\Phi^{(a)}_1(h)=\sum_{r=a}^{n}(-1)^{r-a}\,\bigl\langle\mathfrak B_r(h),e_{n-r}\bigr\rangle .
\end{equation}
\item For every $w\in S_n$, $\mathfrak B_r(\K w)$ is a combination of Schur functions with coefficients in $\N[q]$.
\end{enumerate}
\end{proposition}

\begin{proof}
We use the multiplication rule $(gh)_{I',I}=\sum_{I''}g_{I',I''}h_{I'',I}$, which follows from the definition, and the action of a generator: for $s=s_i$ and $d=d_I$,
\begin{equation}\label{eq:threecases}
  T_sT_d=\begin{cases}T_d\,T_{s'}&\text{if $i,i+1\in I$ or $i,i+1\notin I$,}\\ T_{d_{s(I)}}&\text{if $i\in I$, $i+1\notin I$,}\\ (q-1)\,T_d+q\,T_{d_{s(I)}}&\text{if $i\notin I$, $i+1\in I$,}\end{cases}
\end{equation}
where in the first case $s'=d^{-1}sd$ is a simple reflection of $S_r\times S_{n-r}$.
In the second case $sd=d_{s(I)}$ is longer than $d$, and in the third it is shorter.

(1) Let $s\in J$. Then $1\in s(I)$ if and only if $1\in I$, so by \eqref{eq:threecases} $(T_s)_{I',I}=0$ if exactly one of $I,I'$ contains $1$. Since $\tau=\lambda_r\otimes\ch$ is a trace of $P$, with values in $\Lambda_{n-r}[q^{\pm1/2}]$,
\[
  \mathfrak B_r(T_sh)=\sum_{I,I'\ni1}\tau\bigl((T_s)_{I,I'}h_{I',I}\bigr)=\sum_{I,I'\ni1}\tau\bigl(h_{I',I}(T_s)_{I,I'}\bigr)=\mathfrak B_r(hT_s).
\]

(2) Let $g=T_{c_m}=T_{s_1}T_{s_2}\cdots T_{s_{m-1}}$ and $g'=T_{1^m\oplus d}\in H_{(m)}$, so that $T_{c_m\oplus d}=gg'$. By \eqref{eq:threecases}, $g'_{I',I}\ne0$ implies $I'\cap[m]=I\cap[m]$, since the reflections $s_i$ with $i>m$ do not change this set. We claim: if $1\in I'$, $g_{I,I'}\ne0$ and $I\cap[m]=I'\cap[m]$, then $[m]\subseteq I'$ and $I=I'$. Indeed, by \eqref{eq:threecases} there are sets $Y_m=I',Y_{m-1},\dots,Y_1=I$ with $Y_i\in\{Y_{i+1},s_i(Y_{i+1})\}$, and with $Y_i=s_i(Y_{i+1})$ whenever $i\in Y_{i+1}$ and $i+1\notin Y_{i+1}$. The step from $Y_{i+1}$ to $Y_i$ changes only the membership of $i$ and $i+1$; so $i\in Y_{i+1}$ if and only if $i\in I'$, and $i+1\in Y_i$ if and only if $i+1\in I$. We show by induction that $i\in I'$ and $i\in Y_i$ for $1\le i\le m$. For $i=1$ this holds because $1\in I'$ and $1\in I=Y_1$. Let it hold for some $i<m$. Then $i\in Y_{i+1}$ and $i\in Y_i$; if $i+1\notin Y_{i+1}$ the step would be forced and would remove $i$, so $i+1\in Y_{i+1}$ and $Y_i=Y_{i+1}$. Then $i+1\in Y_i$, so $i+1\in I$, and $i+1\in I'$ because $I\cap[m]=I'\cap[m]$. This proves the claim, and shows that every step is of the first kind in \eqref{eq:threecases}.

Now let $1\in I$. In $(gg')_{I,I}=\sum_{I'}g_{I,I'}g'_{I',I}$ a non-zero term has $I'\cap[m]=I\cap[m]\ni1$, so by the claim $I'=I\supseteq[m]$; in particular $r\ge m$. For such $I$, $d_I$ fixes $1,\dots,m$, so $g_{I,I}=T_{c_m}$, an element of $H_m\subseteq H_r$, and $g'_{I,I}$ lies in $H_{(m)}\cap P$, the Hecke algebra of the permutations in $S_r\times S_{n-r}$ that fix $1,\dots,m$. If $r>m$, then $(gg')_{I,I}$ lies in $(H_m\otimes H_{r-m})\otimes H_{n-r}$, and $\lambda_r$ vanishes on $H_m\otimes H_{r-m}$ by the proof of Proposition~\ref{prop:onerow}(2); so $\mathfrak B_r(gg')=0$. If $r<m$ there is no such $I$. If $r=m$ then $I=[m]$, $d_I=e$ and $(gg')_{I,I}=T_{c_m}\otimes T_d$, with $\lambda_m(T_{c_m})=1$ by Lemma~\ref{lem:Phibase}.

(3) By Proposition~\ref{prop:piecesbase}, $\sum_{a\ge r}h_{a-r}\cdot\rho_{n-a}$ is a $J$-relative trace, and its value at $T_{c_m\oplus d}$ is
\[
  \sum_{a=r}^{m}(-1)^{m-a}h_{a-r}\,e_{m-a}\cdot\ch(T_d)=[m=r]\,\ch(T_d),
\]
by the identity $\sum_{i+j=N}(-1)^jh_ie_j=[N=0]$. By (1), (2) and Lemma~\ref{lem:reldetermined} it is $\mathfrak B_r$. The same identity inverts the relation. The first formula of \eqref{eq:piecespartial} is the value at $\K w$. The second does not need Proposition~\ref{prop:piecesbase}: its right-hand side is a $J$-relative trace by (1), and by (2) its value at $T_{c_m\oplus d}$ is $[m\ge a]\,(-1)^{m-a}\langle\ch(T_d),e_{n-m}\rangle=[m\ge a]\,(-1)^{m-a+\ell(d)}$, since $\langle\ch(T_d),e_{n-m}\rangle=\eps(T_d)=(-1)^{\ell(d)}$; this is $\Phi^{(a)}_1(T_{c_m\oplus d})$ by Lemma~\ref{lem:Phibase}, and Lemmas~\ref{lem:Phirelative} and~\ref{lem:reldetermined} give the equality.

(4) By Theorem~\ref{thm:levi}, $(\K w)_{I,I}$ is a combination of the $\K{u''}\otimes\K{u'}$ with coefficients in $\N[q]$; $\lambda_r(\K{u''})\in\N[q]$ by Theorem~\ref{thm:pervertex}(2), and $\chi^\nu_q(\K{u'})\in\N[q]$ by \cite[Lemma~1.1 and its proof]{Hai}, as in Section~\ref{sec:proofs}. So (4) does not use Part~\ref{part:second}.
\end{proof}

Parts (1), (2) and (4) and the second formula of \eqref{eq:piecespartial} are proved within the Hecke algebra, without Part~\ref{part:second} or Proposition~\ref{prop:piecesbase}. So the second formula of (3) is a construction of $J$-relative traces with the base values of Proposition~\ref{prop:piecesbase} that does not count points; the proposition is still needed to identify their values at $\K w$ with the multiplicities $M_{c_a}(w)$. The first formula of (3) is the form in the Hecke algebra of the stalk formula \eqref{eq:stalkformula}: $\mathfrak B_r$ corresponds to the stalk of the direct image at a line with support of $r$ elements. Adding the second formula of \eqref{eq:piecespartial} for $a$ and for $a+1$, all terms but the first cancel:
\[
  \Phi^{(a)}_1(\K w)+\Phi^{(a+1)}_1(\K w)=\bigl\langle\mathfrak B_a(\K w),e_{n-a}\bigr\rangle\qquad(1\le a\le n,\ \Phi^{(n+1)}_1=0),
\]
a sum of diagonal multiplicities of Theorem~\ref{thm:levi} for $k=a$, weighted by the values $\lambda_a(\K{u''})$. So \eqref{eq:piecespartial} writes the pieces of the second proof as alternating sums of quantities that are positive by the first: each $\mathfrak B_r(\K w)$ is Schur-positive, by (4), and the pieces are Schur-positive by Proposition~\ref{prop:lefschetz}(1), but we do not know a proof within the Hecke algebra that the alternating sum is. This is the point at which an algebraic proof of the unimodality of $\Phi^{(a)}_1(\K w)$ for $a<n$ would have to do more than the proof of Corollary~\ref{cor:onerowalg}; see open problem~5.

\section{Smooth permutations and acyclic orientations}\label{ssec:smooth}

For the permutations $w$ whose Schubert variety is smooth, the values of all the vertex functionals have a combinatorial formula. The proof has two parts: the identity of Proposition~\ref{prop:vertextelescope}, which holds for every $w$ and extends the second formula of \eqref{eq:piecespartial} from the vertex $1$ to every vertex, and the fact that for smooth $w$ every diagonal entry $(\K w)_{I,I}$ of Theorem~\ref{thm:levi} is a single term (Lemma~\ref{lem:smoothblocks}).

We keep the notation $\lambda_r=\Phi^{(r)}_1$ of Section~\ref{ssec:endalgebra}, and $\operatorname{rk}_I(v)$ of Proposition~\ref{prop:vertextelescope}. For $1\le r\le n$ and $v\in[n]$ define
\[
  \mathcal P_{r,v}(h)=\sum_{I\ni v}q^{\operatorname{rk}_I(v)-1}\,\bigl(\lambda_r\otimes\eps\bigr)\bigl(h_{I,I}\bigr)\qquad(h\in H_n),
\]
the sum over the subsets $I$ with $r$ elements that contain $v$; here $(\lambda_r\otimes\eps)(g''\otimes g')=\lambda_r(g'')\,\eps(g')$ on $H_r\otimes H_{n-r}$. For $v=1$ this is $\langle\mathfrak B_r(h),e_{n-r}\rangle$.

\begin{proposition}[partial traces at every vertex]\label{prop:vertexpartial}
Let $v\in[n]$.
\begin{enumerate}
\item For $1\le a\le n$ and every $h\in H_n$,
\[
  \Phi^{(a)}_v(h)=\sum_{r=a}^{n}(-1)^{r-a}\,\mathcal P_{r,v}(h) .
\]
Equivalently $\Phi^{(a)}_v+\Phi^{(a+1)}_v=\mathcal P_{a,v}$ for $1\le a\le n$, with $\Phi^{(n+1)}_v=0$; in particular $\mathcal P_{n,v}=\Phi^{(n)}_v$ and $\sum_{r=1}^n(-1)^{r-1}\mathcal P_{r,v}=\eps$.
\item $\mathcal P_{r,v}(\K w)\in\N[q]$ for every $w\in S_n$.
\end{enumerate}
\end{proposition}

\begin{proof}
(1) By Proposition~\ref{prop:onerow}(2) for the algebra $H_r$, $\Phi^{(r)}_j=q^{j-1}\lambda_r$. So the inner sum of Proposition~\ref{prop:vertextelescope} is $\mathcal P_{r,v}(h)$, which is the first formula. The other statements follow from it; the last is the case $a=1$, where $\Phi^{(1)}_v=\eps$.

(2) By Theorem~\ref{thm:levi}, $(\K w)_{I,I}$ is a combination of the $\K{u''}\otimes\K{u'}$ with coefficients in $\N[q]$; $\lambda_r(\K{u''})\in\N[q]$ by Theorem~\ref{thm:pervertex}(2), and $\eps(\K{u'})\in\{0,1\}$ by equation~\eqref{eq:epsK}.
\end{proof}

So for every $w$ the values at a vertex $v$ of the functionals of the different hooks are the alternating sums of one family $\mathcal P_{1,v}(\K w),\dots,\mathcal P_{n,v}(\K w)$ of polynomials in $\N[q]$, sums of diagonal multiplicities of Theorem~\ref{thm:levi}. As for the vertex $1$, the positivity of $\Phi^{(a)}_v(\K w)$ is not visible in this form.

\smallskip
\emph{Orientations.} Recall the graph $G_w$ of a permutation $w$ and the smooth permutations from the end of Section~\ref{sec:gbb}. Let $G$ be a graph on a finite set of integers. An \emph{ascent} of an orientation $O$ of $G$ is an edge directed from its smaller to its larger vertex; $\operatorname{asc}(O)$ is the number of ascents and $s(O)$ the number of sources, the vertices with no incoming edge. For a vertex $i$ let $\mathcal A_i(G)$ be the set of the acyclic orientations of $G$ whose only sink is $i$, and
\[
  U_i(G)=\sum_{O\in\mathcal A_i(G)}q^{\operatorname{asc}(O)} .
\]
If $G$ is not connected then $\mathcal A_i(G)$ is empty; if $G$ has one vertex, $U_i(G)=1$. We write $G[I]$ for the subgraph induced on a set $I$ of vertices, with the order of its vertices, and call $I$ \emph{independent} if $G[I]$ has no edge.

\begin{theorem}[orientation formula]\label{thm:orientations}
Let $w\in S_n$ be smooth, $G=G_w$ and $i\in[n]$.
\begin{enumerate}
\item $\Phi^{(n)}_i(\K w)=U_i(G)$.
\item For $1\le r\le n$,
\[
  \mathcal P_{r,i}(\K w)=\sum_{I}q^{\gamma(I)}\,U_i(G[I]),
\]
the sum over the sets $I\ni i$ with $r$ elements whose complement is independent.
\item If $G$ is connected and $n\ge2$, then for $1\le r\le n$ and $1\le a\le n$
\[
  \mathcal P_{r,i}(\K w)=\sum_{O\in\mathcal A_i(G)}\binom{s(O)}{n-r}\,q^{\operatorname{asc}(O)},\qquad
  \Phi^{(a)}_i(\K w)=\sum_{O\in\mathcal A_i(G)}\binom{s(O)-1}{n-a}\,q^{\operatorname{asc}(O)} .
\]
\item In general, let $a\ge2$. If $G$ has a connected component $C$ with $n^\circ\ge2$ vertices that contains $i$, and all other components are single vertices, then $\Phi^{(a)}_i(\K w)=\sum_{O\in\mathcal A_i(C)}\binom{s(O)-1}{n^\circ-a}\,q^{\operatorname{asc}(O)}$, which is $0$ for $a>n^\circ$. Otherwise $\Phi^{(a)}_i(\K w)=0$.
\end{enumerate}
\end{theorem}

So, if $G$ is connected and $n\ge2$, the coefficient of $q^k$ in $\Phi^{(a)}_i(\K w)$ counts the acyclic orientations with $k$ ascents and only sink $i$ in which $n-a$ sources are marked, none of them the smallest source; in the situation of (4) the same holds with $C$ in place of $G$ and $n^\circ-a$ marked sources. The binomial coefficient vanishes unless $O$ has more than $n-a$ sources, or more than $n^\circ-a$ in the situation of (4).

\begin{proof}
For a graph $G$ on $n$ ordered vertices, a vertex $i$ and $1\le r\le n$ let $\mathcal R_{r,i}(G)$ be the right-hand side of (2), with $\gamma(I)$ the number of edges $\{j<k\}$ with $j\notin I$ and $k\in I$. We first prove two statements about graphs.

\emph{(a) If $G$ is connected and $n\ge2$, then $\mathcal R_{r,i}(G)=\sum_{O\in\mathcal A_i(G)}\binom{s(O)}{n-r}q^{\operatorname{asc}(O)}$.} Let $I\ni i$ have $r$ elements and an independent complement $I^c$, and let $O_I\in\mathcal A_i(G[I])$. Orient the edges of $G[I]$ by $O_I$ and every other edge, which joins $I^c$ to $I$, from $I^c$ to $I$. The result $O$ is acyclic, since no edge enters $I^c$. Every vertex of $I^c$ has a neighbour, which lies in $I$, so it is a source and not a sink, and the vertices of $I$ keep their outgoing edges; so $O\in\mathcal A_i(G)$, and $\operatorname{asc}(O)=\operatorname{asc}(O_I)+\gamma(I)$. Conversely let $O\in\mathcal A_i(G)$ and let $I^c$ be a set of $n-r$ sources of $O$. Two sources are not adjacent, so $I^c$ is independent; $i$ is not a source, because it has a neighbour; and a vertex $x\ne i$ of $I$ has an outgoing edge, whose head is not a source, so the restriction of $O$ to $G[I]$ lies in $\mathcal A_i(G[I])$. The two constructions are inverse to each other.

\emph{(b) $\sum_{r=1}^n(-1)^{r-1}\mathcal R_{r,i}(G)$ is $1$ if $G$ has no edge and $0$ otherwise; and if $G$ has an edge, then either $\mathcal R_{r,i}(G)=0$ for all $r$, or $G$ is as in the first case of {\rm(4)}, and then $\mathcal R_{r,i}(G)=\mathcal R_{r,i}(C)$ for $r\le n^\circ$ and $\mathcal R_{r,i}(G)=0$ for $r>n^\circ$.} A set $I$ contributes to $\mathcal R_{r,i}(G)$ only if $G[I]$ is connected, so that $I$ lies in the component $C$ of $i$, and the complement of $I$, which contains all the other components, is independent. If $G$ has no edge this leaves $I=\{i\}$, with the term $1$ for $r=1$. Let $G$ have an edge. If $C=\{i\}$ or another component has an edge, no $I$ contributes. Otherwise $G$ is as in (4), the sets $I$ that contribute are subsets of $C$, and $\gamma(I)$ counts edges of $C$ only; this gives the last statement. Then by (a) for $C$
\[
  \sum_{r=1}^{n}(-1)^{r-1}\mathcal R_{r,i}(G)=\sum_{O\in\mathcal A_i(C)}q^{\operatorname{asc}(O)}\sum_{j=0}^{n^\circ-1}(-1)^{n^\circ-1-j}\binom{s(O)}{j}=0,
\]
because $1\le s(O)\le n^\circ-1$: an acyclic orientation has a source, and $i$ is not one.

Now we prove (1) and (2) together by induction on $n$; for $n=1$ both sides are $1$. Let $n\ge2$. By Lemma~\ref{lem:smoothblocks} and equation~\eqref{eq:epsK},
\[
  \mathcal P_{r,i}(\K w)=\sum_{I\ni i}q^{\gamma(I)}\,q^{\operatorname{rk}_I(i)-1}\lambda_r(\K{u_I})\,[u_{I^c}=e],
\]
and $u_{I^c}=e$ if and only if no transposition lies below it, that is, if and only if $I^c$ is independent. By Proposition~\ref{prop:onerow}(2), $q^{\operatorname{rk}_I(i)-1}\lambda_r(\K{u_I})=\Phi^{(r)}_{\operatorname{rk}_I(i)}(\K{u_I})$, and for $r<n$ this is $U_i(G[I])$ by (1) for the smooth permutation $u_I\in S_r$, whose graph is $G[I]$ with $i$ relabelled $\operatorname{rk}_I(i)$; the relabelling preserves ascents. This proves (2) for $r<n$. By Proposition~\ref{prop:vertexpartial}(1), equation~\eqref{eq:epsK} and statement (b),
\[
  \sum_{r=1}^n(-1)^{r-1}\mathcal P_{r,i}(\K w)=\eps(\K w)=[w=e]=\sum_{r=1}^n(-1)^{r-1}\mathcal R_{r,i}(G),
\]
since $w=e$ if and only if $G$ has no edge. The terms with $r<n$ agree, so $\mathcal P_{n,i}(\K w)=\mathcal R_{n,i}(G)=U_i(G)$. This is (2) for $r=n$, and it is (1) because $\mathcal P_{n,i}=\Phi^{(n)}_i$.

(3) The first formula is (2) and (a). By Proposition~\ref{prop:vertexpartial}(1),
\[
  \Phi^{(a)}_i(\K w)=\sum_{O\in\mathcal A_i(G)}q^{\operatorname{asc}(O)}\sum_{j=0}^{n-a}(-1)^{n-a-j}\binom{s(O)}{j},
\]
and $\sum_{j=0}^{b}(-1)^{b-j}\binom sj=\binom{s-1}{b}$ for $s\ge1$ and $b\ge0$, by induction on $b$.

(4) By (2) and (b), either all $\mathcal P_{r,i}(\K w)$ vanish, and then so does $\Phi^{(a)}_i(\K w)$ by Proposition~\ref{prop:vertexpartial}(1), or $G$ is as in the first case and $\mathcal P_{r,i}(\K w)=\mathcal R_{r,i}(C)$ for $r\le n^\circ$ and $0$ for $r>n^\circ$. In that case the computation of (3), with (a) for $C$, gives the formula for $a\le n^\circ$, and for $a>n^\circ$ the sum in Proposition~\ref{prop:vertexpartial}(1) is empty.
\end{proof}

For $w\in S_n$ let $d^-_k$ be the number of neighbours $j<k$ of $k$ in $G_w$, for $2\le k\le n$.

\begin{corollary}\label{cor:smooth}
Let $w\in S_n$ be smooth and $G=G_w$.
\begin{enumerate}
\item The values $\Phi^{(a)}_i(\K w)$, for all $a$ and $i$, the symmetric function $\mathrm{Ch}_w$ and the multiplicities $M_{c_a}(w)$, $1\le a\le n$, depend only on the graph $G$. In particular they are those of the codominant permutation with the same graph.
\item $\lambda_n(\K w)=\prod_{k=2}^n[d^-_k]_q$, and $\Phi^{(n)}_i(\K w)=U_i(G)=q^{i-1}\prod_{k=2}^n[d^-_k]_q$ for every $i$. These are $0$ if and only if $G$ is not connected.
\item Let $G$ be connected, $n\ge2$ and $1\le a\le n$. The sign multiplicity of the piece $M_{c_a}(w)$ is
\[
  \varsigma_{c_a}(w)=\bigl\langle M_{c_a}(w),e_{n-a}\bigr\rangle=\sum_{O\in\mathcal A_1(G)}\binom{s(O)-1}{n-a}\,q^{\operatorname{asc}(O)},
\]
and this polynomial, and the sum over $\mathcal A_n(G)$ of the same terms, are symmetric and unimodal, with centres $(\#E-a+1)/2$ and $(\#E+a-1)/2$, where $E$ is the set of edges of $G$.
\item Let $G$ be connected. The coefficient of $e_{(a,1^{n-a})}$ in the chromatic quasisymmetric function $X_G(\mathbf x,q)$ is
\[
  \sum_{O}\binom{s(O)-1}{n-a}\,q^{\operatorname{asc}(O)},
\]
the sum over the acyclic orientations of $G$ with exactly one sink.
\end{enumerate}
\end{corollary}

\begin{proof}
(1) For the vertex functionals this is Theorem~\ref{thm:orientations}. For $\mathrm{Ch}_w$ it suffices to show that $\tau(\K w)$ depends only on $G$ for the traces $\tau=\tau_\mu$ with characteristic $m_{(\mu_1)}\cdots m_{(\mu_k)}$, for the compositions $\mu$ of $n$, since these symmetric functions, the power sums, span the symmetric functions of degree $n$ over $\Q$. We use induction on $n$. By Lemma~\ref{lem:induced}, $\tau_\mu(h)=\sum_I(\phi^{(\mu_1)}_q\otimes\tau_{\mu'})(h_{I,I})$, the sum over the sets $I$ with $\mu_1$ elements, where $\mu'=(\mu_2,\dots,\mu_k)$. By Lemma~\ref{lem:smoothblocks},
\[
  \tau_\mu(\K w)=\sum_Iq^{\gamma(I)}\,[\mu_1]_q\,\lambda_{\mu_1}(\K{u_I})\;\tau_{\mu'}(\K{u_{I^c}}),
\]
and each factor depends only on $G$: the first two by Theorem~\ref{thm:orientations}(1) and the last by induction, the graphs of $u_I$ and $u_{I^c}$ being induced subgraphs of $G$. For the multiplicities, Lemma~\ref{lem:smoothblocks} gives $\mathfrak B_r(\K w)=\sum_{I\ni1}q^{\gamma(I)}\lambda_r(\K{u_I})\,\mathrm{Ch}_{u_{I^c}}$, which depends only on $G$ by what was just proved; apply \eqref{eq:piecespartial}. The graph $G$ is that of a Hessenberg function, and the codominant permutation of that function is smooth with graph $G$.

(2) By Theorem~\ref{thm:orientations}(1) and Proposition~\ref{prop:onerow}(2), $U_i(G)=\Phi^{(n)}_i(\K w)=q^{i-1}\lambda_n(\K w)=q^{i-1}U_1(G)$. If $G$ is not connected then $U_1(G)=0$, and some $k\ge2$ has no neighbour $j<k$, so the product vanishes. Let $G$ be connected; we show $U_1(G)=\prod_{k\ge2}[d^-_k]_q$ by induction on $n$, for every connected graph of a Hessenberg function. Let $n\ge2$. The neighbours of $n$ are the $d=d^-_n\ge1$ vertices $n-d,\dots,n-1$; they are pairwise adjacent, and $G'=G[[n-1]]$ is connected. Let $O\in\mathcal A_1(G)$, and let $x$ be the neighbour of $n$ that is the sink of the restriction of $O$ to the neighbours of $n$, an acyclic orientation of a complete graph. If the edge $\{x,n\}$ were directed to $n$, every neighbour $y\ne x$ of $n$ would have its edge directed to $n$, the other direction giving the cycle $y\to x\to n\to y$; then $n$ would be a sink. So this edge is directed from $n$ to $x$, the other neighbours of $n$ have an outgoing edge to a neighbour of $n$, and the restriction of $O$ to $G'$ lies in $\mathcal A_1(G')$. Conversely an orientation $O'\in\mathcal A_1(G')$ orders the neighbours of $n$ linearly, with $y'$ above $y$ if the edge is directed from $y'$ to $y$. In an acyclic extension of $O'$ to $G$ the neighbours whose edge is directed to $n$ form an upper set of this order, and every upper set gives an acyclic extension. The vertex $n$ is not a sink if and only if this set is not the whole order, so there is one such extension for each $k$ with $0\le k\le d-1$, in which the $k$ highest neighbours are directed to $n$; it has $k$ more ascents than $O'$. In it the vertex $1$ is still a sink (if it is a neighbour of $n$ it is the lowest one) and no other vertex of $G'$ is, so it lies in $\mathcal A_1(G)$. So $U_1(G)=[d]_q\,U_1(G')$, and $G'$ is again the connected graph of a Hessenberg function, with the same numbers $d^-_k$ for $k<n$.

(3) The formula is Theorem~\ref{thm:endvertex}(1) and Theorem~\ref{thm:orientations}(3) for $i=1$; for $i=n$, Theorem~\ref{thm:orientations}(3) gives $\Phi^{(a)}_n(\K w)$. Apply Corollary~\ref{cor:endunimodal}, with $\ell(w)=\#E$.

(4) By (1) we may take $w$ codominant, so that the coefficient is $\phi^{(a,1^{n-a})}_q(\K w)$, as in the proof of Corollary~\ref{cor:chromatic}. For $a\ge2$ sum Theorem~\ref{thm:orientations}(3) over $i$ and apply Theorem~\ref{thm:stembridge}. For $a=1$ and $n\ge2$ both sides are $0$: an orientation with exactly one sink has at most $n-1$ sources. For $n=1$ both sides are $1$: the only orientation of the single vertex has one sink and one source, and $\phi^{(1)}_q(\K e)=1$.
\end{proof}

\begin{remark}\label{rem:smooth}
(1) \emph{Related results.} For smooth $w$ the equality of $\omega\,\mathrm{Ch}_w$ with a chromatic quasisymmetric function is \cite[Cor.~7.5]{CHSS}. In particular the statement of part (1) of the corollary for $\mathrm{Ch}_w$ is known: Abreu and Nigro \cite[Thm.~1.6]{AN24} prove geometrically that for smooth $w$ the $S_n$-modules $H^*(Y_w(X))$ and $H^*(Y_{w'}(X))$ are isomorphic for a codominant $w'$, which gives $\mathrm{Ch}_w=\mathrm{Ch}_{w'}$. What part (1) adds is the same statement for the values of the vertex functionals, before the sum over the vertices is taken, and for the multiplicities $M_{c_a}(w)$. The formula for $\lambda_n(\K w)$ in (2), multiplied by $[n]_q$, is the formula of Shareshian and Wachs for the coefficient of $e_n$ \cite{SW16}. A combinatorial description of the coefficients of $e_{(a,1^{n-a})}$ is due to Hwang \cite[Thm.~4.34]{Hwa}: for $a\ge2$ it is the sum of $q^{\operatorname{asc}(O)}$ over the acyclic orientations with exactly $n-a+1$ sinks that satisfy conditions on the vertices of rank $2$. His proof and the proof of (4) start from the same expansion of $m_{(a,1^{n-a})}$ in the products $p_ke_{n-k}$ and the description of the coefficients of the power sums by orientations with one sink. In the formula of (4) all the orientations have one sink, the alternating sum is evaluated by the identity for binomial coefficients, and the terms are divided among the vertices by the position of the sink; we do not know a bijection between the two descriptions.

(2) \emph{The rank reduction.} Part (2) of the corollary also follows from Theorem~\ref{thm:rankreduction}. For $I=[n-1]$, Lemma~\ref{lem:smoothblocks} gives $\mathrm{pr}(\K w)=\K u$, where $u\in S_{n-1}$ is smooth and its graph is $G_w$ with the vertex $n$ removed, and $\ell(w)-\ell(u)=d^-_n$. So if $w\notin S_{n-1}$ the sum in Theorem~\ref{thm:rankreduction}(2) has one term, $\partial(\K w)=[d^-_n]_q\,\K u$, and $\lambda_n(\K w)=[d^-_n]_q\,\lambda_{n-1}(\K u)$. For singular $w$ the sum can have several terms.

(3) \emph{Singular permutations.} Let $w\in S_n$ with $G_w$ connected. If $\phi^{(n)}_q(\K w)=\sum_iU_i(G_w)$, then $w$ is smooth; so the formulas of Theorem~\ref{thm:orientations} hold for the graph $G_w$ only if $w$ is smooth. Indeed, the orientation in which every edge is an ascent is acyclic, and its only sink is $n$, because every $j<n$ is adjacent to $j+1$; so the right-hand side has degree $\#E(G_w)$. The left-hand side is symmetric about $\ell(w)/2$, so its degree is at most $\ell(w)$. Hence $\#E(G_w)\le\ell(w)$, and $w$ is smooth. This does not exclude a formula of another kind for singular $w$. For $n\le6$ there is no Hessenberg function whose graph gives the vertex values of a singular $w$ by the rule of Theorem~\ref{thm:orientations}(3),(4), unless these values all vanish.
\end{remark}

\begin{exa}\label{exa:smooth}
The permutations $2341$, which is codominant, and $4123$, which is smooth and not codominant, have the same graph, the path with the edges $\{1,2\},\{2,3\},\{3,4\}$. It has four acyclic orientations with one sink, one for each vertex $i$, with $i-1$ ascents; the sources are the end vertices other than $i$. So for both permutations $\Phi^{(4)}_i=q^{i-1}$, $\Phi^{(3)}=(0,q,q^2,0)$ at the vertices $1,\dots,4$, and $\Phi^{(2)}=0$. The permutation $3412$ is singular, with $\ell=4$; its graph has the five edges other than $\{1,4\}$, and $\sum_iU_i=[4]_q(1+q)^2$, while $\phi^{(4)}_q(\K{3412})=[4]_q(1+q)$.

For the Hessenberg function $(3,4,4,5,5)$, with codominant permutation $34251$, the graph has the edges $\{1,2\},\{1,3\},\{2,3\},\{2,4\},\{3,4\},\{4,5\}$, and
\[
  \Phi^{(5)}_i=q^{i-1}(1+q)^2,\qquad\Phi^{(4)}=\bigl(q+q^2,\ 2q^2+q^3,\ 2q^3+q^4,\ q^3+2q^4+q^5,\ 0\bigr),
\]
and $\Phi^{(a)}=0$ for $a\le3$. The values $\Phi^{(4)}_2$ and $\Phi^{(4)}_3$ are unimodal and not symmetric. For the codominant permutations with $n\le10$ every value $\Phi^{(a)}_i(\K w)$ given by Theorem~\ref{thm:orientations} is unimodal.
\end{exa}

\section{Open problems}\label{ssec:open}

We end with the questions that the two proofs leave open.
\begin{enumerate}
\item \emph{The interior vertices.} Is every $\Phi^{(a)}_i(\K u)$, $1<i<n$, unimodal? This holds for $n\le6$ (Remark~\ref{rem:unimodal}), and for every $n$ in three cases: for $a=1$, where $\Phi^{(1)}_i=\eps$; for $a=2$, where every value is $0$ or a power of $q$ (Remark~\ref{rem:unimodal}); and for $a=n$ (Proposition~\ref{prop:onerow}). So the open cases are $3\le a<n$, $1<i<n$. By Lemma~\ref{lem:Phirelative}, $\Phi^{(a)}_i$ is a relative trace for $S_{i-1}\times S_1\times S_{n-i}$. Is it, for all $n$, a combination with coefficients in $\N[q]$ of the sign multiplicities $\langle M_c(w),e_{n-m}\rangle$, $c\in\mathcal G_{i,m}$, as it is for $n\le5$ (Remark~\ref{rem:interior}), or of multiplicities of the direct image to the flags $(F_{i-1}\subset F_i)$, in such a way that unimodality follows from the relative hard Lefschetz theorem? The terms need not have the same centre: centres within an interval of length $1$ suffice (Remark~\ref{rem:interior}). For smooth $w$ the question is combinatorial: for a connected graph $G$ of a Hessenberg function, is $\sum_{O\in\mathcal A_i(G)}\binom{s(O)-1}{n-a}q^{\operatorname{asc}(O)}$ unimodal for every $i$ and $a$ (Theorem~\ref{thm:orientations})? It is for $n\le10$, and for $i=1,n$ by Corollary~\ref{cor:smooth}(3); the values at the interior vertices are not symmetric in general (Example~\ref{exa:smooth}).
\item \emph{Regrouping.} Let $a\ge2$. Is there a decomposition of $\sum_i\Phi^{(a)}_i=\phi^{(a,1^{n-a})}_q$, finer than \eqref{eq:hookformula} or different from it, into functionals that are non-negative on the $\K u$ and symmetric about $\ell(u)/2$, and that are built from the functionals $\Phi^{(a)}_i$ themselves, for instance as sums of them over sets of vertices or with shifts? Without the last condition the question has formal answers that say nothing about the vertices. For $a=n$ the answer is Proposition~\ref{prop:onerow}: the $n$ vertices form one string $q^{v-1}\Phi^{(n)}_1$, $1\le v\le n$, with sum $[n]_q\Phi^{(n)}_1$. Do the vertex functionals of a general hook split into such strings, or into combinations of them? By Theorem~\ref{thm:endvertex}, $[a]_q\Phi^{(a)}_1(\K w)$ is such a term for every $w$, and so is its complement (Corollary~\ref{cor:residual}).
\item \emph{A combinatorial formula.} Find a combinatorial interpretation of the coefficients of $\Phi^{(a)}_i(\K u)$, of $\beta_c$ and $\varsigma_c(w)$, or of $\phi^{(a,1^{n-a})}_q(\K w)$. For $a=2$ Remark~\ref{rem:unimodal} gives the values of the $\Phi^{(2)}_i(\K u)$ and of the character, but not the single factors $\beta_c$ and $\varsigma_c(w)$. For $a=n$, Proposition~\ref{prop:onerow} reduces the question to the one polynomial $\Phi^{(n)}_1(\K w)=\phi^{(n)}_q(\K w)/[n]_q$. The first proof gives the coefficients as sums of products of dimensions of multiplicity spaces \eqref{eq:dims} along the recursion of Lemma~\ref{lem:recursion}, and the second as sums of products of dimensions of multiplicity spaces of two direct images; neither is a formula of this kind. For smooth $w$, Theorem~\ref{thm:orientations} is such a formula for the $\Phi^{(a)}_i(\K w)$, hence for the character and for $\varsigma_{c_a}(w)$; it does not extend to singular $w$ with the same graph (Remark~\ref{rem:smooth}(3)), where the diagonal entries of Theorem~\ref{thm:levi} have several terms. Is there a statistic on the orientations with marked sources that separates the terms $\beta_c\,\varsigma_c(w)$ of \eqref{eq:hookformula}?
\item \emph{Other shapes.} The three steps of the first proof use that the shape is a hook only through Stembridge's formula: Theorem~\ref{thm:gbb} holds for every $u$, and the modules $N_k$ and their signed bases do not depend on the shape. Are there functionals, defined by matrix coefficients of $h$ on modules induced from parabolic subalgebras, that take values in $\N[q]$ on the $\K u$ and sum to $\phi^\lambda_q$ for a shape $\lambda$ that is not a hook? At $q=1$ a candidate is the family of functions at the vertices $1$ and $n$ of \cite[Conj.~10.2]{McN1}, which are conjectured there to be non-negative on the Kazhdan--Lusztig basis; that conjecture implies Conjecture~\ref{conj:haiman} at $q=1$. For the second proof, see Remark~\ref{rem:othershapes}: what is missing is control of the multiplicities $B_{c\to c'}$ for the strata $c'$ other than the fixed flags.
\item \emph{Unimodality within the Hecke algebra.} For the shape $(n)$ the unimodality follows from the positivity of Theorem~\ref{thm:levi} and the bar involution (Theorem~\ref{thm:rankreduction}, Corollary~\ref{cor:onerowalg}). Is there such a proof for the hooks with $2<a<n$, or for the functionals $\Phi^{(a)}_1$ at the end vertices, where the symmetry is elementary (Proposition~\ref{prop:endsymmetry})? The argument for one row uses that $\lambda_n$ is a trace and that $H_n$ has two double cosets over $H_{n-1}$; for $a<n$ the functional $\Phi^{(a)}_1$ is only a relative trace, and \eqref{eq:piecespartial} is an alternating sum, as is its form at every vertex (Proposition~\ref{prop:vertexpartial}). A separate question, which does not concern unimodality: is there a proof within the Hecke algebra that the alternating sum $\sum_{r\ge a}(-1)^{r-a}e_{r-a}\cdot\mathfrak B_r(\K w)$ of \eqref{eq:piecespartial} is Schur-positive, as it is by Proposition~\ref{prop:lefschetz}(1)?
\end{enumerate}

\section*{Declaration of generative AI and AI-assisted technologies in the manuscript preparation process}
During the preparation of this work the author used Claude (Anthropic), through Claude Code, to write and test the software, to run and cross-check the computations, to search and summarise the literature, to check arguments against computed examples, and to draft and edit the text. After using this tool, the author reviewed and edited the content as needed and takes full responsibility for the content of the published article.


\begin{thebibliography}{99}
\bibitem{AN23} A.~Abreu and A.~Nigro, Parabolic Lusztig varieties and chromatic symmetric functions, J.\ Math.\ Pures Appl.\ 203 (2025), 103771; arXiv:2212.13497.
\bibitem{AN24} A.~Abreu and A.~Nigro, An update on Haiman's conjectures, Forum Math.\ Sigma 12 (2024), e86.
\bibitem{BBD} A.~Beilinson, J.~Bernstein and P.~Deligne, Faisceaux pervers, Ast\'erisque 100 (1982).
\bibitem{BL} J.~Bernstein and V.~Lunts, Equivariant Sheaves and Functors, Lecture Notes in Math.\ 1578, Springer, 1994.
\bibitem{BB73} A.~Bia\l ynicki-Birula, Some theorems on actions of algebraic groups, Ann.\ of Math.\ 98 (1973), 480--497.
\bibitem{BB03} S.~Billey and T.~Braden, Lower bounds for Kazhdan--Lusztig polynomials from patterns, Transform.\ Groups 8 (2003), 321--332.
\bibitem{BL00} S.~Billey and V.~Lakshmibai, Singular Loci of Schubert Varieties, Progr.\ Math.\ 182, Birkh\"auser, 2000.
\bibitem{Bra03} T.~Braden, Hyperbolic localization of intersection cohomology, Transform.\ Groups 8 (2003), 209--216.
\bibitem{CH} S.~Cho and J.~Huh, On $e$-positivity and $e$-unimodality of chromatic quasisymmetric functions, SIAM J.\ Discrete Math.\ 33 (2019), 2286--2315.
\bibitem{CHSS} S.~Clearman, M.~Hyatt, B.~Shelton and M.~Skandera, Evaluations of Hecke algebra traces at Kazhdan--Lusztig basis elements, Electron.\ J.\ Combin.\ 23(2) (2016), P2.7.
\bibitem{DL} P.~Deligne and G.~Lusztig, Representations of reductive groups over finite fields, Ann.\ of Math.\ 103 (1976), 103--161.
\bibitem{DWG} X.~Dong, T.~Wu and X.~Gao, On the nonnegativity of monomial immanants for hook partitions, preprint, 2026, arXiv:2609.36665.
\bibitem{Gec06} M.~Geck, Kazhdan--Lusztig cells and the Murphy basis, Proc.\ London Math.\ Soc.\ (3) 93 (2006), 635--665.
\bibitem{GP} M.~Geck and G.~Pfeiffer, Characters of Finite Coxeter Groups and Iwahori--Hecke Algebras, London Math.\ Soc.\ Monogr.\ (N.S.) 21, Oxford Univ.\ Press, 2000.
\bibitem{GMRWW} S.~T.~Griffin, A.~Mellit, M.~Romero, K.~Weigl and J.~J.~Wen, On Macdonald expansions of $q$-chromatic symmetric functions and the Stanley--Stembridge conjecture, preprint, 2025, arXiv:2504.06936.
\bibitem{GH} I.~Grojnowski and M.~Haiman, Affine Hecke algebras and positivity of LLT and Macdonald polynomials, preprint, 2007, \url{https://math.berkeley.edu/~mhaiman/ftp/llt-positivity/new-version.pdf}.
\bibitem{Hai} M.~Haiman, Hecke algebra characters and immanant conjectures, J.\ Amer.\ Math.\ Soc.\ 6 (1993), 569--595.
\bibitem{He} X.~He, Minimal length elements in some double cosets of Coxeter groups, Adv.\ Math.\ 215 (2007), 469--503; arXiv:math/0611055.
\bibitem{Hik} T.~Hikita, A proof of the Stanley--Stembridge conjecture, preprint, 2024, arXiv:2410.12758.
\bibitem{Hwa} B.-H.~Hwang, Chromatic quasisymmetric functions and noncommutative $P$-symmetric functions, Trans.\ Amer.\ Math.\ Soc.\ 377 (2024), 2855--2896.
\bibitem{Jon87} V.~F.~R.~Jones, Hecke algebra representations of braid groups and link polynomials, Ann.\ of Math.\ (2) 126 (1987), 335--388.
\bibitem{KL79} D.~Kazhdan and G.~Lusztig, Representations of Coxeter groups and Hecke algebras, Invent.\ Math.\ 53 (1979), 165--184.
\bibitem{KL80} D.~Kazhdan and G.~Lusztig, Schubert varieties and Poincar\'e duality, in: Geometry of the Laplace Operator, Proc.\ Sympos.\ Pure Math.\ 36, Amer.\ Math.\ Soc., 1980, 185--203.
\bibitem{LS84} V.~Lakshmibai and C.~S.~Seshadri, Singular locus of a Schubert variety, Bull.\ Amer.\ Math.\ Soc.\ (N.S.) 11 (1984), 363--366.
\bibitem{Lus85} G.~Lusztig, Character sheaves III, Adv.\ Math.\ 57 (1985), 266--315.
\bibitem{Lus86} G.~Lusztig, Character sheaves V, Adv.\ Math.\ 61 (1986), 103--155.
\bibitem{Lus04} G.~Lusztig, Parabolic character sheaves I, Mosc.\ Math.\ J.\ 4 (2004), 153--179.
\bibitem{McN1} K.~McNulty, Hook monomial immanants are Kazhdan--Lusztig positive, preprint, 2026, arXiv:2610.39021.
\bibitem{McNcode} K.~McNulty, \texttt{keithmcnulty/graded-hook-positivity}: code for ``A proof of Haiman's conjecture for hook shapes'', version v1.0.0, software, Zenodo, 2026, \href{https://doi.org/10.5281/zenodo.24938997}{doi:10.5281/zenodo.24938997}.
\bibitem{McN2} K.~McNulty, Haiman's conjecture for $n\le10$: Kazhdan--Lusztig positivity of monomial immanants, preprint, 2026, arXiv:2610.41555.
\bibitem{RS06} B.~Rhoades and M.~Skandera, Kazhdan--Lusztig immanants and products of matrix minors, J.\ Algebra 304 (2006), 793--811.
\bibitem{SW16} J.~Shareshian and M.~L.~Wachs, Chromatic quasisymmetric functions, Adv.\ Math.\ 295 (2016), 497--551.
\bibitem{Ska25} M.~Skandera, Hook immanantal inequalities for totally nonnegative matrices, Electron.\ J.\ Combin.\ 33(4) (2026), P4.23; arXiv:2510.00327.
\bibitem{Sta89} R.~P.~Stanley, Log-concave and unimodal sequences in algebra, combinatorics, and geometry, Ann.\ New York Acad.\ Sci.\ 576 (1989), 500--535.
\bibitem{Ste92} J.~Stembridge, Some conjectures for immanants, Canad.\ J.\ Math.\ 44 (1992), 1079--1099.
\bibitem{Tri} M.-T.~Q.~Trinh, Haiman's conjecture and Springer's representations, preprint, 2026, arXiv:2605.20131.
\bibitem{WW11} B.~Webster and G.~Williamson, The geometry of Markov traces, Duke Math.\ J.\ 160 (2011), 401--419, arXiv:0911.4494.

\bibitem{XZ} X.~Xie and Q.~Zhou, Parabolic filtrations of Soergel bimodules, preprint, 2026, arXiv:2610.33490.
\end{thebibliography}
\end{document}